   \pdfoutput=1

\documentclass{article}
\usepackage{excludeonly}

\usepackage[disable]{todonotes}

\usepackage{savesym}
\usepackage{scrextend}  
\usepackage{amsthm,amsmath}
\usepackage{amssymb,latexsym,graphicx}
\usepackage{amscd}
 \usepackage[all,cmtip]{xy}
\usepackage{tikz-cd}
  \usetikzlibrary{arrows}
\tikzset{
  commutative diagrams/.cd,
  arrow style=tikz
  }
\usepackage{tikz}

\usepackage{accents}
\usepackage{cite}
\usepackage{mathtools}
\usepackage{stmaryrd} 

\usepackage{calligra}
\DeclareMathAlphabet{\mathcalligra}{T1}{calligra}{m}{n}
\DeclareMathAlphabet{\mathpzc}{OT1}{pzc}{m}{it}
\usepackage{dsfont}  
\usepackage{hycolor}
\usepackage{xcolor}
\usepackage[
                       colorlinks=true,
                       linkcolor=black, 
                       citecolor=black, 
                       urlcolor=blue,
                     ]{hyperref}
\usepackage{soul} 

\usepackage{stackengine} 
\usepackage{booktabs} 

\newtheorem{theoremABC}{Theorem}

\newtheorem{theorem}{Theorem}[section]

\newtheorem{corollary}[theorem]{Corollary}

\newtheorem{lemma}[theorem]{Lemma}
\newtheorem{proposition}[theorem]{Proposition}

\theoremstyle{definition}
\newtheorem{definition}[theorem]{Definition}
\newtheorem{hypothesis}[theorem]{Hypothesis}

\newtheorem{remark}[theorem]{Remark}

\theoremstyle{remark}

\newcommand{\C}{{\mathbb{C}}}
\newcommand{\D}{{\mathbb{D}}}

\newcommand{\HH}{{\mathbb{H}}}
  \newcommand{\hh}{{\mathds{h}}}

\newcommand{\N}{{\mathbb{N}}}

\newcommand{\R}{{\mathbb{R}}}
\renewcommand{\SS}{{\mathbb{S}}}

\newcommand{\Z}{{\mathbb{Z}}}
\newcommand{\Aa}{{\mathcal{A}}}   
\newcommand{\Bb}{{\mathcal{B}}}

\newcommand{\Hh}{{\mathcal{H}}}
\newcommand{\Ii}{{\mathcal{I}}}
\newcommand{\Jj}{{\mathcal{J}}}
\newcommand{\Kk}{{\mathcal{K}}}
\newcommand{\Ll}{{\mathcal{L}}}   
\newcommand{\Mm}{{\mathcal{M}}}   

\newcommand{\Qq}{{\mathcal{Q}}}

\newcommand{\Ss}{{\mathcal{S}}}
\newcommand{\Tt}{{\mathcal{T}}}
\newcommand{\Uu}{{\mathcal{U}}}
\newcommand{\Vv}{{\mathcal{V}}}

\newcommand{\coker}{{\rm coker\, }}  
\newcommand{\im}{{\rm im\, }}             
\newcommand{\Id}{{\rm Id}}
\newcommand{\diag}{{\rm diag}}            
\newcommand{\grad}{\mathop{\mathrm{grad}}}    
\newcommand{\Grad}{\mathop{\mathrm{Grad}}}    
\newcommand{\INDEX}{\mathop{\mathrm{index}}}     
\newcommand{\IND}{{\rm ind}}                  

\newcommand{\cgraph}[1]{\Gamma_{\kern-.5ex{}#1}}     
\renewcommand{\Re}{{\rm Re}}       
\renewcommand{\Im}{{\rm Im}}       

\newcommand{\Crit}{{\rm Crit}}        
\newcommand{\Hess}{\mathrm{Hess}}          
 
\newcommand{\norm}{{\rm norm}}

\newcommand{\eps}{{\varepsilon}}

\newcommand{\Dfrak}{{\mathfrak D}}

\newcommand{\hfrak}{{\mathfrak h}}

\newcommand{\ifrak}{{\mathfrak i}}

\newcommand{\jfrak}{{\mathfrak j}}
\newcommand{\Jfrak}{{\mathfrak J}}

\newcommand{\Qfrak}{{\mathfrak Q}}

\newcommand{\tfrak}{{\mathfrak t}}
\newcommand{\ufrak}{{\mathfrak u}}

\newcommand{\Zfrak}{{\mathfrak Z}}
\newcommand{\inner}[2]{\langle #1, #2\rangle}   
\newcommand{\INNER}[2]{\left\langle #1, #2\right\rangle}

\newcommand{\SC}{{\mathrm{sc}}}                  
\newcommand{\mbf}[1]{\text{\boldmath $#1$}}  

\def\Nablatop#1{\nabla^{#1}\kern-.5ex{}}

\def\NABLA#1{{\mathop{\nabla\kern-.5ex\lower1ex\hbox{$#1$}}}}
\def\Nabla#1{\nabla\kern-.5ex{}_{#1}}
\def\Tabla#1{\Tilde\nabla\kern-.5ex{}_{#1}}
\def\Babla#1{\widebar\nabla\kern-.5ex{}_{#1}}
\def\abs#1{\mathopen|#1\mathclose|}   
\def\Abs#1{\left|#1\right|}            
\def\norm#1{\mathopen\|#1\mathclose\|}
\def\Norm#1{\left\|#1\right\|}

\renewcommand{\Tilde}{\widetilde}

\newcommand{\p}{{\partial}}

\newcommand{\INTO}{\hookrightarrow}              

\renewcommand{\1}{{{\mathchoice {\rm 1\mskip-4mu l} {\rm 1\mskip-4mu l}
{\rm 1\mskip-4.5mu l} {\rm 1\mskip-5mu l}}}}

\newlength\eqshift
\renewcommand\theequation{\thesection.\arabic{equation}}
\let\savetheequation\theequation

\makeatletter
\renewcommand*\env@matrix[1][\arraystretch]{%
  \edef\arraystretch{#1}%
  \hskip -\arraycolsep
  \let\@ifnextchar\new@ifnextchar
  \array{*\c@MaxMatrixCols c}}
\makeatother

\makeatletter
\let\save@mathaccent\mathaccent
\newcommand*\if@single[3]{%
  \setbox0\hbox{${\mathaccent"0362{#1}}^H$}%
  \setbox2\hbox{${\mathaccent"0362{\kern0pt#1}}^H$}%
  \ifdim\ht0=\ht2 #3\else #2\fi
  }
\newcommand*\rel@kern[1]{\kern#1\dimexpr\macc@kerna}
\newcommand*\widebar[1]{\@ifnextchar^{{\wide@bar{#1}{0}}}{\wide@bar{#1}{1}}}
\newcommand*\wide@bar[2]{\if@single{#1}{\wide@bar@{#1}{#2}{1}}{\wide@bar@{#1}{#2}{2}}}
\newcommand*\wide@bar@[3]{%
  \begingroup
  \def\mathaccent##1##2{%
    \let\mathaccent\save@mathaccent
    \if#32 \let\macc@nucleus\first@char \fi
    \setbox\z@\hbox{$\macc@style{\macc@nucleus}_{}$}%
    \setbox\tw@\hbox{$\macc@style{\macc@nucleus}{}_{}$}%
    \dimen@\wd\tw@
    \advance\dimen@-\wd\z@
    \divide\dimen@ 3
    \@tempdima\wd\tw@
    \advance\@tempdima-\scriptspace
    \divide\@tempdima 10
    \advance\dimen@-\@tempdima
    \ifdim\dimen@>\z@ \dimen@0pt\fi
    \rel@kern{0.6}\kern-\dimen@
    \if#31
      \overline{\rel@kern{-0.6}\kern\dimen@\macc@nucleus\rel@kern{0.4}\kern\dimen@}%
      \advance\dimen@0.4\dimexpr\macc@kerna
      \let\final@kern#2%
      \ifdim\dimen@<\z@ \let\final@kern1\fi
      \if\final@kern1 \kern-\dimen@\fi
    \else
      \overline{\rel@kern{-0.6}\kern\dimen@#1}%
    \fi
  }%
  \macc@depth\@ne
  \let\math@bgroup\@empty \let\math@egroup\macc@set@skewchar
  \mathsurround\z@ \frozen@everymath{\mathgroup\macc@group\relax}%
  \macc@set@skewchar\relax
  \let\mathaccentV\macc@nested@a
  \if#31
    \macc@nested@a\relax111{#1}%
  \else
    \def\gobble@till@marker##1\endmarker{}%
    \futurelet\first@char\gobble@till@marker#1\endmarker
    \ifcat\noexpand\first@char A\else
      \def\first@char{}%
    \fi
    \macc@nested@a\relax111{\first@char}%
  \fi
  \endgroup
}
\makeatother

\def\XXint#1#2#3{{\setbox0=\hbox{$#1{#2#3}{\int}$}
     \vcenter{\hbox{$#2#3$}}\kern-.5\wd0}}

\long\def\symbolfootnote[#1]#2{\begingroup%
\def\thefootnote{\fnsymbol{footnote}}\footnote[#1]{#2}\endgroup}

\tikzset{
  symbol/.style={
    draw=none,
    every to/.append style={
      edge node={node [sloped, allow upside down, auto=false]{$#1$}}}
  }
}

\begin{document}
\sloppy
\author{\quad Urs Frauenfelder \quad \qquad\qquad
             Joa Weber\footnote{
  Email: urs.frauenfelder@math.uni-augsburg.de
  \hfill
  joa@unicamp.br
  }
    \\
    Universit\"at Augsburg \qquad\qquad
    UNICAMP
}

\title{Towards a Floer theory for Mars III \\ 
         \Large Non-local Floer-Morse index correspondence}

\date{\today}

\maketitle 


\begin{abstract}
In this article we show that the Fredholm indices
of a class of non-local Hamiltonian action functionals
considered in~\cite{Frauenfelder:2026d}
can be computed as the difference of two Morse indices.

Our method to prove this result 
is based on adiabatic limit techniques.
\end{abstract}

\smallskip
\tableofcontents

\section{Introduction and main results}

In part I~\cite{Frauenfelder:2026b}
we introduced the notion of a twisted Zeeman system
and explained how collisional periodic solutions of a twisted Zeeman
system can be detected variationally by a Lagrangian functional
$\Bb$ on punctured loop space $\Ll^\times\C:=\Ll\C\setminus\{0\}$
as well as a Hamiltonian functional $\Aa$ on the
cotangent bundle\footnote{
  $T^*\Ll^\times\C:=\Ll^\times\C\times \Ll\C$
  is notation, not the functional analytic dual  space.
  }
$
   \pi\colon T^*\Ll^\times\C:=\Ll^\times\C\times \Ll\C
   \to \Ll^\times\C
$
where $\Ll\C=C^\infty(\SS^1,\C)$ is the free loop space.

\smallskip
The \textbf{Lagrangian action functional} has the following structure
\begin{equation}\label{eq:Bb-intro}
   \Bb=\Kk-\Uu+\Mm\colon \Ll^\times\C\to\R
   .
\end{equation}
Here the kinetic part is given by
$\Kk(u)=2\abs{u}^2\abs{u^\prime}^2$
and $\abs{\cdot}$ is the $L^2(\SS^1)$ norm,
the Coulomb part is given by $\Uu(u)=-1/\abs{u}^2$,
and the magnetic part can be written as $\Mm(u)=\Theta_u u^\prime$
where $\Theta$ is a $1$-form on $\Ll^\times\C$ that incorporates the
regularized time-dependent electric and magnetic fields.

\smallskip
The \textbf{Hamiltonian action functional} $\Aa$ is obtained via
the Legendre transform of $\Bb$.
The Legendre transform of the kinetic and Coulomb part
yields the Hamiltonian
$$
   \Hh=\Kk^*+\pi^*\Uu\colon \Ll^\times\C\times \Ll\C\to\R
   ,\quad
   (u,v)
   \mapsto
   \tfrac{\abs{v}^2}{8\abs{u}^2} 
   -\tfrac{1}{\abs{u}^2}
   .
$$
With the help of the Hamiltonian $\Hh$ the functional $\Aa$ can be
written in the form
\begin{equation}\label{eq:Aa-intro}
   \Aa=i_\Vv(\Lambda+\pi^*\Theta)-\Hh
   .
\end{equation}
Here $\Lambda$ is the $1$-form on $T^*\Ll^\times\C$
obtained by integrating the Liouville $1$-form on $T^*\C$
and $\Vv$ is the canonical vector field on $T^*\Ll^\times\C$
provided by time derivative $\Vv(w)=(w,w^\prime)$

\smallskip
The base point projection and a
canonical injection are given by
\begin{equation}\label{eq:proj-inj}
\begin{aligned}
   \pi\colon T^*\Ll^\times\C&\to \Ll^\times\C\qquad&
   \iota\colon \Ll^\times\C&\to T^*\Ll^\times\C
   \\
   (u,v)&\mapsto u\qquad&
   u&\mapsto\left( u,v_u\right)
\end{aligned}
\end{equation}
where
$$
   v_u:=i(u):=4\abs{u}^2 u^\prime
   ,\quad
   i\colon \Ll^\times\C\to \Ll\C
   .
$$
As shown in~\cite[\S 5.5]{Frauenfelder:2026b}
there is the following bijection between critical points
\begin{equation*}
\begin{tikzcd} [row sep=tiny] 
\Crit\,\Aa
\arrow[rr, shift left=2,"\pi", "1:1"']
  &&\Crit\,\Bb
      \arrow[ll, shift left=2,"\iota"]
\end{tikzcd} 
.
\end{equation*}
We further have the following immediate consequence of
Corollary~\ref{cor:kernels}.

\begin{lemma}
$w=(u,v)$ is a Morse critical point of $\Aa$ if and only if $u$ is 
a Morse critical point of $\Bb$.
\end{lemma}

\begin{hypothesis}\label{hyp:standing}
Let $u_-$ and $u_+$ be two \emph{Morse} critical points of $\Bb$.
Throughout $u$ is a \textbf{basic path} (from $u_-$ to $u_+$), i.e. a
smooth map $u\colon \R\times\SS^1\to\C$ such that
$\forall s\in\R$ the loop $u_s:=u(s,\cdot)$ lies in $\Ll^\times \C$
and there exists $T>0$ with $u_s=u_-$ for $s\le-T$ and
$u_s=u_+$ for $s\ge T$.
A basic path $u$ canonically lifts to a basic path
$\iota(u)$ between the critical points $\iota(u_-)$ and
$\iota(u_+)$ of $\Aa$.
\end{hypothesis}

\medskip
In this article we consider the gradient flow equation of $\Bb$ with
respect to the standard $L^2$-metric on $\Ll^\times\C$,
respectively, the one of $\Aa$ with respect to the standard
$L^2$-metric on $\Ll^\times\C\times\Ll\C$.
In order to discuss the linearization of the gradient flow equation
we introduce the following Hilbert space pairs
\begin{equation}\label{eq:h_k}
\begin{split}
   \left(\hfrak_0,\hfrak_1\right):
   &=\left(L^2(\SS^1,\C),W^{2,2}(\SS^1,\C)\right)
\\
   \left(H_0,H_1\right)
   :&=\left(L^2(\SS^1,\C^2), W^{1,2}(\SS^1,\C^2)\right)
   .
\end{split}
\end{equation}
This gives rise to the following pairs $(\hh^0,\hh^1)$ and
$(\HH^0,\HH^1)$ of path Hilbert spaces
\begin{equation}\label{eq:H_k}
\begin{aligned}
   \hh^0
   &:=L^2(\R,\hfrak_0)
&
   \hh^1
   &:=W^{1,2}(\R,\hfrak_0)\cap L^2(\R,\hfrak_1)
\\
   \HH^0
   &:=L^2(\R,H_0)
&
   \HH^1
   &:=W^{1,2}(\R,H_0)\cap L^2(\R,H_1)
   .
\end{aligned}
\end{equation}
With respect to these spaces the operators obtained
by linearizing the gradient flow equation of $\Bb$ along
the basic path $u$ and the gradient flow equation of $\Aa$ along
the basic path $\iota(u)$, notation
$$
   \D_{u}^0\colon\hh^1\to\hh^0
   ,\qquad
   \D_{u}^1:=D_{\iota(u)}^1\colon\HH^1\to\HH^0
   .
$$
are Fredholm operators  by Lemma~\ref{thm:BB}
and~\cite[Thm.\,A]{Frauenfelder:2026d}, respectively.

\subsection*{Main results}

Let $u$ be a basic path (from $u_-$ to $u_+$).
Our main result is the following theorem.

\begin{theoremABC}\label{thm:AA}
The Fredholm indices of $\D_{u}^0$ and $\D_{u}^1$ agree.
\end{theoremABC}

\begin{proof}
Theorem~\ref{thm:kernel-isomorphism}
and Theorem~\ref{thm:kernel-isomorphism-hat}.
\end{proof}

The Hessian of $\Bb$ at the critical points $u_\mp$
has finite \textbf{Morse index}: the number
of negative eigenvalues counted with multiplicity,
notation $\IND_\Bb(u_\mp)$.

\begin{lemma}\label{thm:BB}
The operator $\D_{u}^0$ is Fredholm
and of index $\IND_\Bb(u_-)-\IND_\Bb(u_+)$.
\end{lemma}

\begin{proof}
Appendix~\ref{sec:D_u^0-Fredholm}
\end{proof}

The notion of \textbf{connecting path}
was introduced in~\cite[Def.\,3.4]{Frauenfelder:2026d}.
There it was shown in Thm.\,A
that along each connecting path $w$ between
$\iota(u_-)$ and $\iota(u_+)$ both operators
$\D_w^1$ and its restriction as a map\footnote{
  where $\HH^2:=W^{1,2}(\R,H_1)\cap L^2(\R,H_2)$ with
  $H_2:=W^{2,2}(\SS^1,\C^2)$
  }
$$
   \D_w^1|_{\HH^2}\colon \HH^2\to\HH^1
$$
are Fredholm operators and they have the same Fredholm index.

\begin{corollary}\label{cor:Fredholm-conn-path}
Let $w$ be a connecting path between the critical points
$\iota(u_-)$ and $\iota(u_+)$ of $\Aa$.
Then the index of the Fredholm operators
$
   \D_w^1\colon\HH^1\to\HH^0
$
and
$
   \D_w^1|_{\HH^2}\colon\HH^2\to\HH^1
$
is the Morse index difference (regularized functional $\Bb$)
$$
   \INDEX \D_w^1=\INDEX \D_w^1|_{\HH^2}
   =\IND_\Bb(u_-)-\IND_\Bb(u_+)
   .
$$
\end{corollary}

\begin{proof}
An upstairs connecting path $w=(u,v)$ from $\iota(u_-)$ to $\iota(u_+)$
is homotopic through connecting paths to the lift
$\iota(u)=(u,v_u)$ of the downstairs basic path $u$ from $u_-$ to
$u_+$ (homotop $v$ to $v_u$).
As the Fredholm index is a homotopy invariant
we have $\INDEX \D_w^1=\INDEX \D_{u}^1$.
From Theorem~\ref{thm:AA} and Lemma~\ref{thm:BB}
we obtain that $\INDEX \D_u^1=\INDEX \D_u^0=\IND_\Bb(u_-)-\IND_\Bb(u_+)$.
Since by~\cite[Thm.\,A]{Frauenfelder:2026d}
the index of $\D_w^1|_{\HH^2}$ agrees with the index of
$\D_w^1$ the same formula holds for $\D_w^1|_{\HH^2}$.
This proves Corollary~\ref{cor:Fredholm-conn-path}.
\end{proof}

Let $u\in \Ll^\times\C$.
Such a loop cannot vanish identically, but it can vanish for some times.
These times can be interpreted as \textbf{collisions}.
A loop $u$ is referred to as \textbf{collision-free}
if it lies in $\Ll\C^\times$ where $\C^\times:=\C\setminus\{0\}$.
The restriction of $\Bb$ to $\Ll\C^\times$
can be written as the pull-back
$
   \Bb|_{\Ll\C^\times}=\Qq^*\Ss
$
where $\Ss\colon \Ll\C^\times\to\R$ is a local Lagrangian functional
and $\Qq\colon \Ll\C^\times\to \Ll\C^\times$ is the non-local
Barutello-Ortega-Verzini map; see~\cite[Fig.\,1]{{Frauenfelder:2026b}}.

\begin{corollary}\label{cor:ind-Ss}
Assume that $u_-$ and $u_+$ are collision free critical points of $\Bb$.
Let $w$ be a connecting path between the critical points
$\iota(u_-)$ and $\iota(u_+)$ of $\Aa$.
Then the index of both Fredholm operators
$
   \D_w^1\colon\HH^1\to\HH^0
$
and
$
   \D_w^1|_{\HH^2}\colon\HH^2\to\HH^1
$
is given by the Morse index difference
with respect to the classical functional
$$
   \INDEX \D_w^1=\INDEX \D_w^1|_{\HH^2}
   =\IND_\Ss(u_-)-\IND_\Ss(u_+)
   .
$$
\end{corollary}

\begin{proof}
As we showed in~\cite{Frauenfelder:2026c}
the map $\Qq$ is a local $\SC$-smooth diffeomorphism.
Since the Morse index is invariant under $\SC$-diffeomorphism,
as shown in Appendix~\ref{sec:Morse-sc},
Corollary~\ref{cor:ind-Ss}
follows from Corollary~\ref{cor:Fredholm-conn-path}.
\end{proof}

\boldmath
\subsection*{Methods and outline}
\unboldmath

Our method to prove Theorem~\ref{thm:AA}
relies on the adiabatic limit correspondence
between parabolic and $\eps$-elliptic solutions
as developed by Salamon and the second author
in~\cite{salamon:2006a}.
Application of this method to a \emph{linear}
Fredholm problem seems to be new.

Since in the local theory, as considered in~\cite{salamon:2006a},
on the elliptic side the Fredholm index could be computed as the
difference of two Conley-Zehnder indices, which themselves
coincide with the Morse indices of the parabolic
theory~\cite{weber:2002a}.
Since in a non-local theory there is no flow of an ODE,
it is hard to see how to define an analogue of the Conley-Zehnder
index in this setup.
In the special case of the free fall~\cite{Frauenfelder:2021e}
we showed that this is indeed possible by an adaption of the approach of 
Hofer-Wysocki-Zehnder~\cite{Hofer:1995b}
to the Conley-Zehnder index via winding numbers.
This proof, however, uses rather special properties of the free fall
and uses number theoretic results like the transcendence of $\pi$.
So that it is hard to see how this approach can be generalized
to general systems beyond the free fall.

\medskip
In this article we are looking at the linearized flow
of the non-local Hamiltonian action functional $\Aa$ 
with respect to a $1$-parameter family of metrics
where the parameter $\eps$ shrinks the fiber to a point.
In the limit, as $\eps\to 0$, one formally gets back the parabolic
equation.
The proof of Theorem~\ref{thm:AA} can now be carried out on the
following scheme.

\smallskip
One first looks at the case where the linearized
gradient flow on the parabolic side is surjective.
Section~\ref{sec:surjectivity-section}:
One shows that for $\eps>0$ small enough
the linearized flow on the Hamiltonian side is surjective as well.
Section~\ref{sec:kernel-iso-Tt}:
One then constructs a linear isomorphism
$\Tt^\eps_u\colon\ker D_u^0\to\ker D_u^\eps$
between the kernels of the linearized operators.
The isomorphism uses a general $\eps$-elliptic as well as parabolic
regularity result.
Section~\ref{sec:Kuranishi}:
After having established the identity of Fredholm indices
in the surjective case we then
extend these arguments to the general case by a Kuranishi type
argument.

\smallskip\noindent
\textbf{One-metric vs two-metric approach.}
Otherwise, the present adiabatic limit analysis
differs in several subtle respects rather
from~\cite{salamon:2006a}.
The reason for these differences is that in our story \emph{two} different
metrics are involved. On the one side, in order to define kinetic
energy, a non-local metric $\inner{\cdot}{\cdot}_u$ is
used, see~(\ref{eq:non-stand-metric}).
Different from~\cite{salamon:2006a},
we do not use that metric to define the gradient  of the action functional,
but instead we take the standard $L^2$ metric $\inner{\cdot}{\cdot}$.
\\
Differences:
While in the one-metric approach curvature identities lead to
some mysterious cancellations, such cancellations do not occur in the
two-metric approach.
Computations show that in many estimates an $\eps$
in~\cite{salamon:2006a} replaced by $\eps^{2/3}$ 
still does the job.
An even harder difference is an additional term $(\xi^*)^\prime$
in the key estimate~(\ref{eq:key})
which is take care of in~(\ref{eq:par-reg-1}) by parabolic regularity.

\smallskip\noindent
\textbf{Basic paths vs connecting paths.}
Since basic paths are smooth and asymptotically constant,
hence derivatives are compactly supported,
the analysis along basic paths gets streamlined.
Since on the other hand, every connecting path is homotopic to a basic
path and the Fredholm indices are homotopy invariants,
there is no loss of generality by arguing with basic paths instead of
connecting paths.


\medskip\noindent
{\bf Outlook and perspectives.}
The two-metric approach developed in the linear case in the present
paper could be even of interest in the non-linear case
as considered in~\cite{salamon:2006a},
since the freedom of using a second metric simplifies some
transversality arguments.
Also in the non-local case we expect that a one-metric approach should
be possible, but will involve connections of a non-local metric.
In Appendix~\ref{sec:non-loc-metric-connection}
we indicate how this could be done.

In part~IV~\cite{Frauenfelder:2026f} of our series
we plan to use the results of this paper to show that the local
Floer homology of the Lagrangian and the Hamiltonian action functional
coincide by an adiabatic limit argument which for small $\eps$
gives an isomorphism even on chain level.
How this is related to bifurcation graph approaches towards higher
fidelity models is discussed in more details in the forthcoming
lecture notes~\cite{Frauenfelder:2027a};
see also the introduction in part~I~\cite{Frauenfelder:2026b}.

\medskip\noindent
{\bf Notation.}
We use the same letter $u$ for loops $u(\tau)$ and cylinders
$u(s,\tau)$, similarly for pairs $(u,v)$.
We write $u^\prime$ for the derivative with respect to the circle
variable $\tau\in\SS^1$, where $\tau$ actually represents regularized
(rescaled) physical time $t$,
as explained in part~I~\cite{Frauenfelder:2026b}.
By $\abs{\cdot}$ we denote
$L^2$-norms over the circle domain $\SS^1=\R/\Z$.
For $L^2$-norms over the cylinder domain $\R\times\SS^1$ we write
$\norm{\cdot}$.
$L^2$-inner products with circle or cylinder domains are all denoted by
$\inner{\cdot}{\cdot}$.

Working with functions on function spaces easily triggers
excesses of parentheses, which harms legibility.
Therefore we often write variables either as subscripts
$\Kk_u$ or in the form $\Kk|_u$, as opposed to $\Kk(u)$.
%

\noindent
{\bf Acknowledgements.}
UF~acknowledges 
support by DFG grant
FR~2637/5-1.

\boldmath
\section{Two action functionals}
\unboldmath

\boldmath
\subsection{Setup and canonical embedding}
\unboldmath

For greater generality we replace the target $\C$ of our loops $u$
by an open neighborhood $\Zfrak\subset\C$ of $0$
invariant under sign involution $z\mapsto -z$.\footnote{
  In fact $\Zfrak$ is of the form $\varsigma^{-1}(\Qfrak)$
  where $\Qfrak\subset\C$ is an open neighborhood of $0$
  and $\varsigma(z):=z^2$ is the complex squaring map,
  for (here irrelevant) details see~\cite[\S2]{Frauenfelder:2026d}.
  }

\smallskip
The action functionals are defined
on the open sets $\ufrak_1$ and $U_1$, namely
\begin{equation}\label{eq:u1-U1}
\begin{split}
   \ufrak_1
   &:=\{z\in \hfrak_1\mid z\not\equiv 0\wedge
   \forall\tau\in\SS^1\colon z_\tau\in\Zfrak\}
\\
   h_1
   &:=W^{1,2}(\SS^1,\C)
\\
   u_1
   &:=\{z\in h_1\mid z\not\equiv 0\wedge
   \forall\tau\in\SS^1\colon z_\tau\in\Zfrak\}
   ,\qquad
   U_1:
   =u_1\times h_1\subset H_1
   .
\end{split}
\end{equation}
Observe that $\ufrak_1$ extends $\Ll^\times\Zfrak$ and
$U_1$ extends $T^* \Ll^\times\Zfrak:=\Ll^\times\Zfrak\times \Ll\C$.

\boldmath
\subsubsection*{Canonical embedding}
\unboldmath

In the present non-local context there is a 
\textbf{canonical section}
\begin{equation}\label{eq:can-iota}
   \iota\colon \Ll^\times\Zfrak\to T^*\Ll^\times\Zfrak
   ,\quad
   u\mapsto\left(u, 4\abs{u}^2 u^\prime\right)
\end{equation}
motivated by~(\ref{eq:motivation-iota}).
The principal part of $\iota$ is called the \textbf{canonical embedding}
\begin{equation}\label{eq:can-i}
   i\colon \Ll^\times\Zfrak\to \Ll\C
   ,\quad
   u\mapsto 4\abs{u}^2 u^\prime
   .
\end{equation}
Depending on context useful alternative notations 
are
\begin{equation}\label{eq:varrho}
   v_u:=4\abs{u}^2 u^\prime
   =\tfrac{1}{\varrho} u^\prime
   ,\qquad
   \varrho:=\tfrac{1}{4\abs{u}^2}
   .
\end{equation}
Linearizing the principal part $i$ at $u$ provides the linear 
map
\begin{equation}\label{eq:lin-can-i}
   I_u:=di|_u\colon T_u\Ll^\times\Zfrak=\Ll\C\to \Ll\C
   ,\quad
   \xi\mapsto 4\abs{u}^2\xi^\prime+8\inner{\xi}{u} u^\prime=:\eta_\xi
\end{equation}
where $\eta_\xi$ is an \emph{alternative notation}.
Resolving for $\xi^\prime$ we have
\begin{equation}\label{eq:xi^prime-2}
   \xi^\prime
   =\tfrac{1}{4\abs{u}^2}\left(di|_u\xi-8\inner{u}{\xi}u^\prime\right)
   .
\end{equation}
The linearization of $\iota$ at $u$ is given 
by
\begin{equation}\label{eq:lin-can-iota}
   \Ii=d\iota|_u\colon\Ll\C\to\Ll\C\times\Ll\C
   ,\quad
   \xi\mapsto\left(\xi,I_u\xi\right)=\left(\xi,\eta_\xi\right)
   .
\end{equation}

To paths of loops $\R\to\Ll^\times\Zfrak$
(often viewed as cylinders $\R\times\SS^1\to\Zfrak$),
still denoted by $u$,
the canonical embedding is applied slice-wise
$i(u_s)=4\abs{u_s}^2u_s^\prime$.
Understood slice-wise often we still write $i(u)$ and $v_u$.

For later reference here are some derivatives of $\eta_\xi:=d i|_u\xi$,
namely
\begin{equation}\label{eq:eta_xi}
\small
\begin{split}
   \eta_\xi
   &=4\abs{u}^2\xi^\prime+8\inner{u}{\xi}\, u^\prime
   ,\qquad
   \varrho\,\eta_\xi
   =\xi^\prime
   +8\varrho\inner{u}{\xi}\, u^\prime
   ,\quad
   \varrho:=\tfrac{1}{4\abs{u}^2}
   ,
\\
   \eta_\xi^\prime
   &=4\abs{u}^2\xi^{\prime\prime}
   +8\inner{u}{\xi}\, u^{\prime\prime}
\\
   \p_s\eta_\xi
   &=4\abs{u}^2\p_s\xi^\prime
   +8\inner{u}{\p_s u}\xi^\prime
   +8\inner{\p_s u}{\xi} u^\prime
   +8\inner{u}{\p_s\xi} u^\prime
   +8\inner{u}{\xi}\p_s u^\prime
   .
\end{split}
\end{equation}
Observe that in $\abs{u}^2$ and in $\inner{\p_s u}{\xi}$
the circle variable $\tau$ has been integrated out.

\boldmath
\subsection{Lagrangian}\label{sec:Lagrangian}
\unboldmath

The \textbf{non-local Lagrangian action}
$\Bb$ on $\ufrak_1\supset \Ll^\times\Zfrak$, see~(\ref{eq:u1-U1}),
is the sum
\begin{equation}\label{eq:Bb}
\begin{split}
   \Bb(u):
   ={\color{magenta}\,\Kk(u)}-{\color{cyan}\,\Uu(u)}+\Mm(u)
   =
{\color{magenta}\,
   4\abs{u}^2 \tfrac{\abs{u^\prime}^2}{2}
}
   -
{\color{cyan}\,
   \tfrac{-1}{\abs{u}^2}
}
   +\Theta_u u^\prime
\end{split}
\end{equation}
of a kinetic, a potential, and an electro-magnetic part,
as mentioned after~(\ref{eq:Bb-intro}).
For details see~\cite[\S 4.2]{Frauenfelder:2026b}
where also the $L^2$-gradient $\grad\Bb$ is calculated.
The \textbf{downward \boldmath$L^2$-gradient equation} of $\Bb$
along a basic path $u\colon\R\to\Ll^\times\C$~is
\begin{equation*}
\begin{split}
   0
   &=\p_su+\grad\Bb|_u
\\
   &=\p_s u
{\color{magenta}\,
   -\,4\abs{u}^2u^{\prime\prime}
   +4\abs{u^\prime}^2u
}
   -
{\color{cyan}\,
   \tfrac{2u}{\abs{u}^4}
}
   +\grad\Mm|_{u}
   .
\end{split}
\end{equation*}
The linearization at $u$ is the \textbf{parabolic operator}
\begin{equation}\label{eq:D_u^0}
   D_u^0:=
   \p_s+A^0_u\colon\hh^1\to\hh^0
\end{equation}
where $A^0_u$
is the sum of three Hessians provided
by~\cite[(B.47), Le.\,B.3]{Frauenfelder:2026d}
\begin{equation}\label{eq:A_u^0}
\small
\begin{split}
   &A^0_u\xi
   :=\left({\color{magenta}\, K_u}- {\color{cyan}U_u}+M_u\right)\xi
\\
   &= 
{\color{magenta}\,
   -4\abs{u}^2\xi^{\prime\prime} 
   -8\inner{u}{\xi} u^{\prime\prime}
   +8\inner{u^\prime}{\xi^\prime}u
   +4\abs{u^\prime}^2\xi
}
{\color{cyan}\,
   -\tfrac{2\xi}{\abs{u}^4}
   +\tfrac{8\inner{u}{\xi}u}{\abs{u}^6}
}
   +M_u\xi
\\
   &=
{\color{brown}
   -4\abs{u}^2\xi^{\prime\prime}
   +
   4\abs{u^\prime}^2\xi
   -\tfrac{2\xi}{\abs{u}^4}
   +M_u\xi
}
{\color{gray}
   \;-\;8\inner{u}{\xi} u^{\prime\prime}
   -8\inner{u^{\prime\prime}}{\xi}u
   +\tfrac{8\inner{u}{\xi}u}{\abs{u}^6}
}
\end{split}
\end{equation}
where we integrated by parts the penultimate term.

\begin{remark}\label{rem:parabolic-symmetric}
Being a Hessian the magnetic term $M_u=M_u^*$ is $L^2$-symmetric.
As the Hessian $A_u^0$ is slice-wise $L^2$-symmetric,
the \textbf{formal adjoint} to $D_u^0$ is
$$
   (D_u^0)^*=-\p_s+A_u^0\colon \hh^1\to\hh^0
   .
$$
This follows by partial integration so $\p_s$ in $D_u^0$
becomes $-\p_s$ in $(D_u^0)^*$.
\end{remark}

\boldmath
\subsection{Hamiltonian}
\unboldmath

The \textbf{non-local Hamiltonian action}
$\Aa$ on $U_1=u_1\times h_1\supset T^* \Ll^\times\Zfrak$,
see~(\ref{eq:u1-U1}) and~(\ref{eq:Aa-intro}), is given
by~\footnote{
  Notational collision: $\Kk^*$ is not the adjoint, but the Legendre
  dual, of the kinetic energy~$\Kk$.
  }
\begin{equation}\label{eq:Aa}
\begin{split}
   \Aa(u,v):
   &=\INNER{v+\Theta_u}{u^\prime}-\Hh(u,v)
\\
   &=\INNER{v+\Theta_u}{u^\prime}
   -{\color{magenta}\,\Kk^*(u,v)}-{\color{cyan}\,\Uu(u)}
\\
   &=
   \INNER{v}{u^\prime}
   +\Mm(u)
   -
{\color{magenta}
   \tfrac{\abs{\eta}^2}{8\abs{z}^2} 
}
   -
{\color{cyan}
   \tfrac{-1}{\abs{z}^2}
   .
}
\end{split}
\end{equation}
For details see~\cite[\S 5.4]{Frauenfelder:2026b}
and also~\cite[\S 2.3]{Frauenfelder:2026d}
where also the $L^2$-gradient $\grad\Aa$ is calculated to be used next.
The \textbf{downward \boldmath$L^2$-gradient equation} of $\Aa$
along a basic path of loops $w=(u,v)\colon\R\to\Ll^\times\C\times\Ll\C$
is given by
\begin{equation*}
\begin{split}
   0
   &=\p_s(u,v)+\grad\Aa|_{(u,v)}
\\
   &=
   \left(\p_s+J_0\p_\tau\right)
   \begin{pmatrix}u\\v\end{pmatrix}
   +
   \begin{pmatrix}\grad\Mm|_u-{\color{cyan}\grad\Uu|_u}\\0\end{pmatrix}
   -
{\color{magenta}
   \grad\Kk^*|_{(u,v)}
}\\
   &=
   \begin{pmatrix}
   \p_s u-v^\prime+\grad\Mm|_u-{\color{cyan}\tfrac{2u}{\abs{u}^4}}
   +
{\color{magenta}
   \tfrac{\abs{v}^2}{4\abs{u}^4}\, u
}
   \\
   \p_s v+\left(u^\prime
{\color{magenta}
   -\tfrac{1}{4\abs{u}^2} v
}
   \right)
   \end{pmatrix}
   .
\end{split}
\end{equation*}
The linearization at $(u,v)$ is is the \textbf{elliptic operator}
\begin{equation*}
\begin{split}
   D^1_{u,v}
   :=\p_s+A^1_{u,v}
   \colon
   \HH^1\to\HH^0
   ,\qquad
   A^1_{u,v}
   :=J_0\p_\tau+\diag(M_u,0)-H_{u,v}
   ,
\end{split}
\end{equation*}
where $H_{u,v}=\Hess\,\Hh^{(u,v)}$ in the notation
of~\cite{Frauenfelder:2026d} and the magnetic Hessian $M_u$ is
the monster term in~\cite[Le.\,B.3]{Frauenfelder:2026d}.
Explicitly $D^1_{u, v}$ is of the form
\begin{equation*}
\begin{split}
   &
   \begin{pmatrix} \p_s\xi\\\p_s\eta\end{pmatrix}
   +\begin{pmatrix} -\eta^\prime\\\xi^\prime\end{pmatrix}
   +\begin{pmatrix} M_u\xi\\0\end{pmatrix}
   -
   \begin{pmatrix}
{\color{magenta}
   \tfrac{{\color{cyan}8}-\abs{ v}^2}{4\abs{u}^4}\,\xi
   -\tfrac{{\color{cyan}8}-\abs{v}^2}{\abs{u}^6}\inner{u}{\xi}\, u
   -\frac{\inner{v}{\eta}}{2\abs{u}^4}\, u
}
   \\
{\color{magenta}
   -\frac{\inner{u}{\xi}}{2\abs{u}^4}\,  v
   +\frac{1}{4\abs{u}^2}\eta
}
   \end{pmatrix}
\\
   &=
   \begin{pmatrix}
   \p_s\xi-\eta^\prime
   +M_u\xi
   -\tfrac{{\color{cyan}8}-\abs{v}^2}{4\abs{u}^4}\,\xi
   +\tfrac{{\color{cyan}8}-\abs{v}^2}{\abs{u}^6}\inner{u}{\xi}\, u
   +\frac{\inner{v}{\eta}}{2\abs{u}^4}\, u
   \\
   \p_s\eta
   +\left(\xi^\prime-\frac{1}{4\abs{u}^2}\eta
     +\frac{\inner{u}{\xi}}{2\abs{u}^4}\,  v\right)
   \end{pmatrix}
   =D^1_{u, v}\begin{pmatrix}\xi\\\eta\end{pmatrix}
   .
\end{split}
\end{equation*}

\begin{definition}\label{def:D_u^1}
[Linearized operator along canonical section $\iota$ in~(\ref{eq:can-iota})]
Set $A_u^1:=A_{\iota(u)}^1$ and $D_u^1:=D_{\iota(u)}^1$.
The operator $D_u^1=\p_s+A^1_u\colon\HH^1\to\HH^0$, namely
\begin{equation*}
\small
\begin{split}
   D^1_u\begin{pmatrix}\xi\\\eta\end{pmatrix}
   &=
    \begin{pmatrix}
   \p_s\xi -\eta^\prime
   +M_u\xi
{\color{cyan}\;
   -\tfrac{2}{\abs{u}^4}\,\xi
}
   +4\abs{u^\prime}^2 \xi
   +
{\color{cyan}\;
   \tfrac{8\inner{u}{\xi} }{\abs{u}^6}u
}
   -\tfrac{16\abs{u^\prime}^2\inner{u}{\xi}}{\abs{u}^2} u
   +\tfrac{2\inner{u^\prime}{\eta}}{\abs{u}^2}\, u
   \\
   \p_s\eta
   +
   \left(
   \xi^\prime
   -\tfrac{1}{4\abs{u}^2}\eta
   +\tfrac{2\inner{u}{\xi}}{\abs{u}^2}\,  u^\prime
   \right)
   \end{pmatrix}
\end{split}
\end{equation*}
is Fredholm by~\cite[Thm.\,A]{Frauenfelder:2026d};
recall Hypothesis~\ref{hyp:standing}.
\end{definition}

\section{Deformation}

Let $\eps>0$. For compactly supported vector fields
$\zeta=(\xi,\eta)$ along $\R\times\SS^1$ define
\begin{equation}\label{eq:eps-norms}
\begin{split}
    \norm{\zeta}_{0,2,\eps}:
   &=\left(\int_{-\infty}^\infty\int_0^1
   \left(\abs{\xi}^2+\eps^2\abs{\eta}^2\right) d\tau ds\right)^{1/2}
\\
    \norm{\zeta}_{1,2,\eps}:
   &=\biggl(\int_{-\infty}^\infty\int_0^1
   \bigl (
   \abs{\xi}^2+\eps^2\abs{\eta}^2
   +\eps^2\abs{\p_\tau\xi}^2+\eps^4\abs{\p_\tau\eta}^2
   \\
   &\quad
   +\eps^4\abs{\p_s\xi}^2+\eps^6\abs{\p_s\eta}^2
   \bigr) d\tau ds
   \biggr)^{1/2}
\end{split}
\end{equation}
and similarly for $\zeta=(\xi,\eta)$ along $\SS^1$, notation
$
   \abs{\zeta}_{0,2,\eps}
$
and
$
   \abs{\zeta}_{1,2,\eps}
$.
Note 
that
\begin{equation}\label{eq:0,2,eps-sum}
\begin{split}
   \norm{(\xi,\eta)}_{0,2,\eps}
   \le\norm{\xi}+\eps\norm{\eta}
   \le \sqrt{2}\norm{(\xi,\eta)}_{0,2,\eps}
\end{split}
\end{equation}
where $\norm{\cdot}$ is the $L^2$-norm.

\boldmath
\subsection{The $\eps$-gradient}\label{sec:eps}
\unboldmath

While the gradient $\grad\Aa$ is taken with respect to the
standard metric~$G=G^1$, we now rescale $G$
and utilize the corresponding gradient, namely
$$
   G^\eps
   :=
   \begin{pmatrix}
   1&0
   \\
   0&\eps^2
   \end{pmatrix}
   ,\quad
   \eps\in(0,1]
   ,\qquad
   {\grad}^\eps\Aa|_{(u,v)}
   =:\begin{pmatrix}X\\Y\end{pmatrix}
   .
$$
The components $X$ and $Y$ are determined as follows
\begin{equation*}
\begin{split}
   &\inner{X}{\xi}+\eps^2\inner{Y}{\eta}
   =G^\eps\left({\grad}^\eps\Aa|_{(u,v)},(\xi,\eta)\right)
   =d\Aa|_{(u,v)}\begin{pmatrix}\xi\\\eta\end{pmatrix}
\\
   &=\INNER{-v^\prime+\grad\Mm|_u
   -{\color{cyan}\tfrac{2u}{\abs{u}^4}}
   +\tfrac{\abs{v}^2}{4\abs{u}^4}\, u}{\xi}
   +\eps^2 \INNER{\eps^{-2}(u^\prime-\tfrac{1}{4\abs{u}^2} v)}{\eta}
\end{split}
\end{equation*}
where the final identity uses the differential $d\Aa$
as calculated in~\cite[Le.\,2.7]{Frauenfelder:2026d}
and we multiplied by $1=\eps^2\eps^{-2}$;
the $L^2$ inner products are over the cylinder $\R\times\SS^1$.
Reading off $X$ and $Y$ tells that
\begin{equation}\label{eq:motivation-iota}
   {\grad}^\eps\Aa|_{(u,v)}
   =\begin{pmatrix}-v^\prime+\grad\Mm|_u
   -{\color{cyan}\tfrac{2u}{\abs{u}^4}}
   +\tfrac{\abs{v}^2}{4\abs{u}^4}\, u
   \\
   \eps^{-2}(u^\prime-\tfrac{1}{4\abs{u}^2}v)
   \end{pmatrix}
   .
\end{equation}
To control the factor $\eps^{-2}$ motivates to define the
canonical embedding~(\ref{eq:can-iota}).

\boldmath
\subsection{Linearized operator $D_u^\eps$}
\unboldmath

The linearization of the $\eps$-gradient,
the $\eps$-Hessian operator, is given~by
$$
   A^\eps_{u,v}\begin{pmatrix}\xi\\\eta\end{pmatrix}
   =
   \begin{pmatrix}
   -\eta^\prime
   +M_u\xi-\tfrac{8-\abs{v}^2}{4\abs{u}^4}\,\xi
   +\tfrac{8-\abs{v}^2}{\abs{u}^6}\inner{u}{\xi}\, u
   +\frac{\inner{v}{\eta}}{2\abs{u}^4}\, u
   \\
   \eps^{-2}\left(\xi^\prime-\frac{1}{4\abs{u}^2}\eta
     +\frac{\inner{u}{\xi}}{2\abs{u}^4}\,  v\right)
   \end{pmatrix}
$$
acting on vector fields $\xi$, $\eta$ along loops $u$, $v$.

\begin{remark}\label{rmk:lin-eps}
Along the image of $\iota$ in~(\ref{eq:can-iota}) the linearized
operator is given by
\begin{equation}\label{eq:D_u^eps}
\small
\begin{split}
   &D^\eps_u (\xi,\eta) =\left(\p_s+A_u^\eps\right) (\xi,\eta)
\\
   &=
    \begin{pmatrix}
   \p_s\xi
{\color{red}\;
   -\eta^\prime
}
   +M_u\xi
{\color{cyan}\;
   -\tfrac{2}{\abs{u}^4}\,\xi
}
   +4\abs{u^\prime}^2 \xi
   +
{\color{cyan}\;
   \tfrac{8\inner{u}{\xi} }{\abs{u}^6}u
}
   -\tfrac{16\abs{u^\prime}^2\inner{u}{\xi}}{\abs{u}^2} u
{\color{red}\;
   +\tfrac{2\inner{u^\prime}{\eta}}{\abs{u}^2}\, u
}
   \\
   \p_s\eta
   +\eps^{-2}
   \left(
{\color{red}\;
   \xi^\prime
}
   -\tfrac{1}{4\abs{u}^2}\eta
{\color{red}\; 
  +\tfrac{2\inner{u}{\xi}}{\abs{u}^2}\,  u^\prime
}
   \right)
   \end{pmatrix}
   .
\end{split}
\end{equation}
and acts on vector fields $(\xi,\eta)\in\HH^1$ along cylinders
$\iota(u)=(u,v_u)$.
Here, as usual, we use the notation
$D^\eps_u:= D^\eps_{\iota(u)}$ and $A^\eps_u:=A^\eps_{\iota(u)}$.
Since the operator $D_u^1\colon\HH^1\to\HH^0$
in Definition~\ref{def:D_u^1}
is Fredholm, each operator $D_u^\eps\colon\HH^1\to\HH^0$
is Fredholm as well as follows by the rescaling argument
in~\cite[Rmk.\,3.1]{salamon:2006a}.
\end{remark}

\boldmath
\subsubsection{Formal adjoint}
\unboldmath

The $(0,2,\eps)$-norm is induced by the $(0,2,\eps)$-inner product on
$\HH^1$ defined by
$$
   \INNER{(\xi,\eta)}{(X,Y)}_{0,2,\eps}
   :=\INNER{\xi}{X}+\eps^2\INNER{\eta}{Y}
   .
$$
The \textbf{formal adjoint} operator of $D^\eps_u$ for the $(0,2,\eps)$-inner
product is defined by
$$
   (D^\eps_u)^*\colon \HH^1\to \HH^0
   ,\qquad
   \INNER{D^\eps_u \zeta}{Z)}_{0,2,\eps}
   =\INNER{\zeta}{(D^\eps_u)^* Z}_{0,2,\eps}
   ,
$$
for all $\zeta=(\xi,\eta)$ and $Z=(X,Y)$ in $\HH^1$.
Using integration by parts we calculate 
\begin{equation*}
\small
\begin{split}
   &\INNER{D^\eps_u\zeta}{Z}_{0,2,\eps}
   =\INNER{\left(\p_s+A_u^\eps\right)\zeta}{Z}_{0,2,\eps}
\\
   &\stackrel{{\color{gray}1}}{=}
   \INNER{
   \p_s\xi
   -{\color{red}\eta^\prime}
   +M_u\xi
{\color{cyan}\;
   -\tfrac{2}{\abs{u}^4}\,\xi
}
   +4\abs{u^\prime}^2 \xi
   +
{\color{cyan}\;
   \tfrac{8\inner{u}{\xi} }{\abs{u}^6}u
}
   -\tfrac{16\abs{u^\prime}^2\inner{u}{\xi}}{\abs{u}^2} u
   +\underline{\tfrac{2\inner{u^\prime}{{\color{red}\eta}}}{\abs{u}^2}\, u}}{X}
   \\
   &\quad
   +\eps^2
   \INNER{\p_s\eta
   +\eps^{-2}
   \left(
   {\color{red}\xi^\prime}
   -\tfrac{1}{4\abs{u}^2}\eta
   +\underline{\underline{
      \tfrac{2\inner{u}{{\color{red}\xi}}}{\abs{u}^2}\,  u^\prime
   }}
   \right)
   }
   {Y}
\\
   &\stackrel{{\color{gray}2}}{=}
   \INNER{\xi}
   {
   -\p_s X+M_uX
{\color{cyan}\;
   -\tfrac{2}{\abs{u}^4}\,X
}
   +4\abs{u^\prime}^2 X
   +
{\color{cyan}\;
   \tfrac{8\inner{u}{X}}{\abs{u}^6}u
}
   -{\color{red} Y^\prime}
   +\underline{\underline{
      \tfrac{2\inner{u^\prime}{{\color{red} Y}}}{\abs{u}^2}\, u
   }}
   }
   \\
   &\quad
   +\eps^2\INNER{\eta}
   {
   +\eps^{-2} {\color{red} X^\prime}
   +\eps^{-2}
   \underline{\tfrac{2\inner{u}{{\color{red} X}}}{\abs{u}^2}\, u^\prime}
   -\p_s Y
   }
\\
   &\stackrel{{\color{gray}3}}{=}
   \INNER{\begin{pmatrix}\xi\\\eta\end{pmatrix}}
   {\begin{pmatrix}
   -\p_sX -Y^\prime
   +M_u X
{\color{cyan}\;
   -\tfrac{2}{\abs{u}^4}\,X
}
   +4\abs{u^\prime}^2 X
   +
{\color{cyan}\;
   \tfrac{8\inner{u}{X} }{\abs{u}^6}u
}
   -\tfrac{16\abs{u^\prime}^2\inner{u}{X}}{\abs{u}^2} u
   +\underline{\underline{
      \tfrac{2\inner{u^\prime}{Y}}{\abs{u}^2}\, u
   }}
   \\
   -\p_sY
   +\eps^{-2}
   \left(
   X^\prime
   -\tfrac{1}{4\abs{u}^2}Y
   +\underline{\tfrac{2\inner{u}{X}}{\abs{u}^2}\,  u^\prime}
   \right)
   \end{pmatrix}}_{0,2,\eps}
\\
   &=\INNER{\left(-\p_s+A_u^\eps\right)\zeta}{Z}_{0,2,\eps}
   .
\end{split}
\end{equation*}
Equality~1 uses the formula for $D_u^\eps$ in Remark~\ref{rmk:lin-eps}.
Equality~2 uses $M_u^*=M_u$, see
Remark~\ref{rem:parabolic-symmetric},
and changes the {\color{red}red} terms from the first
to the second summand, or vice versa.
Let's see how this works for the doubly underlined term
\begin{equation}\label{eq:bhj5465bvvb}
\begin{split}
   \eps^2\INNER{
   \eps^{-2}
   \underline{\underline{
   \tfrac{2\inner{u}{{\color{red}\xi}}}{\abs{u}^2}\,u^\prime
   }}
   }
   {Y}
   &=\int_{-\infty}^\infty\tfrac{2}{\abs{u_s}^2}
   \INNER{\INNER{u_s}{\xi_s}u_s^\prime}{Y_s}
   \, ds
\\
   &=\int_{-\infty}^\infty\tfrac{2}{\abs{u_s}^2}
   \INNER{u_s}{\xi_s}\cdot\INNER{u_s^\prime}{Y_s}
   \, ds
\\
   &=\int_{-\infty}^\infty\tfrac{2}{\abs{u_s}^2}
   \INNER{\INNER{u_s^\prime}{Y_s}u_s}{\xi_s}
   \, ds
\\
   &=\INNER{
   \underline{\underline{
   \tfrac{2\inner{u^\prime}{{\color{red}Y}}}{\abs{u}^2}\,u
   }}
   }{\xi}
   .
\end{split}
\end{equation}

\begin{remark}\label{rem:D^eps}
This shows that the linearized operator and its formal adjoint
$$
   D^\eps_u=\p_s+A_u^\eps
   ,\qquad
   (D_u^\eps)^*=-\p_s+A_u^\eps
   ,
$$
only differ in the sign of $\p_s$.
\end{remark}

\boldmath
\subsection{Adiabatic Hamilton limit is Lagrange}
\unboldmath

\begin{lemma}\label{le:I-II}
Let $\eps\in(0,1]$.
A pair $(\xi,\eta)$ lies in $\ker D^\eps_u$ ($+$ sign),
respectively in $\ker (D^\eps_u)^*$ ($-$sign),
iff it solves the equations
\begin{align}
   0
   &=
   \pm\p_s\xi
{\color{red}
    -\eta^\prime
}
{\color{brown}
   +\tfrac{\inner{2u^\prime}{\eta}}{\abs{u}^2}\, u
}
   +M_u\xi
   \nonumber
   \\
   &\quad    \label{eq:I}
   -\tfrac{2}{\abs{u}^4}\,\xi
   +4\abs{u^\prime}^2 \xi
   +\tfrac{8}{\abs{u}^6}\inner{u}{\xi} u
   -\tfrac{16\abs{u^\prime}^2}{\abs{u}^2} \inner{u}{\xi} u
\\
   0
   &=   \label{eq:II}
   \pm\p_s\eta+\tfrac{\eps^{-2}}{4\abs{u}^2}
   \bigl(
{\color{red}
\underbrace{
   4\abs{u}^2\xi^\prime
   +8\inner{u}{\xi}\,  u^\prime
}_{=di|_u\xi=:\eta_\xi}
}
   -\eta
   \bigr)
   .
\end{align}
\end{lemma}

\begin{proof}
Remarks~\ref{rmk:lin-eps} and~\ref{rem:D^eps}.
\end{proof}
In the limit, as $\eps\to 0$, we expect that the factor at $\eps^{-2}$
vanishes in~(\ref{eq:II}), in symbols
$
   \eta
   =4\abs{u}^2\xi^\prime
   +8\inner{u}{\xi}\, u^\prime
$.

\boldmath
\subsubsection{Kernel of $D_u^0$}
\unboldmath

The following proposition leads to the crucial
identity~(\ref{eq:small-initial-value}) which enters
Definition~\ref{def:Tt_u^eps} of the kernel isomorphism $\Tt_u^\eps$.

\begin{proposition}\label{prop:eta-xi}
Let $\eps\in(0,1]$. There are the following equivalences
\begin{align*}
   \xi&\in\ker D^0_u
   &&\Leftrightarrow& D_u^\eps(\xi,\eta_\xi)&=(0,\p_s\eta_\xi)
\\
   \xi&\in\ker (D^0_u)^*
   &&\Leftrightarrow& (D_u^\eps)^*(\xi,\eta_\xi)&=(0,-\p_s\eta_\xi)
   .
\end{align*}
\end{proposition}

\begin{proof}
The right hand side of~(\ref{eq:I}) for $\eta=\eta_\xi$ is
component one of $D_u^\eps(\xi,\eta_\xi)$ ($+$ sign),
respectively $(D_u^\eps)^*(\xi,\eta_\xi)$ ($-$ sign).
Use the identities~(\ref{eq:eta_xi}) for $\eta_\xi$ and
$\eta_\xi^\prime$ to get equality 1 in the following
\begin{equation*}
\begin{split}
   &\pm\p_s\xi -\eta_\xi^\prime
   +M_u\xi
   -\tfrac{2}{\abs{u}^4}\,\xi
   +4\abs{u^\prime}^2 \xi
   \tfrac{8}{\abs{u}^6}\inner{u}{\xi} u
   -\tfrac{16\abs{u^\prime}^2}{\abs{u}^2} \inner{u}{\xi} u
   +\tfrac{2\inner{u^\prime}{\eta_\xi}}{\abs{u}^2}\, u
\\
   &\stackrel{{\color{gray}1}}{=}
   \pm\p_s\xi
   -4\abs{u}^2\xi^{\prime\prime}-8\inner{u}{\xi} u^{\prime\prime}
   +M_u\xi
   -\tfrac{2}{\abs{u}^4}\,\xi
   +4\abs{u^\prime}^2 \xi
   \\
   &\quad
   +\tfrac{8}{\abs{u}^6}\inner{u}{\xi} u
{\color{gray}\;
   -\tfrac{16\abs{u^\prime}^2}{\abs{u}^2} \inner{u}{\xi} u
}
   +8\inner{u^\prime}{\xi^\prime} u
{\color{gray}\;
   +\tfrac{16\abs{u^\prime}^2}{\abs{u}^2}\inner{u}{\xi} u
}
\\
   &\stackrel{{\color{gray}2}}{=}
   \pm\p_s\xi+A_u^0\xi
   \quad
   \text{$\stackrel{+}{=}D_u^0\xi$ and
   $\stackrel{-}{=}(D_u^0)^*$ by~\S\ref{sec:Lagrangian}.}
\end{split}
\end{equation*}
Equality 2 uses formula~(\ref{eq:A_u^0}) for $A_u^0$.
The right hand side of~(\ref{eq:II}) for $(\xi,\eta)=(\xi,\eta_\xi)$
is $\pm\p_s\eta$.
This proves Proposition~\ref{prop:eta-xi}.
\end{proof}

\boldmath
\subsubsection{Kernel of $D_u^\eps$}
\label{sec:hjbhj547}
\unboldmath

Let $(\xi,\eta)$ be in $\ker D_u^\eps$ ($+$ sign), respectively
$\ker (D_u^\eps)^*$ ($-$ sign).
Solve the second equation~(\ref{eq:II}) for $\eta$
and take the $\tau$-derivative to obtain
\begin{equation*}
\begin{split}
   \eta
   &=\pm\eps^2 4\abs{u}^2\p_s\eta
   +4\abs{u}^2\xi^\prime+8\INNER{u}{\xi} u^\prime
\\
   \eta^\prime
   &=\pm\eps^2 4\abs{u}^2\p_s\eta^\prime 
   +4\abs{u}^2\xi^{\prime\prime}
   +8\inner{u}{\xi}\, u^{\prime\prime}
   .
\end{split}
\end{equation*}
Use these identities in the first equation~(\ref{eq:I}) to see that $\xi$
almost lies in $\ker D_u^0$, respectively $\ker (D_u^0)^*$, indeed
\begin{equation}\label{eq:almost-ker-D^0}
\small
\begin{split}
   0
   &=
   \pm\p_s\xi
{\color{red}\;
   -4\abs{u}^2\xi^{\prime\prime}
   -8\inner{u}{\xi}\, u^{\prime\prime}
}
{\color{brown}
   +\tfrac{\inner{2u^\prime}{4\abs{u}^2\xi^\prime}}{\abs{u}^2}\, u
\underline{\;
   +\tfrac{\inner{2u^\prime}{8\inner{u}{\xi}\, u^\prime}}{\abs{u}^2}\, u
}
}
   \\
   &\quad
   +M_u\xi
   -\tfrac{2}{\abs{u}^4}\,\xi
   +4\abs{u^\prime}^2 \xi
   +\tfrac{8}{\abs{u}^6}\inner{u}{\xi} u
\underline{\;
   -\tfrac{16\abs{u^\prime}^2}{\abs{u}^2} \inner{u}{\xi} u
}
{\color{red}
   \,\mp\, \eps^2 4\abs{u}^2\p_s\eta^\prime
}
   \\
   &\quad
{\color{brown}
   \,\pm\, 8\eps^2\INNER{u^\prime}{\p_s\eta} u
}
\\
   &=
   (\pm\p_s+A_u^0)\xi
   \mp\eps^2 4\abs{u}^2\p_s\eta^\prime
   \pm8\eps^2\INNER{u^\prime}{\p_s\eta} u
\end{split}
\end{equation}
where $\p_s+A_u^0=D_u^0$ and $-\p_s+A_u^0=(D_u^0)^*$.
Equality one is~(\ref{eq:I}) with $\eta$ and $\eta^\prime$ replaced
according to~(\ref{eq:II}) and its $\tau$-derivative, respectively.
After equality one the two underlined summands cancel.
The last identity follows by integrating by parts term four in the sum
and then comparing with formula~(\ref{eq:D_u^0}) for $D_u^0$.
Formula~(\ref{eq:almost-ker-D^0}) for $D_u^0\xi$
plays a crucial role in the proof of Theorem~\ref{thm:surj-1-hat}.

\boldmath
\subsubsection{Equivalence of Morse condition}
\unboldmath

\begin{corollary}[to Proposition~\ref{prop:eta-xi}
and \S\ref{sec:hjbhj547}]
\label{cor:kernels}
The kernel of the parabolic Hessian $A_u^0$ and the kernel of the
elliptic Hessian $A_u^1$ are of the same dimension.
\end{corollary}

\begin{proof}
a) Assume $(\xi,\eta)\in\ker A_u^\eps$.
Then $\xi\in\ker A_u^0$
by~(\ref{eq:almost-ker-D^0})
(the $\p_s\eta$-terms are absent for the Hessian).
b) Assume $\xi\in\ker A_u^0$.
Then $(\xi,\eta_\xi)\in\ker A_u^\eps$
by Proposition~\ref{prop:eta-xi} (all $\p_s$-terms are absent for the
Hessian).
\end{proof}

\newpage 
\boldmath
\section{Surjectivity of \boldmath$D_u^0$ transfers to
$D_u^\eps$}
\label{sec:surjectivity-section}
\unboldmath

\boldmath
\subsection{Fundamental estimate}
\unboldmath

The following is a rather coarse and simplistic version
of the fundamental $L^p$-estimate~\cite[Thm.\,3.2]{salamon:2006a}.
The latter has  $\eps^2\norm{\eta}$ on the right hand side, as opposed
to only $\norm{\eta}$ here, achieved
by a much refined analysis: splitting $\zeta$ into two components
and applying parabolic and elliptic estimates to
each component separately. For our purpose to prove a kernel
isomorphism, Theorem~\ref{thm:kernel-isomorphism},
the following $L^2$-estimate suffices. It is essentially obtained by
integration by parts combined with the inequalities of Cauchy-Schwarz
and Young.

\begin{proposition}\label{prop:4.1.6-fundamental-est}
Let $u$ be a basic path.
Then there is a constant $\kappa_u>0$ such that, for
every $\eps\in(0,1]$ and every
$\zeta=(\xi,\eta)\in C_0^\infty(\R\times\SS^1,\C^2)$, 
it 
holds
\begin{equation*}
\begin{split}
   \tfrac{1}{\eps}\bigl\|\tfrac{1}{4\abs{u}^2}\left(di|_u\xi-\eta\right)\bigr\|
   &+\Norm{\p_s\xi}
   +\Norm{\eta^\prime}+\eps\Norm{\p_s\eta}
\\
   &\le \kappa_u
   \bigl(\Norm{D_u^\eps(\xi,\eta)}_{0,2,\eps}
   +\Norm{\xi}
   +
   \Norm{\eta}
   \bigr)
   .
\end{split}
\end{equation*}
The formal adjoint operator ${D_u^\eps}^*$, see Remark~\ref{rem:D^eps},
satisfies the same estimate.
\end{proposition}

By~(\ref{eq:eta_xi}) the linearization of the canonical loop embedding
$i$ partners with~$\eta$ as~follows
\begin{equation}\label{eq:di-eta}
   di|_u\xi-\eta
   =
   4\abs{u}^2\xi^\prime+8\inner{u}{\xi} u^\prime-\eta
   =4\abs{u}^2\left(
   \xi^\prime-\tfrac{1}{4\abs{u}^2}\eta
   +\tfrac{8\inner{u}{\xi}}{4\abs{u}^2}u^\prime
   \right)
   .
\end{equation}

\begin{proof}
We prove the case of the adjoint operator.
Let $\abs{u}=\abs{u_s}$ be the slice-wise $L^2$ norm.
Abbreviate $(\tilde\xi,\tilde\eta)={D_u^\eps}^*\zeta$, then
\begin{equation*}
\begin{split}
   &\Norm{{D_u^\eps}^*\zeta}_{0,2,\eps}^2
   =\norm{\tilde\xi}^2+\eps^2\norm{\tilde\eta}^2
\\
   &=\Bigl\|
   -\p_s\xi
   -\eta^\prime
   +
\overbrace{
   M_u \xi
   -\tfrac{2}{\abs{u}^4}\,\xi
   +4\abs{u^\prime}^2 \xi
   +
   \tfrac{8\inner{u}{\xi} }{\abs{u}^6}u
   -\tfrac{16\abs{u^\prime}^2\inner{u}{\xi}}{\abs{u}^2} u
}^{=:-N_u\xi}
   +\tfrac{2\inner{u^\prime}{\eta}}{\abs{u}^2}\, u
   \Bigr\|^2
   \\
   &\quad
   +\eps^2\Norm{-\p_s\eta
   +\eps^{-2}
   \left(
   \xi^\prime
   -\tfrac{1}{4\abs{u}^2}\eta
   +\tfrac{2\inner{u}{\xi}}{\abs{u}^2}\,  u^\prime
   \right)}^2
\\
   &\stackrel{\color{gray}2}{=}
   \Norm{\p_s\xi}^2
   +\Norm{-\eta^\prime
   -N_u\xi
   +\tfrac{2\inner{u^\prime}{\eta}}{\abs{u}^2}\, u}^2
   +2\INNER{-\p_s\xi}{   -\underline{{\color{red}\eta^\prime}}
   -N_u\xi
   +\tfrac{2\inner{u^\prime}{\eta}}{\abs{u}^2}\, u}
   \\
   &\quad
   +\eps^2\Norm{\p_s\eta}^2
   +\tfrac{1}{\eps^2}\Norm{\xi^\prime
   -\tfrac{\eta}{4\abs{u}^2}
   +\tfrac{2\inner{u}{\xi}}{\abs{u}^2}\,  u^\prime}^2
   -2\Bigl\langle\p_s\eta, \underline{{\color{red}\xi^\prime}}
   -\tfrac{\eta}{4\abs{u}^2}
   +
   \tfrac{2\inner{u}{\xi}}{\abs{u}^2}\,  u^\prime
   \Bigr\rangle
\\
   &\stackrel{\color{gray}3}{=}
{\color{cyan}
   \Norm{\p_s\xi}^2+\eps^2 \Norm{\p_s\eta}^2
   +\Norm{\eta^\prime}^2
   +\eps^{-2}\Norm{\xi^\prime
      -\tfrac{1}{4\abs{u}^2}\eta
      +\tfrac{2\inner{u}{\xi}}{\abs{u}^2}\,  u^\prime}^2
}
   \\
   &\quad
{\color{cyan}
   +\Norm{-N_u\xi
   +\tfrac{2\inner{u^\prime}{\eta}}{\abs{u}^2}\, u}^2
}
   +2\Bigl\langle-\p_s\xi,
   \underbrace{ -N_u\xi}_{S_1}
   +2\underbrace{\tfrac{\inner{u^\prime}{\eta}}{\abs{u}^2}\, u}_{S_2}
   \Bigr\rangle
   \\
   &\quad
   -2\Bigl\langle\eta^\prime,
   \underbrace{ -N_u\xi}_{S_3}
   +2\underbrace{\tfrac{\inner{u^\prime}{\eta}}{\abs{u}^2}\, u}_{S_4}
   \Bigr\rangle
   -2\Bigl\langle\p_s\eta,
   -\underbrace{\tfrac{1}{4\abs{u}^2}\eta}_{S_5}
   +2
   \underbrace{\tfrac{\inner{u}{\xi}}{\abs{u}^2}\,  u^\prime}_{S_6}
   \Bigr\rangle
   .
\end{split}
\end{equation*}
In equality 3 the two underlined terms cancel after
integration by parts of the $s$-variable.
There is a constant $c_u=c_u(u,u^\prime)>0$ such that the following holds.

\smallskip\noindent
\textit{Term $S_1$.}
Integrate by parts, then use Cauchy-Schwarz, then Young to get
$$
   2\INNER{\p_s\xi}{N_u\xi}
   =-2\inner{\xi}{(\p_s N_u)\xi+N_u\p_s\xi}
   \ge {\color{cyan}-\tfrac{1}{4}\Norm{\p_s\xi}^2}
   -c_u^2\Norm{\xi}^2
   .
$$
\textit{Term $S_2$.}
Do \underline{not} integrate by parts, but use Young's inequality to get
\begin{equation*}
\begin{split}
   -4\INNER{\p_s\xi}{\tfrac{\inner{u^\prime}{\eta}}{\abs{u}^2}\, u}
   \ge-\Norm{\p_s\xi}\cdot c_u\Norm{\eta}
   \ge
   {\color{cyan}-\tfrac{1}{4}\Norm{\p_s\xi}^2}
   -c_u^2\Norm{\eta}^2
   .
\end{split}
\end{equation*}
\textit{Term $S_3$.}
Using again Young
$
   2\INNER{\eta^\prime}{N_u\xi}
   \ge-\Norm{\eta^\prime}\cdot c_u\Norm{\xi}
   \ge
   {\color{cyan}-\tfrac{1}{4}\Norm{\eta^\prime}^2}
   -c_u^2\Norm{\xi}^2
$.

\smallskip\noindent
\textit{Term $S_4$.}
We evaluate pointwise at $s\in\R$, we pull out from the
$L^2(\SS^1,\C)$-inner product a factor and then integrate $\tau$ by parts
to obtain a \emph{positive} term
\begin{equation*}
\begin{split}
   -4\INNER{\eta_s^\prime}{\tfrac{\inner{u_s^\prime}{\eta_s}}{\abs{u_s}^2}\, u_s}
   =\tfrac{4\inner{u_s^\prime}{\eta_s}}{\abs{u_s}^2}
   \INNER{-\eta_s^\prime}{u_s}
   ={\color{cyan}\tfrac{4\inner{u_s^\prime}{\eta_s}^2}{\abs{u_s}^2}}
   .
\end{split}
\end{equation*}
\textit{Term $S_5$.}
Integrating $s$ by parts the term
$\inner{\p_s\eta}{\tfrac{1}{2\abs{u}^2}\eta}$
results in
\begin{equation*}
\begin{split}
   \INNER{\p_s\eta}{\tfrac{1}{2\abs{u}^2}\eta}
   &=-\tfrac12\INNER{\eta}{\p_s\left((\abs{u}^2)^{-1}\eta\right)}
   =\tfrac12\INNER{\eta}{\tfrac{2\inner{u}{\p_s u}}{\abs{u}^4}\eta}
   -\tfrac12\INNER{\eta}{\tfrac{1}{\abs{u}^2}\p_s\eta}
   .
\end{split}
\end{equation*}
Bringing the final summand to the left hand side we obtain
\begin{equation*}
\begin{split}
   \INNER{\p_s\eta}{\tfrac{1}{\abs{u}^2}\eta}
   &=\INNER{\eta}{\tfrac{\inner{u}{\p_s u}}{\abs{u}^4}\eta}
   \ge -\Bigl(\sup_s\tfrac{\inner{u_s}{\p_s u_s}}{\abs{u_s}^4}\Bigr)
   \norm{\eta}^2
   \ge-c_u^2\Norm{\eta}^2
   .
\end{split}
\end{equation*}
\textit{Term $S_6$.} Integration by parts of the $s$-variable yields
the first equality
\begin{equation*}
\begin{split}
   &-4\int_{-\infty}^\infty
   \INNER{\p_s\eta_s}{\tfrac{\inner{u_s}{\xi_s}}{\abs{u_s}^2}\,  u_s^\prime} ds
\\
   &=4\int_{-\infty}^\infty
   \INNER{\eta_s}{\p_s\left(\tfrac{\inner{u_s}{\xi_s}}{\abs{u_s}^2}\,
      u_s^\prime\right)} ds
\\
   &\ge4\int_{-\infty}^\infty-\Abs{\eta_s}
   \Abs{
   \tfrac{\inner{\p_s u_s}{\xi_s}+\inner{u_s}{\p_s\xi_s}}
      {\abs{u_s}^2}\, u_s^\prime
   -\tfrac{2\inner{u_s}{\p_su_s}\inner{u_s}{\xi_s}}{\abs{u_s}^4}\, u_s^\prime
   +\tfrac{\inner{u_s}{\xi_s}}{\abs{u_s}^2}\, \p_su_s^\prime
   }
   ds
\\
   &\ge \int_{-\infty}^\infty
   -c_u\Abs{\eta}\cdot\Abs{\p_s\xi}
   -c_u{\color{red}\Abs{\eta}\cdot\Abs{\xi}}
   \, ds
\\
   &\ge 
   {\color{cyan}-\tfrac{1}{4}\norm{\p_s\xi}^2}
   -c_u^2\norm{\eta}^2
   -c_u\left(\norm{\eta}^2+\norm{\xi}^2\right)
   .
\end{split}
\end{equation*}
This proves Proposition~\ref{prop:4.1.6-fundamental-est}.
\end{proof}

\newpage
\boldmath
\subsection{Invertible operator $T$}
\unboldmath

We introduce and analyze the invertible operator
$T=\1-\eps^\alpha L_u\colon W^{2,2}(\SS^1,\C)\to L^2$ which
appears, for $\alpha=2$, in the orthogonal
projection~(\ref{eq:pi_eps^perp}) and, for $\alpha=\frac{4}{3}$,
in the projection $\pi_\eps$ in~(\ref{eq:pi_eps}) for which the
adiabatic limit analysis goes through.

In~\cite[(139)]{salamon:2006a} this part was much simpler since
there the commutator $[T,\Nabla{\tau}]=0$ vanished
due to the fact that the gradient was taken with respect to the
induced metric, not a different one as in the present text; 
cf. Corollary~\ref{cor:NablaNabla-invertible}.

\boldmath
\subsubsection{Definition and positivity of $T$}
\unboldmath

\begin{lemma}\label{le:L_u>=0}
Let $u\in W^{2,2} =W^{2,2}(\SS^1,\C)$.
Then $L_u\colon W^{2,2}\to L^2$ defined by
\begin{equation}\label{eq:L_u}
\begin{split}
   L_u:
   &=16\abs{u}^4\p_\tau\p_\tau
   +32\abs{u}^2u(u^{\prime\prime})^*
   +32\abs{u}^2u^{\prime\prime}u^*
   -64\abs{u^\prime}^2uu^*
\\
   &=:(4\abs{u}^2)^2\p_\tau\p_\tau
   +\ell_u
   \qquad\qquad\;\;\,
   u^*:=\inner{u}{\cdot}
\\
   \ell_u X
   &=
   32\abs{u}^2\inner{u^{\prime\prime}}{X} u
   +32\abs{u}^2\inner{u}{X} u^{\prime\prime}
   -64\abs{u^\prime}^2\inner{u}{X}u
\end{split}
\end{equation}
is bounded and negative semi-definite,
i.e. $\inner{L_uX}{X}\le0$ $\forall X\in W^{2,2}$.
It holds
\begin{equation}\label{eq:L_uX}
\begin{split}
   L_u X
   &=4\abs{u}^2\eta_X^\prime-8\inner{u^\prime}{\eta_X}\, u
   =\left(4\abs{u}^2+8\inner{u}{\cdot}\, u\right)\p_\tau I_u X
   =:D_\tau I_u X
   .
\end{split}
\end{equation}
For $\eta_X:=I_uX:=di|_u X$ and $\eta_X^\prime$ see~(\ref{eq:eta_xi}).
And $L_u=D_\tau I_u$ appears in~(\ref{eq:L_u-77}).
\end{lemma}

\begin{proof}
The bound $c$ of the operator depends on the $W^{2,2}$ norm of $u$.
We show that $-L_u$ is positive semi-definite. By definition of $L_u$
we get
\begin{equation}\label{eq:jbjbj867}
\small
\begin{split}
   &-\inner{L_uX}{X}
\\
   &=16\Bigl(
   -\abs{u}^4\inner{X^{\prime\prime}}{X}
   -4\abs{u}^2\inner{u}{X}\inner{u^{\prime\prime}}{X}
   +4\abs{u^\prime}^2\inner{u}{X}^2
   \Bigr)
\\
   &\stackrel{{\color{gray}2}}{=}
   16\Bigl(
   \abs{u}^4\abs{X^\prime}^2
   +4\underbrace{\abs{u}^2\inner{u}{X}
   \inner{{\color{cyan}u^\prime}}{{\color{cyan}X^\prime}}}
   _{\INNER{\sqrt{2}\inner{u}{X} {{\color{cyan}u^\prime}}}{\tfrac{1}{\sqrt{2}}\abs{u}^2{\color{cyan}X^\prime}}}
   +4\abs{u^\prime}^2\inner{u}{X}^2
   \Bigr)
\\
   &\gtreqless
   \abs{u}^4\abs{X^\prime}^2
   \mp4\abs{u^\prime}^2\inner{u}{X}^2
   \mp\abs{u}^4\abs{X^\prime}^2
   +4\abs{u^\prime}^2\inner{u}{X}^2
\\
   &
   \begin{cases}
     \ge 0
     \\
     \le\abs{u}^4\abs{X^\prime}^2+4\abs{u^\prime}^2\inner{u}{X}^2
   \end{cases}
   .
\end{split}
\end{equation}
The second equality uses integration by parts on the first three
summands. Equality three uses Cauchy-Schwarz followed by
Young's inequality in the form $ab\ge-\frac{a^2}{2}-\frac{b^2}{2}$
or $ab\le \frac{a^2}{2}+\frac{b^2}{2}$.
To see the identity one in~(\ref{eq:L_uX}) just replace
$\eta_X$ and $\eta_X^\prime$ according to~(\ref{eq:eta_xi})
and integrate once by parts, namely
$-\inner{u^\prime}{\xi^\prime}\, u=\inner{u^{\prime\prime}}{\xi}\, u$,
to get to the formula  for $L_u X$ in~(\ref{eq:L_u}).
To get identity two integrate by parts.
This proves Lemma~\ref{le:L_u>=0}.
\end{proof}

\begin{corollary}\label{cor:1-L-invertible}
For $\eps>0$, $\alpha\in\R$,
and $L_u$ as in~(\ref{eq:L_u}-\ref{eq:L_uX}) the operator
\begin{equation}\label{eq:T}
   T:=\1-\eps^\alpha D_\tau I_u
   =\1-\eps^\alpha L_u
   =\1-\eps^\alpha 16\abs{u}^4\p_\tau^2-\eps^\alpha \ell_u
   \colon W^{2,2}\to L^2
\end{equation}
is positive, thus invertible.
Analogously along the cylinder $\R\times\SS^1$; cf~(\ref{eq:cylinder}).
\end{corollary}

\begin{proof}
True since $\1>0$ and $-\eps^\alpha L_u\ge 0$ by Lemma~\ref{le:L_u>=0}.
\end{proof}

\boldmath
\subsubsection{Derivative eater}
\label{sec:Lemma 4.1.5}
\unboldmath

\begin{lemma}\label{le:4.1.5}
Let $u$ be in $\Ll^\times\Zfrak$ or a basic path.
Let $\alpha>0$ be a constant. Then there exists a constant
$\eps_0=\eps_0(u,\alpha)\in(0,1]$,\footnote{
  If $\abs{u^\prime}\not=0$, the value is
  $\eps_0:=\left(128\abs{u}^2\abs{u^\prime}^2\right)^{-2/\alpha}$
  and it is $\eps_0=\infty$ otherwise.
}
such that for any $\eps\in(0,\eps_0)$ there are the $L^2$-estimates
(left column over the domain $\SS^1$, right column over $\R\times\SS^1$)
\begin{align*}
   \abs{T^{-1} \xi}
   &\le\abs{\xi}
   &
   \norm{T^{-1}\xi}
   &\le\norm{\xi}
   &
   &
\\
   \eps^{\alpha/2}\abs{T^{-1}\p_\tau\xi}
   &\le\tfrac{1}{4\abs{u}^2}\abs{\xi}
   &
   \eps^{\alpha/2}\norm{T^{-1}\p_\tau\xi}
   &\le\hat \gamma_u\norm{\xi}
   &
   \hat \gamma_u:=
   &\tfrac{1}{\inf_{s\in\R}4\abs{u_s}^2}
\\
   \eps^\alpha\abs{T^{-1}\p_\tau \p_\tau\xi}
   &\le\tfrac{1}{4\abs{u}^4}\abs{\xi}
   &
   \eps^\alpha\norm{T^{-1}\p_\tau \p_\tau\xi}
   &\le4\hat \gamma_u^2\norm{\xi}
   &
   &
\end{align*}
for every $\xi$ in $\Ll\C$, respectively
$C_0^\infty(\R\times \SS^1,\C)$.
Line one holds $\forall\eps>0$.
\end{lemma}

\begin{proof}
{\bf Circle case.} 
The proof of the $L^2(\SS^1)$ estimates has three steps.
We can invert $T=\1-\eps^\alpha L_u$ by Corollary~\ref{cor:1-L-invertible}.

\smallskip\noindent
{\bf 1.}
Pick $\xi$. Set
$
   X:=(\1-\eps^\alpha L_u)^{-1}\xi
$,
so that $\xi=X-\eps^\alpha L_u X$.
Then
$\tfrac12\abs{X}^2+\tfrac12\abs{\xi}^2
   \ge \inner{X}{\xi}
   =\abs{X}^2-\eps^\alpha\inner{X}{L_u X}
   \ge\abs{X}^2
$
by Lemma~\ref{le:L_u>=0}.

\smallskip\noindent
{\bf 2.} 
Pick $\xi$. Set
$
   Y:=T^{-1}\xi^\prime=(\1-\eps^\alpha L_u)^{-1}\xi^\prime
$,
so $\xi^\prime=Y-\eps^\alpha L_u Y$. Let $\delta>0$.
Then by Young's inequality, integration by parts, and substituting
$\xi^\prime$ we get
$$
   \tfrac{\delta\eps^\alpha}{2}\abs{Y^\prime}^2+\tfrac{1}{2\delta\eps^\alpha}\abs{\xi}^2
   \ge-\inner{\sqrt{\delta\eps^\alpha}Y^\prime}{\xi/\sqrt{\delta\eps^\alpha}}
   =\inner{Y}{\xi^\prime}
   =\abs{Y}^2-\eps^\alpha\inner{Y}{L_u Y}
   .
$$
Now substitute $-\eps^\alpha\inner{Y}{L_u Y}$ by $\eps^\alpha$ times
equality 2 in~(\ref{eq:jbjbj867}) to obtain
\begin{equation*}
\small
\begin{split}
   \tfrac{\delta\eps^\alpha}{2}\abs{Y^\prime}^2+\tfrac{1}{2\delta\eps^\alpha}\abs{\xi}^2
   \ge \abs{Y}^2
   +16\eps^\alpha
   \Bigl(
   \abs{u}^4\abs{Y^\prime}^2
   +4\abs{u}^2\inner{u}{Y}
   \inner{{\color{cyan}u^\prime}}{{\color{cyan}Y^\prime}}
   +4\abs{u^\prime}^2\inner{u}{Y}^2
   \Bigr)
   .
\end{split}
\end{equation*}
Multiply by $2$ and then subtract $\delta\eps^\alpha\abs{Y^\prime}^2$ to get
\begin{equation*}
\small
\begin{split}
   \tfrac{1}{\delta\eps^\alpha}\abs{\xi}^2
   &\ge2\abs{Y}^2-\delta\eps^\alpha\abs{Y^\prime}^2
   +32\eps^\alpha
   \bigl(
   \abs{u}^4\abs{Y^\prime}^2
   +4\underbrace{\abs{u}^2\inner{u}{Y}
   \inner{{\color{cyan}u^\prime}}{{\color{cyan}Y^\prime}}}
   _{\big\langle\sqrt{2\kappa}\inner{u}{Y} {{\color{cyan}u^\prime}},\tfrac{1}{\sqrt{2\kappa}}\abs{u}^2{\color{cyan}Y^\prime}\big\rangle}
   +4\abs{u^\prime}^2\inner{u}{Y}^2
   \bigr)
\\
   &\ge2\abs{Y}^2-\delta\eps^\alpha\abs{Y^\prime}^2
   +32\eps^\alpha
   \Bigl(
   (1-\tfrac{1}{\kappa})\abs{u}^4\abs{Y^\prime}^2
   +4(1-\kappa)\abs{u^\prime}^2\inner{u}{Y}^2
   \Bigr)
   \;\text{{\color{gray}set $\kappa=2$}}
\\
   &\ge2\abs{Y}^2-\delta\eps^\alpha\abs{Y^\prime}^2
   +16\eps^\alpha\abs{u}^4\abs{Y^\prime}^2
   -128\eps^\alpha\abs{u^\prime}^2\abs{u}^2\abs{Y}^2
\\
   &\ge\underbrace{(2-128\eps^\alpha\abs{u^\prime}^2\abs{u}^2)}
   _{\text{$\ge1$ for $\eps>0$ small}}
   \Abs{Y}^2
   +\underbrace{(16\abs{u}^4-\delta)}_{=0}\eps^\alpha\abs{Y^\prime}^2
   \quad\text{set $\delta=16\abs{u}^4$}
   .
\end{split}
\end{equation*}
Inequality two is by Young's inequality.
Inequality three uses $\kappa=2$. Then set $\delta=16\abs{u}^4$ in
order to obtain $16\abs{u}^4\eps^\alpha\abs{Y}^2\le \abs{\xi}^2$.

\smallskip\noindent
{\bf 3.}
The last estimate in 2. for $\delta=8\abs{u}^4$ yields
$
   8\abs{u}^4 \eps^\alpha\abs{Y^\prime}^2
   \le
   \tfrac{1}{8\abs{u}^4\eps^\alpha}\abs{\xi}^2
$, i.e.
$$
   \eps^\alpha\abs{\p_\tau T^{-1}\p_\tau\xi}
   \le\tfrac{1}{8\abs{u}^4}\abs{\xi}
   .
$$
Add zero and use the triangle inequality to get inequality one
\begin{equation*}
\small
\begin{split}
   \eps^\alpha\Abs{T^{-1}\p_\tau\p_\tau\xi}
   &\le
   \eps^\alpha\Abs{[T^{-1},\p_\tau]\p_\tau\xi}
   +\eps^\alpha\Abs{\p_\tau T^{-1}\p_\tau\xi}
\\
   &\le
   c_u\eps^{2\alpha} \Abs{T^{-1}\p_\tau\xi}
   +\tfrac{1}{8\abs{u}^4}\abs{\xi}
\\
   &\le
   \tfrac{c_u}{4\abs{u}^2} \eps^{\frac{3\alpha}{2}} \Abs{\xi}
   +\tfrac{1}{8\abs{u}^4}\abs{\xi}
   =\tfrac{1}{8\abs{u}^4}\abs{\xi}
   \bigl(2\abs{u}^2 c_u\eps^{\frac{3\alpha}{2}}+1\bigr)
   .
\end{split}
\end{equation*}
Inequality two is by the commutator Lemma~\ref{le:commutators},
inequality three by 2. above.

\smallskip\noindent
{\bf Cylinder case.} Integrating the, say second, circle estimate yields
\begin{equation}\label{eq:cylinder}
\begin{split}
   \eps^{\frac{\alpha}{2}}\norm{T^{-1}\xi^\prime}
   &=\left(\int_{-\infty}^\infty
   \left(\eps^{\frac{\alpha}{2}}\Abs{T^{-1}\xi_s^\prime}\right)^2 ds\right)^{\frac{1}{2}}
\\
   &\le
   \left(\int_{-\infty}^\infty
   \left(\tfrac{1}{4\abs{u_s}^2}\abs{\xi_s}\right)^2 ds\right)^{\frac{1}{2}}
   \le\sup_{s\in\R}\tfrac{1}{4\abs{u_s}^2}
   \left(\int_{-\infty}^\infty\abs{\xi_s}^2 ds\right)^{\frac{1}{2}}
   .
\end{split}
\end{equation}
The other cylinder estimates follow analogously.
This proves Lemma~\ref{le:4.1.5}.
\end{proof}

\boldmath
\subsubsection{Commutators}
\label{sec:commutators}
\unboldmath

\begin{lemma}\label{le:commutators}
Under the hypothesis of Lemma~\ref{le:4.1.5}
there are constants $C_1,\tilde C_1$ with
\begin{align*}
   \Abs{\left[\p_\tau , T^{-1}\right]\xi}
   &\stackrel{{\color{gray}1}}{\le}
   C_1 \eps^\alpha \Abs{T^{-1} \xi}
\\
   \Abs{\left[\p_\tau\p_\tau , T^{-1}\right]\xi}
   &\stackrel{{\color{gray}2}}{\le}
   \eps^\alpha C_1\left(\abs{T^{-1} \xi}+\abs{T^{-1} \xi^\prime}\right)
   \le
   \tilde C_1 \eps^{\frac{\alpha}{2}}\Abs{\xi}
\\
   \Abs{\left[M_u, T^{-1}\right]\xi}
   &\stackrel{{\color{gray}3}}{\le}
   \eps^\alpha C_1\left(\abs{T^{-1} \xi}+\abs{T^{-1} \xi^\prime}\right)
   \le
   \tilde C_1 \eps^{\frac{\alpha}{2}}\Abs{\xi}
\end{align*}
whenever $\eps\in(0,\eps_0)$ and $\xi\in\Ll\C$.
Here $M_u$ is from~(\ref{eq:A_u^0}).
In the cylinder case corresponding $L^2$-estimates continue to hold for
$\xi\in C_0^\infty(\R\times\SS^1,\C)$.
\end{lemma}

\begin{proof}
Since $4\abs{u}^2$ is a real number, in the cylinder case $u_s$ is a
function of $s\in\R$, it commutes with $\p_\tau$ and zero order
operators $B_u$, e.g. $\ell_u$, hence $T$, in symbols
\begin{equation}\label{eq:4u^2-commutes}
   \p_\tau4\abs{u}^2=4\abs{u}^2\p_\tau
   ,\qquad
   T4\abs{u}^2=4\abs{u}^2T
   .
\end{equation}

Let $T$ be defined by~(\ref{eq:T}).
As only $\ell_u$ depends on time $\tau$, we get
\begin{equation}\label{eq:T^-1^prime}
   (T^{-1})^\prime=-T^{-1}T^\prime T^{-1}
   =T^{-1}\eps^\alpha\ell_u^\prime T^{-1}
   ,\qquad
   \Abs{(T^{-1})^\prime}\le\eps^\alpha\abs{\ell_u}_{C^1}
   .
\end{equation}
Suppose $D$ is an operator not depending on $\tau$, hence
$\p_\tau D=D\p_\tau$. Using the commutator identity
$[a,b^{-1}]=b^{-1}[b,a]b^{-1}$ we calculate
\begin{equation}\label{eq:D-T^-1}
\begin{split}
   &\left[D, T^{-1}\right]\xi
   =T^{-1}\left[T,D\right]T^{-1}\xi
\\
   &=T^{-1}\Bigl(({\color{brown}\1-\eps^\alpha 16\abs{u}^4\p_\tau^2}-\eps^\alpha \ell_u)D
   -D({\color{brown}\1-\eps^\alpha 16\abs{u}^4\p_\tau^2}-\eps^\alpha \ell_u)\Bigr) T^{-1}\xi
\\
   &=-\eps^\alpha T^{-1}\left[\ell_u,D\right]T^{-1}\xi
   .
\end{split}
\end{equation}
1) For $D=\p_\tau$, by~(\ref{eq:D-T^-1}), we get identity one in what
follows, while identity three is by the product rule and cancellation
of two opposite sign pairs
\begin{equation*}
\begin{split}
   \Abs{
   \left[\p_\tau , T^{-1}\right]\xi
   }
   &=\Abs{-\eps^\alpha T^{-1}[\ell_u, \p_\tau]T^{-1}\xi}
\\
   &=\eps^\alpha
   \Abs{
   T^{-1}\ell_u \p_\tau (T^{-1}\xi)- T^{-1}\p_\tau(\ell_uT^{-1}\xi)
   }
   =\eps^\alpha\Abs{T^{-1}\ell_u^\prime T^{-1}\xi}
   .
\end{split}
\end{equation*}
Now apply Lemma~\ref{le:4.1.5}
and pull out the $L^\infty$ norm of $\ell_u^\prime$.

\smallskip\noindent
2) For $D=\p_\tau^2$, by~(\ref{eq:D-T^-1}), similar as in 1) we obtain
\begin{equation*}
\begin{split}
   \Abs{
   \left[\p_\tau^2 , T^{-1}\right]\xi
   }
   &=\Abs{-\eps^\alpha T^{-1}[\ell_u, \p_\tau^2]T^{-1}\xi}
\\
   &=\eps^\alpha
   \Abs{
   T^{-1}\ell_u \p_\tau^2 T^{-1}\xi- T^{-1}\p_\tau^2\ell_uT^{-1}\xi
   }
\\
   &=\eps^\alpha 
   \Abs{T^{-1}
   \left(
   \ell_u^{\prime\prime} T^{-1}\xi
   +2\ell_u^\prime(T^{-1})^\prime\xi
   +2\ell_u^\prime T^{-1}\xi^\prime
   \right)
   }
\\
   &\le \eps^{\alpha/2} c_{\abs{u}_{C^3}} \abs{\xi}
   \quad\text{or}\quad
   \eps^\alpha c_{\abs{u}_{C^4}}  \left(\abs{T^{-1} \xi}+\abs{T^{-1} \xi^\prime}\right)
   .
\end{split}
\end{equation*}
3) Similarly as in~(\ref{eq:D-T^-1}) we calculate
\begin{equation*}
\small
\begin{split}
   &\left[M_u, T^{-1}\right]\xi
   =T^{-1}\left[T,M_u\right]T^{-1}\xi
\\
   &=T^{-1}\Bigl((\1-\eps^\alpha 16\abs{u}^4\p_\tau^2-\eps^\alpha \ell_u)M_u
   -M_u(\1-\eps^\alpha 16\abs{u}^4\p_\tau^2-\eps^\alpha \ell_u)\Bigr) T^{-1}\xi
\\
   &=-\eps^\alpha 16\abs{u}^4 T^{-1}
   \left(
   M_u^{\prime\prime} T^{-1}\xi
   +2M_u^\prime (T^{-1})^\prime \xi
   +2M_u^\prime T^{-1}{\color{red}\xi^\prime}
   \right)
   -\eps^\alpha T^{-1}[\ell_u,M_u]T^{-1}\xi
   .
\end{split}
\end{equation*}
Hence we have
\begin{equation*}
\begin{split}
   \Abs{\left[M_u, T^{-1}\right]\xi}
   &\le
   \eps^\alpha 16\abs{u}^4
   \left(
   \abs{M_u^{\prime\prime}}_\infty
   +2\abs{M_u^\prime}_\infty\eps^\alpha \abs{\ell_u^\prime}_\infty
   +\tfrac{2\abs{M_u^\prime}_\infty}{4\abs{u}^2} {\color{red}\eps^{-\alpha/2}}
   \right)\Abs{\xi}
   \\
   &\quad
   +\eps^\alpha\Abs{[\ell_u,M_u]}_\infty \Abs{\xi}
   .
\end{split}
\end{equation*}
This proves Lemma~\ref{le:commutators}.
\end{proof}

Next we estimate a crucial term in the operator
difference Lemma~\ref{le:4.1.3-v2}.

\begin{lemma}\label{le:commutators-s}
Under the Lemma~\ref{le:4.1.5} hypotheses
there are constants $C_2,\tilde C_2$ with
\begin{align}
   \left[\p_s,4\abs{u_s}^2\right]\xi_s
   &\stackrel{{\color{gray}1}}{=}
   8\inner{u_s}{\p_su_s}\xi_s
   \label{eq:commut-4u^2}
\\
   \norm{\left[\p_s,T^{-1}\right]\xi_s}
   &\stackrel{{\color{gray}2}}{\le}
   C_2 \eps^{\alpha/2}\norm{T^{-1}\xi_s^\prime}
   +C_2\eps^{\alpha}\norm{T^{-1}\xi_s}
   \stackrel{{\color{gray}3}}{\le}
   \tilde C_2\norm{\xi_s}   
   .
   \label{eq:p_s-commut}
\end{align}
whenever $\eps\in(0,\eps_0)$ and $\xi\in C_0^\infty(\R\times\SS^1,\C)$.
\end{lemma}

\begin{proof}
Pick $\xi\in C^\infty_0(\R\times\SS^1,\C)$,
$\eps\in(0,1]$, and $\alpha\in\R$.

\smallskip\noindent
1) By the product rule we calculate
$\p_s(4\abs{u_s}^2\xi_s)=8\inner{u_s}{\p_su_s}\xi_s+4\abs{u_s}^2\p_s\xi_s$.

\smallskip\noindent
2) Analogously to~(\ref{eq:D-T^-1}) we calculate
\begin{equation*}
\begin{split}
   \left[{\color{red}\p_s}, T^{-1}\right]\xi
   &=T^{-1}\left[T, \p_s\right]\tilde\xi
   ,\qquad
{\color{gray}
   \tilde\xi:=T^{-1}\xi
   ,\quad
   (\tilde\xi)^\prime=(T^{-1})^\prime\xi+T^{-1}\xi^\prime
}
\\
   &=T^{-1}\Bigl(({\color{brown}\1}-\eps^\alpha16\abs{u}^4\p_\tau^2-\eps^\alpha\ell_u)
   \p_s \tilde\xi
   -\p_s({\color{brown}\1}-{\color{cyan}\eps^\alpha16\abs{u}^4\p_\tau^2}
   -\eps^\alpha \ell_u)\tilde\xi\Bigr)
\\
   &=
   -\text{\st{$\eps^\alpha16\abs{u}^4 T^{-1}\p_\tau\p_\tau\p_s\tilde\xi$}}
   -\text{\st{$\eps^\alpha T^{-1}\ell_u \p_s\tilde\xi$}}
   \\
   &\quad
{\color{cyan}
   +\eps^\alpha T^{-1}(\p_s16\abs{u}^4)\p_\tau\p_\tau \tilde\xi
   +\text{\st{$\eps^\alpha T^{-1} 16\abs{u}^4 \p_s\p_\tau\p_\tau \tilde\xi$}}
}
\\
   &\quad+\eps^\alpha T^{-1}(\p_s \ell_u) \tilde\xi
   +\text{\st{$\eps^\alpha T^{-1}\ell_u \p_s\tilde\xi$}}
\\
   &=
   \eps^\alpha T^{-1}(\p_s16\abs{u}^4)\p_\tau\p_\tau (T^{-1}\xi)
   +\eps^\alpha T^{-1}(\p_s \ell_u)  (T^{-1}\xi)
\\
   &=
   64\abs{u}^2\inner{u}{{\color{red}\p_s}u}
   \eps^\alpha T^{-1}\p_\tau^2 T^{-1}\xi
   +\eps^\alpha T^{-1}({\color{red}\p_s}\ell_u)T^{-1}\xi
   .
\end{split}
\end{equation*}
On summand one, by Lemma~\ref{le:4.1.5}, eat one $\p_\tau$.
\end{proof}

\boldmath
\subsubsection{Commutator and inner product}
\unboldmath

\begin{lemma}\label{le:comm-inn-prod-v2}
In the setting of Lemma~\ref{le:4.1.5} for any $\eps\in(0,\eps_0)$ it holds:
Given $v,w\in\{u,u^\prime,u^{\prime\prime}\}$, there is a constant
$C_3=C_3(v,w)>0$ such that
\begin{align*}
   \Abs{\INNER{v}{\xi}T^{-1} w
   -\INNER{v}{T^{-1}\xi} w}
   \le
   C_3
   \eps^{\frac{\alpha}{2}}\Abs{\xi}
\end{align*}
for every $\xi\in C^\infty(\SS^1,\C)$.
Such $L^2$-estimate also holds for $\xi\in
C_0^\infty(\R\times\SS^1,\C)$.
\end{lemma}

\begin{proof}
Define a linear map $\Phi\colon C^\infty(\SS^1,\C)\to C^\infty(\SS^1,\C)$
by $\Phi\xi:=\INNER{v}{\xi}w$.
Then
\begin{equation*}
\small
\begin{split}
   &\INNER{v}{\xi}T^{-1} w
   -\INNER{v}{T^{-1}\xi} w
   =[T^{-1},\Phi]\xi
\\
   &=T^{-1}[\Phi,T]\eta
   \qquad
{\color{gray}
   \text{, $\eta:=T^{-1}\xi$}
}
\\
   &=T^{-1}\Bigl(
   \INNER{v}
   {{\color{red}\eta}
   -\eps^\alpha 16\abs{u}^4 {\color{red}\eta^{\prime\prime}}
   -\eps^\alpha \ell_u\eta}w
   -\Phi{\color{red}\eta}
   +\eps^\alpha 16\abs{u}^4
   \underbrace{\p_\tau^2(\Phi\eta)}
      _{\Phi^{\prime\prime}\eta+2\Phi^\prime\eta^\prime+\Phi {\color{red}\eta^{\prime\prime}}}
      +\eps^\alpha \ell_u\Phi\eta
   \Bigr)
\\
   &=T^{-1}\Bigl(
   -\eps^\alpha\Phi\ell_u\eta +\eps^\alpha \ell_u\Phi\eta
   +\eps^\alpha 16\abs{u}^4 \Phi^{\prime\prime}\eta
   +2 \eps^\alpha 16\abs{u}^4 \Phi^\prime
   \left((T^{-1})^\prime\xi+T^{-1}\xi^\prime\right)
   \Bigr)
   .
\end{split}
\end{equation*}
In the last equality two ${\color{red}\eta}$ terms cancel, and so do
two ${\color{red}\eta^{\prime\prime}}$ terms.
Now take the $L^2$-norm and apply~(\ref{eq:T^-1^prime}),
the eater Lemma~\ref{le:4.1.5}, and $\eta=T^{-1}\xi$ to obtain
$$
   \Abs{[T^{-1},\Phi]\xi}
   \le \tilde C_3 \eps^\alpha(1+\eps^\alpha)\Abs{T^{-1}\xi}
   +2 \eps^\alpha 16\abs{u}^4 \Abs{\Phi^\prime T^{-1}\xi^\prime}
   \le C_3 \eps^{\frac{\alpha}{2}}\Abs{\xi}
   .
$$
This proves Lemma~\ref{le:comm-inn-prod-v2}
for $\SS^1$, for $\R\times\SS^1$ integrate~(\ref{eq:cylinder}).
\end{proof}

\boldmath
\subsection{Projections}
\unboldmath

\boldmath
\subsubsection{Orthogonal projection $\Pi_\eps^\perp=\Ii\pi_\eps^\perp$}
\unboldmath

\begin{lemma}[$L^2_\eps$-orthogonal projection onto $\im\Ii$]
\label{le:pi_eps^perp}
Let $u\in\ufrak_1\subset W^{2,2}(\SS^1,\C)$. For $\eps>0$ the
$(0,2,\eps)$-orthogonal projection $\Pi_\eps^\perp\in\Ll(H_1)$
onto the image of the canonical embedding
$\Ii\xi=(\xi,\eta_\xi)$ in~(\ref{eq:lin-can-iota}) is the composition of two
linear maps
$$
   \Pi_\eps^\perp:=\Ii\pi_\eps^\perp\colon
   L^2\times W^{1,2}
   \stackrel{\pi_\eps^\perp}{\longrightarrow} W^{2,2}
   \stackrel{\Ii}{\longrightarrow} W^{2,2}\times W^{1,2}
   ,\qquad
   \Ii\pi_\eps^\perp\in\Ll(H_1)
   ,
$$
where with
$D_\tau\eta:=4\abs{u}^2\eta^\prime+8\inner{u}{\eta^\prime}\, u$ the
map $\pi_\eps^\perp$ is given by
\begin{equation}\label{eq:pi_eps^perp}
\begin{split}
   \pi_\eps^\perp(\xi,\eta)
   &=\left(\1-\eps^2 D_\tau I_u\right)^{-1}
   \left(\xi-\eps^2 D_\tau\eta\right)
   .
\end{split}
\end{equation}
The invertible map
$T:=\1-\eps^2 D_\tau I_u\colon \hfrak_1=W^{2,2}\to \hfrak_0=L^2$
is given by~(\ref{eq:T}).
\end{lemma}

\begin{figure}[h]
  \centering
  \includegraphics
                             {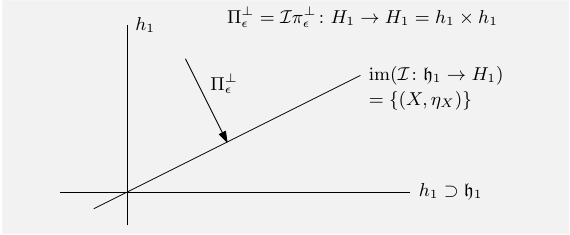}
  \caption{Orthogonal projection $\Pi_\eps^\perp\colon H_1\to H_1$ onto
                $\im(\Ii=d\iota|_u\colon \hfrak_1\to H_1)$}
   \label{fig:fig-proj-Pi-orthog}
\end{figure}

\begin{proof}
There are three steps.

\smallskip\noindent
\textbf{Step 1.} We determine $\pi_\eps^\perp$
according to the condition to be orthogonal
to $\im \Ii$.

\smallskip\noindent
The orthogonality condition is
\begin{equation*}
\begin{split}
   \INNER{\Ii\pi_\eps^\perp(\xi,\eta)-(\xi,\eta)}{\Ii X}_{0,2,\eps}
   =0
   ,\quad
   \forall X
\end{split}
\end{equation*}
where
$   \Ii X
   :=(X,I_uX)
   :=(X,\eta_X)
   :=\left(X, 4\abs{u}^2X^\prime+8\inner{u}{X}\, u^\prime\right)
$,
see~(\ref{eq:can-i}).
Now we abbreviate $\xi_0:=\pi_\eps^\perp(\xi,\eta)$, so the
condition becomes
\begin{equation*}
\small
\begin{split}
   0
   &=
   \INNER{(\xi_0,\eta_{\xi_0})-(\xi,\eta)}{(X,\eta_X)}_{0,2,\eps}
\\
   &=\inner{\xi_0-\xi}{X}
   +\eps^2\inner{\eta_{\xi_0}-\eta}{\eta_X}
\\
   &=\INNER{X}{\xi_0-\xi}
   +\underline{\eps^2}
   \INNER{4\abs{u}^2\xi_0^\prime+8\inner{u}{\xi_0}\,u^\prime\underline{-\eta}}
      {\underline{4\abs{u}^2X^\prime+8\inner{u}{X}\, u^\prime}}
\\
   &\stackrel{{\color{gray}4}}{=}
   \Big\langle X,
   \Bigl(\1-{\color{red}\eps^2} 16\abs{u}^4\p_\tau^2\Bigr)\xi_0
   +{\color{red}\eps^2} \Bigl(
   64\abs{u^\prime}^2\inner{u}{\xi_0}u
   -32\abs{u}^2
   \bigl(
   \inner{u^{\prime\prime}}{\xi_0}u+\inner{u}{\xi_0}u^{\prime\prime}\bigr)
   \Bigr)
   \\
   &\qquad\quad
\underbrace{
   -\xi
   +
\underline{
   \eps^2
}
   \left(\underline{4\abs{u}^2\eta^\prime-8\inner{u^\prime}{\eta} u}\right)
}_{=:-Z}
   \Big\rangle
\end{split}
\end{equation*}
for every $X$.
Equality two is by definition of the $(0,2,\eps)$-inner product.
Equality three uses the definition of $\eta_{\xi_0}$ and $\eta_X$.
To get equality four multiply the inner products out,
then integrate by parts to turn all $X^\prime$ into $X$
and, after that, the one remaining $\xi_0^\prime$ into $\xi_0$.
By non-degeneracy of the inner product, the second factor vanishes.
Write e.g. $\inner{u}{\cdot}u^\prime$ in the form $u^\prime u^*(\cdot)$
and solve for $\xi_0$ to obtain
\begin{align}
   \xi_0
   &=\Bigl(
     \1-{\color{red}\eps^2} 16\abs{u}^4\p_\tau^2
     +{\color{red}\eps^2}  64\abs{u^\prime}^2 uu^*
     -{\color{red}\eps^2}  32\abs{u}^2
     \bigl(
     u(u^{\prime\prime})^*+u^{\prime\prime} u^*
     \bigr)
   \Bigr)^{-1} Z
   \nonumber
\\
   &=\Bigl(\1-{\color{red}\eps^2} L_u\Bigr)^{-1}
   \Bigl(
   \xi-
   \eps^2
   \left(4\abs{u}^2\eta^\prime-8\inner{u^\prime}{\eta} u\right)
   \Bigr)
   \nonumber
\\
   L_u:
   &=16\abs{u}^4\p_\tau\p_\tau
   +32\abs{u}^2
   \bigl(
   u(u^{\prime\prime})^*+u^{\prime\prime} u^*
   \bigr)
   -64\abs{u^\prime}^2 uu^*
   \label{eq:L_u-77}
   .
\end{align}
Invertibility of $\1-\eps^2L_u$ holds by
Corollary~\ref{cor:1-L-invertible}.
This shows that $\xi_0:=\pi_\eps^\perp(\xi,\eta)$
is given by formula~(\ref{eq:pi_eps^perp}).
Step~1 is finished.

\smallskip\noindent
\textbf{Step 2.}
$\pi_\eps^\perp \Ii=\1$.

\smallskip\noindent
It is equivalent to show that $\pi_\eps^\perp(X,I_u X)=X$ for every $X$.
Indeed
\begin{equation*}
\begin{split}
  \pi_\eps^\perp(X,I_u X)
   =T^{-1}\left(X-\eps^2D_\tau I_u X\right)
   =T^{-1} T X
   =X
   .
\end{split}
\end{equation*}
Equality one is by formula~(\ref{eq:pi_eps^perp}) proved in Step~1,
equality two by~(\ref{eq:L_uX}), and
equality three by~(\ref{eq:T}).
This proves Step~2.

\smallskip\noindent
\textbf{Step 3.}
$(\Pi_\eps^\perp)^2=\Pi_\eps^\perp$ and $\im \Pi_\eps^\perp=\im \Ii$.

\smallskip\noindent
Step~2 implies the projection property
$(\Ii\pi_\eps^\perp) (\Ii\pi_\eps^\perp)=\Ii\pi_\eps^\perp$.
By definition of $\Pi_\eps^\perp :=\Ii\pi_\eps^\perp$ there is the
inclusion $\im \Pi_\eps^\perp \subset \im \Ii$.
Conversely, suppose that $\Ii X\in \im \Ii$. Step~2 tells that
$\Ii X=\Ii \1 X=\Ii \pi_\eps^\perp \Ii X=\Pi_\eps^\perp  \Ii X\in \im \Pi_\eps^\perp$.
This proves Step~3 and Lemma~\ref{le:pi_eps^perp}.
\end{proof}

\boldmath
\subsubsection{Non-orthogonal projection}
\unboldmath

The operator $\pi_\eps^\perp$ associated to the orthogonal projection
does not make the analysis work.
Therefore we make an Ansatz with general exponents $\alpha$ and
$\beta$ and let the analysis tell us which ones do work
($\beta=2$ by Lemma~\ref{le:4.1.3-v2} and $\alpha=\frac{4}{3}$ by
Proposition~\ref{prop:4.1.2}).

\begin{definition}
For $\eps>0$, $\alpha>0$ define a linear map
$L^2\times W^{1,2}\to W^{2,2}$ by
\begin{equation}\label{eq:pi_eps}
\begin{split}
   \pi_\eps(\xi,\eta) :
   &=
   \bigl(
   \1-\eps^{\alpha} D_\tau I_u
   \bigr)^{-1}
   \bigl(\xi-\eps^\beta D_\tau\eta\bigr)
   =:\xi_0
\\
   D_\tau :
   &=4\abs{u}^2\p_\tau+8\inner{u}{\p_\tau\cdot}\, u
   =4\abs{u}^2\p_\tau-8\inner{u^\prime}{\cdot}\, u
\\
   I_u :
   &=4\abs{u}^2\p_\tau+8\inner{u}{\cdot}\, u^\prime
   .
\end{split}
\end{equation}
\end{definition}
The operator $\pi_\eps$ is of crucial importance in
Section~\ref{sec:surjectivity-key} where we show that
surjectivity of $D_u^0$ implies such of $D_u^\eps$ for small $\eps$.

\boldmath
\subsubsection{Operator difference}
\unboldmath

\begin{lemma}\label{le:4.1.3-v2}
Let $u$ be a basic path and $\alpha\in[1,2]$ and $\beta=2$.
Let $\eps_0=\eps_0(u)\in(0,1]$ a constant as in Lemma~\ref{le:4.1.5}.
Then there exists a constant $c_3$ such that
\begin{equation*}
\begin{split}
   \norm{D_u^0\pi_\eps\zeta-\pi_\eps D_u^\eps\zeta}
   &
   \le c_3
   \left(
   \eps^{\frac{\alpha}{2}}\norm{di|_u\xi-\eta}
   +\eps^{2-\alpha}\norm{\eta^\prime}
   +\eps^{\frac{\alpha}{2}}\norm{\xi}
   +\eps^{\frac{\alpha}{2}}\norm{\eta}
    \right)
\end{split}
\end{equation*}
whenever $\eps\in(0,\eps_0)$ and
$\zeta=(\xi,\eta)\in C_0^\infty(\R\times\SS^1,\C^2)$.
The same estimate holds true for the difference of adjoints
$(D_u^0)^*\pi_\eps-\pi_\eps(D_u^\eps)^*$.
\end{lemma}

It is this estimate that requires to choose $\underline{\beta=2}$
in definition~(\ref{eq:pi_eps}) of the projection $\pi_\eps$.
To exhibit this we initially write in the proof $\eps^\beta$.

\begin{proof}
Recall the formulas for $di|_u\xi$ from~(\ref{eq:eta_xi})
and for $D_\tau\eta$, $T^{-1}$, and
$$
   \xi_0:=\pi_\eps\zeta
   =T^{-1}\left(\xi-\eps^\beta D_\tau\eta\right)
   =T^{-1}\xi-\eps^\beta T^{-1}
   \left(4\abs{u}^2\eta^\prime+8\INNER{u}{\eta^\prime}u\right)
$$
with $\zeta=(\xi,\eta)$ from~(\ref{eq:pi_eps}).
By~\cite[App.\,C.3.2]{Frauenfelder:2026d} the magnetic term
$$
   M_u=M_u^0+M_u^1
$$
has a zero order part $M_u^0$, while $M_u^1$ is
of first order, it involves a derivative $\p_\tau$ (terms $F_{44}$, $T_{65}$,
and $T_{75}$).
By formula~(\ref{eq:D_u^0}) for $D_u^0$ and~(\ref{eq:pi_eps}) for
$\xi_0$
we expand
\begin{equation*}
\small
\begin{split}
   &\mbf{D_u^0\pi_\eps\zeta}
   =D_u^0\xi_0
\\
   &=\p_s\xi_0
   -4\abs{u}^2\xi_0^{\prime\prime}
{\color{cyan}
   +4\abs{u^\prime}^2\xi_0
   -\tfrac{2\xi_0}{\abs{u}^4}
}
   +
   M_u\xi_0
   -8\inner{u}{\xi_0} u^{\prime\prime}
   -8\underbrace{\inner{u^{\prime\prime}}{\xi_0}} u
   +\tfrac{8\inner{u}{\xi_0}u}{\abs{u}^6}
\\
   &=\left[\p_s, T^{-1}\right]\left(\xi-\eps^\beta D_\tau \eta\right)
   + T^{-1}
   \left(
{\color{red}
   \p_s\xi
   -4\eps^\beta\abs{u}^2\p_s\eta^\prime
}
   +8\eps^\beta\INNER{u^\prime}{\eta} \p_s u
   \right)
   \\
   &\quad
   + T^{-1}
   \left(
   -8\eps^\beta\inner{\p_s u}{u}\eta^\prime
   +8\eps^\beta\inner{\p_s u^\prime}{\eta}u
{\color{red}\,
   +\,8\eps^\beta\inner{u^\prime}{\p_s \eta}u
}
   \right)
   \\
   &\quad
   -4\abs{u}^2\left[\p_\tau^2, T^{-1}\right]\left(\xi-\eps^\beta D_\tau \eta\right)
   -4\abs{u}^2  T^{-1}
   \left(
{\color{red}
   \underline{\xi^{\prime\prime}}
}
   -\underline{\underline{4\eps^\beta\abs{u}^2\eta^{\prime\prime\prime}}}
   +8\eps^\beta\INNER{u^\prime}{\eta} u^{\prime\prime}\right)
   \\
   &\quad
   +\left(
{\color{cyan}
   4\abs{u^\prime}^2-\tfrac{2}{\abs{u}^4}
}
   \right)
   T^{-1}
   \left(
{\color{red}
   \xi
}
   -4\eps^\beta\abs{u}^2\eta^\prime
   +8\eps^\beta\INNER{u^\prime}{\eta} u\right)
   \\
   &\quad
   +\left[M_u, T^{-1}\right]\xi
{\color{red}\;
   +T^{-1} M_u\xi
}
   -\eps^\beta M_u T^{-1} D_\tau\eta
   \\
   &\quad
   -8\inner{u}
   {
    T^{-1}
   (\xi-\eps^\beta D_\tau\eta)
   }
   u^{\prime\prime}
   -8\inner{u^{\prime\prime}}
   {
    T^{-1}
   (\xi-\eps^\beta D_\tau\eta)
   }
   u
   \\
   &\quad
   +\tfrac{8}{\abs{u}^6}\inner{u}
   {
    T^{-1}
   (\xi-\eps^\beta D_\tau\eta)
   }
   u
   .
\end{split}
\end{equation*}
In this displayed formula, and the next one,
pairwise cancelling terms are {\color{red}red}.
To get the under-braced term above and below we integrated by parts.
By formula~(\ref{eq:D_u^eps}) for $D_u^\eps$ and writing
$(\tilde\xi,\tilde\eta):=D_u^\eps\zeta$ with $\zeta=(\xi,\eta)$ we expand
\begin{equation*}
\small
\begin{split}
   &\mbf{-\pi_\eps D_u^\eps\zeta}
   =-\pi_\eps(\tilde\xi,\tilde\eta)
\\
   &=T^{-1}
   \left(
   -\tilde\xi
   +4\eps^\beta\abs{u}^2 \tilde\eta^\prime
   -8\eps^\beta\INNER{u^\prime}{\tilde\eta} u\right)
\\
   &=
   T^{-1}
   \Bigl(
{\color{red}
   -\p_s\xi
}
\underline{\;
   +\eta^\prime
}
{\color{red}
   -M_u\xi
   +\tfrac{2}{\abs{u}^4}\,\xi
   -4\abs{u^\prime}^2 \xi
}
   -
   \tfrac{8\inner{u}{\xi} }{\abs{u}^6}u
{\color{red}
   +\tfrac{16\abs{u^\prime}^2\inner{u}{\xi}}{\abs{u}^2} u
   -\tfrac{2\inner{u^\prime}{\eta}}{\abs{u}^2}\, u
}
   \\
   &\quad
{\color{red}
   +4\eps^\beta\abs{u}^2\p_s\eta^\prime
}
   +4\underline{\eps^{\beta-2}}
   \bigl(
{\color{red}
   \abs{u}^2\underline{\xi^{\prime\prime}}
}
\;
\underline{
   -\eta^\prime
}
   +8\inner{u}{\xi}u^{\prime\prime}
   \bigr)
   \\
   &\quad
{\color{red}
   -8\eps^\beta\inner{u^\prime}{\p_s\eta} u
}
   +\eps^{\beta-2}
   \bigl(
   8\underbrace{\inner{u^{\prime\prime}}{\xi}} u
{\color{red}
   +\tfrac{2\inner{u^\prime}{\eta}}{\abs{u}^2}u
   -\tfrac{16\abs{u^\prime}^2\inner{u}{\xi}}{\abs{u}^2}u
}
   \bigr)
   \Bigr)
   .
\end{split}
\end{equation*}
From now on \underline{we choose $\beta=2$}.
So the underlined differences $\eta^\prime-\eta^\prime$ and
${\color{red}\xi^{\prime\prime}-\xi^{\prime\prime}}$ cancel.
We take the sum and drop the pairwise cancelling
{\color{red}red} terms to get
\begin{equation*}
\small
\begin{split}
   &D_u^0\pi_\eps\zeta-\pi_\eps D_u^\eps\zeta
\\
   &=
   \left[\p_s, T^{-1}\right]\left({\color{brown}\xi}-\eps^2D_\tau \eta\right)
   +
   8\eps^2
   \Bigl(
   \INNER{u^\prime}{\eta} T^{-1}\p_s u
   -\inner{\p_s u}{u}T^{-1}\eta^\prime
   +\inner{\p_s u^\prime}{\eta}T^{-1} u
   \Bigr)
   \\
   &\quad
   -4\abs{u}^2\left[\p_\tau^2, T^{-1}\right]
   \left({\color{cyan}\xi}-\eps^2D_\tau \eta\right)
   -4\abs{u}^2  T^{-1}
   \left(
   -\underline{\underline{4\eps^2\abs{u}^2{\color{cyan}\eta^{\prime\prime\prime}}}}
   -8\eps^2\INNER{u}{\eta^\prime} u^{\prime\prime}\right)
   \\
   &\quad
   +\left(4\abs{u^\prime}^2-\tfrac{2}{\abs{u}^4}\right)
    T^{-1}
   \left(
   -4\eps^2\abs{u}^2\eta^\prime
   -8\eps^2\INNER{u}{\eta^\prime} u\right)
   \\
   &\quad
   +\left[M_u, T^{-1}\right]
   {\color{cyan}\xi}
   -\eps^2
   M_uT^{-1}D_\tau\eta
   \\
   &\quad
   -8\INNER{u}{T^{-1}{\color{brown}\xi}}u^{\prime\prime}
   +8\inner{u}{{\color{brown}\xi}}T^{-1}u^{\prime\prime}
   +8\eps^2\INNER{u}{T^{-1}D_\tau\eta}u^{\prime\prime}
   \\
   &\quad
   -8\INNER{u^{\prime\prime}}{T^{-1}{\color{brown}\xi}}u
   +8\inner{u^{\prime\prime}}{{\color{brown}\xi}}T^{-1}u
   +
   +8\eps^2\INNER{u^{\prime\prime}}{T^{-1}D_\tau\eta}u
   \\
   &\quad
   +\tfrac{8}{\abs{u}^6}\INNER{u}{T^{-1}{\color{brown}\xi}}u
   -\tfrac{8}{\abs{u}^6}\INNER{u}{{\color{brown}\xi}}T^{-1} u
   -\tfrac{8\eps^2}{\abs{u}^6}\INNER{u}{T^{-1} D_\tau\eta}u
   .
\end{split}
\end{equation*}
In the upcoming term by term analysis we apply the time derivative
eater Lemma~\ref{le:4.1.5}, the commutator lemmas in
Section~\ref{sec:commutators},
and identity (\ref{eq:xi-prime}) that turns a derivative $\xi^\prime$
into the difference $di|_u\xi-\eta$ to which the fundamental estimate,
Proposition~\ref{prop:4.1.6-fundamental-est}, applies and provides a
strong estimate in terms of $\eps$. Moreover we use the estimate
\begin{equation*}
\begin{split}
   \eps^2\Abs{D_\tau\eta}
   =\eps^2\Abs{4\abs{u}^2\eta^\prime+8\inner{u}{\eta^\prime}u}
   \le
   12\abs{u}^2\eps^2\Abs{\eta^\prime}
   .
\end{split}
\end{equation*}
Now we analyze the operator difference displayed above term by term.
In the presentation we preserve the first five lines (the last two
lines are of the same type as line five which we estimate using
Lemma~\ref{le:comm-inn-prod-v2}).
Moreover, we unify all constants appearing in one constant $\tilde c_3$
(put on the left hand side for simplicity of presentation).
We estimate the difference consisting of seven lines as follows
\begin{equation*}
\small
\begin{split}
   &\tfrac{1}{\tilde c_3}\Abs{D_u^0\pi_\eps\zeta-\pi_\eps D_u^\eps\zeta}
\\
   &\le
{\color{red}
   \underbrace{\Abs{[\p_s,T^{-1}]\xi}}
   _{\text{$\eps^{\frac{\alpha}{2}}\abs{\xi^\prime}$ (\ref{eq:p_s-commut})}}
}
   +
   \underbrace{\Abs{[\p_s,T^{-1}]\eps^2
       D_\tau\eta}}_{\text{$\eps^2\abs{\eta^\prime}$ (\ref{eq:p_s-commut}) $3$}}
   +\eps^2\Abs{\eta}
   +\eps^2\Abs{\eta^\prime}
   +\eps^2\Abs{\eta}
\\
   &\quad
   +\underbrace{\Abs{[\p_\tau^2,T^{-1}]\xi}}
      _{\text{$\eps^{\frac{\alpha}{2}}\Abs{\xi}$ Le.\,\ref{le:commutators}}}
   +\eps^2 \Abs{\eta^\prime}
   +\underline{\underline{\eps^{2-\alpha}\Abs{\eta^\prime}}}
   +\eps^2\Abs{\eta}
   +
\underbrace{
   \eps^2\Abs{\eta^\prime}
   +\eps^2\Abs{\eta}
}_{\text{line 3}}
\\
   &\quad
   +
   \underbrace{\Abs{[M_u,T^{-1}]\xi}}
      _{\text{$\eps^{\frac{\alpha}{2}}\Abs{\xi}$ Le.\,\ref{le:commutators}}}
   +
\underbrace{
   \abs{(M_u^0+\underline{M_u^1})T^{-1}\left(
   4\eps^2\abs{u}^2\eta^\prime
   +8\eps^2\INNER{u}{\eta^\prime} u\right)}
}_{\eps^2\Abs{\eta^\prime}+\underline{\eps^{3/2}\Abs{\eta^\prime}+\eps^2\Abs{\eta^\prime}}}
   +
\underbrace{
   \eps^{\frac{\alpha}{2}}\Abs{\xi}
   +\eps^2\Abs{\eta^\prime} 
}_{\text{lines 5-7}}
   .
\end{split}
\end{equation*}
We used the commutator Lemma~\ref{le:commutators}
parts~{\color{gray}2} and~{\color{gray}3}.
To get rid of $\xi^\prime$ recall that
formula~(\ref{eq:eta_xi}) provides $di|_u\xi$. Resolve for $\xi^\prime$ and
add zero to estimate
\begin{equation}\label{eq:xi-prime}
\begin{split}
   4\Abs{u}^2\Abs{\xi^\prime}
   &=\Abs{di|_u\xi{\color{gray}\,-\,\eta+\eta}
   -8\inner{u}{\xi}u^\prime}
\\
   &\le
   \Abs{di|_u\xi-\eta}
   +\Abs{\eta}
   +8\Abs{u}\Abs{u^\prime}\Abs{\xi}
   .
\end{split}
\end{equation}
This completes the proof of Lemma~\ref{le:4.1.3-v2}.
\end{proof}

\boldmath
\subsubsection{Estimates}
\unboldmath

In view of Lemma~\ref{le:4.1.3-v2} we set $\beta=2$
in definition~(\ref{eq:pi_eps}) of $\pi_\eps$.

\begin{lemma}\label{le:4.1.4}
Let $u$ be in $\Ll^\times\Zfrak$ or a basic path.
Let $\alpha\in[1,2]$ and $\beta=2$.
Then there are constants $\eps_0(u)\in(0,1]$,
smaller than $\eps_0$ in Lemma~\ref{le:4.1.5},
and $\kappa>0$~with
\begin{equation}\label{eq:4.1.4}
\begin{split}
   \abs{\xi-\pi_\eps\zeta}
   &\le\eps^{\frac{\alpha}{2}}
   \Abs{\eta-I_u\xi}
   +16\abs{u}^2{\color{cyan}\eps^{\alpha}\Abs{\eta^\prime}}
   +\kappa\eps^\alpha\abs{\xi}
\\
   \Abs{\eta-I_u\pi_\eps\zeta}
   &\le
   \abs{\eta-I_u\xi}
   +9\abs{u}^2{\color{cyan}\eps^{\frac{\alpha}{2}}\Abs{\eta^\prime}}
   +\kappa \bigl(
   \eps^{\frac{\alpha}{2}}\abs{\xi}
   +\eps^\alpha\abs{\eta}
   \bigr)
\\
   \abs{\zeta-\Ii\pi_\eps\zeta}_{0,2,\eps}
   &\le
   2\eps^{\frac{\alpha}{2}}\abs{\eta-I_u\xi}
   +25\abs{u}^2{\color{cyan}\eps^{\alpha}\Abs{\eta^\prime}}
   +\kappa \eps^\alpha\bigl(\abs{\xi}+\eps\abs{\eta}\bigr)
\\
   \abs{\pi_\eps\zeta}
   &\le
   \abs{\Ii \pi_\eps\zeta}_{0,2,\eps}
   \le 10
   \abs{\zeta}_{0,2,\eps}
\end{split}
\end{equation}
whenever $\eps\in(0,\eps_0(u))$
and $\zeta=(\xi,\eta)\in C^\infty(\SS^1,\C^2)$.
In the cylinder case corresponding
$L^2$-estimates continue to hold for
$\zeta=(\xi,\eta)\in C^\infty_0(\R\times \SS^1,\C^2)$.
\end{lemma}

\begin{proof}
Let 
$\eps_0=\eps_0(u,\alpha)$ be the constant in Lemma~\ref{le:4.1.5}.
Recall $I_u\xi$ from~(\ref{eq:eta_xi})
and $D_\tau\eta$, $T^{-1}$, and $\xi_0:=\pi_\eps\zeta$ for
$\zeta=(\xi,\eta)$ from~(\ref{eq:pi_eps}).
Use 2 in 4 to get
\begin{equation*}
\begin{split}
   {\color{blue}\p_\tau\left(I_u\xi-\eta\right)}
   &
   =\p_\tau\left(4\abs{u}^2\xi^\prime+8\inner{u}{\xi} u^\prime-\eta\right)
\\
   &\stackrel{{\color{gray}2}}{=}
   {\color{red}4\abs{u}^2\xi^{\prime\prime}-\eta^\prime}
   +{\color{blue}8\inner{u}{\xi} u^{\prime\prime}}
\\
   D_\tau\eta-L_u\xi
   &=-4\abs{u}^2
   \left({\color{red}4\abs{u}^2\xi^{\prime\prime}-\eta^\prime}\right)
   +8\inner{u}{\eta^\prime}u-\ell_u\xi
   \\
   &\stackrel{{\color{gray}4}}{=}
   -4\abs{u}^2{\color{blue}\p_\tau\left(I_u\xi-\eta\right)}
      +4\abs{u}^2{\color{blue}8\inner{u}{{\color{magenta}\xi}}u^{\prime\prime}}
   +8\inner{u}{\eta^\prime}u-\ell_u {\color{magenta}\xi}
   .
\end{split}
\end{equation*}
I. Firstly use the definition of $\xi_0$, secondly factor out the inverse,
thirdly $\xi-\xi$ cancels, and fourthly add zero
${\color{red}\eps^\alpha D_\tau \eta-\eps^\alpha D_\tau \eta}$,
to get the first four
equalities
\begin{equation*}
\begin{split}
   \xi-\xi_0
   &=T^{-1} T\xi- T^{-1}
   \left(\xi-\eps^2 D_\tau \eta\right)
\\
   &= T^{-1}
   \left[
   \left(\1-\eps^\alpha D_\tau I_u \right)\xi-\left(\xi-\eps^2 D_\tau \eta\right)
   \right]
\\
   &= T^{-1}
   \left[
   -\eps^\alpha D_\tau I_u \xi+\eps^2 D_\tau \eta
   \right]
\\
   &\stackrel{{\color{gray}4}}{=}
   \eps^\alpha  T^{-1}
   \left({\color{red}D_\tau \eta}-D_\tau I_u \xi\right)
   +(\eps^2{\color{red}-\eps^\alpha})
{\color{brown}
    T^{-1}D_\tau \eta
}
\\
%
   &\stackrel{{\color{gray}5}}{=}
\underbrace{
   T^{-1}
  \Bigl(
   -\eps^\alpha {\color{blue}4\abs{u}^2\p_\tau \left(I_u\xi-\eta\right)}
}_{\abs{\cdot}\le \eps^{\alpha/2}\abs{I_u\xi-\eta}}
   +
   {\color{red}\,\text{\st{$\eps^\alpha 8\inner{u}{\eta^\prime}u$}}\,}
   +
\underbrace{
   \eps^\alpha 4\abs{u}^2{\color{blue}8\inner{u}{{\color{magenta}\xi}}u^{\prime\prime}}
   -\eps^\alpha\ell_u {\color{magenta}\xi}
}_{\abs{\cdot}\le C_u\eps^\alpha\abs{\xi}}
   \Bigr)
   \\
   &\quad
   +
\underbrace{
   (\eps^{2-\alpha}-1)
   \eps^\alpha
{\color{brown}
   T^{-1}4\abs{u}^2\eta^\prime
}
}_{\abs{\cdot}\le 8\abs{u}^2{\color{cyan}\eps^{\alpha}\abs{\eta^\prime}}}
   -
{\color{brown}
   T^{-1}{\color{red}\text{\st{$\eps^\alpha 8\inner{u}{\eta^\prime}u$}}}
   +
\underbrace{
   \eps^2 T^{-1}8\inner{u}{\eta^\prime}u
}_{\abs{\cdot}\le 8\abs{u}^2\eps^2\abs{\eta^\prime}}
}
\end{split}
\end{equation*}
for some constant $C_u>0$.
Equality five just replaces $D_\tau\eta-L_u\xi$ as displayed above
and $D_\tau$ as in~(\ref{eq:pi_eps}).
Applying $L^2$-norms and the triangle inequality we get the
under-braced estimates by Cauchy-Schwarz and, for the first summand,
by consuming $\p_\tau$ at the cost of $\eps^{\alpha/2}$
via Lemma~\ref{le:4.1.5}.

\smallskip\noindent
II.~Similarly as in I, by formula~(\ref{eq:lin-can-i}) for $I_u$
and~(\ref{eq:pi_eps}) for $\xi_0$, we calculate
\begin{equation*}
\small
\begin{split}
   &{\color{cyan}\eta} -I_u\xi_0
\\
   &={\color{cyan}T^{-1}T\eta}-4\abs{u}^2\xi_0^\prime
   -8\inner{u}{\xi_0} u^\prime
\\
   &\stackrel{{\color{gray}2}}{=}
{\color{cyan}
    T^{-1}
   \left(\eta-\eps^\alpha L_u\eta\right)
}
   -4\abs{u}^2\p_\tau
    T^{-1}
   \left(
   \xi
   -\eps^24\abs{u}^2\eta^\prime
   -\eps^28\inner{u}{\eta^\prime}u
   \right)
   \\
   &\quad
   -8\INNER{u}{ T^{-1}
   \left(
   \xi
   -\eps^24\abs{u}^2\eta^\prime
   -\eps^28\inner{u}{\eta^\prime}u
   \right)} u^\prime
\\
   &\stackrel{{\color{gray}3}}{=}
{\color{cyan}
    T^{-1}
   \left(\eta
   -\eps^\alpha 16\abs{u}^4\eta^{\prime\prime}
   -\eps^\alpha\ell_u {\color{magenta}\eta}\right)
}
   \\
   &\quad
   -4\abs{u}^2 T^{-1}{\color{red}\p_\tau\xi}
    +T^{-1}16\abs{u}^4\eps^2\eta^{\prime\prime}
    +T^{-1} 32\abs{u}^2\eps^2\inner{u}{\eta^\prime} u^\prime
   \\
   &\quad
   -
{\color{brown}
   4\abs{u}^2\left[\p_\tau, T^{-1}\right]
   \left(
   \xi
   -\eps^24\abs{u}^2\eta^\prime
   -\eps^28\inner{u}{\eta^\prime}u
   \right)
}
   \\
   &\quad
   -8\INNER{u}{
   T^{-1}{\color{red}\xi}
   -\eps^24\abs{u}^2 T^{-1}\eta^\prime
   -\eps^28\inner{u}{\eta^\prime}T^{-1} u
   } u^\prime
\\
   &\stackrel{{\color{gray}4}}{=}
\underline{
    T^{-1}
   \bigl(
   {\color{cyan}\eta}-{\color{red}4\abs{u}^2\p_\tau\xi}
   \bigr)
   -8\INNER{u}{T^{-1}{\color{red}\xi}} u^\prime
}
   +32\abs{u}^2\eps^2\inner{u}{\eta^\prime}T^{-1} u^\prime
   -{\color{cyan}\eps^\alpha T^{-1}\ell_u {\color{magenta}\eta}}
   \\
   &\quad
   -({\color{cyan}\eps^\alpha} -\eps^2)
   {\color{cyan} 16\abs{u}^4\underline{\underline{T^{-1}\eta^{\prime\prime}}}}
   -
{\color{brown}
   4\abs{u}^2
   \underbrace{\left[\p_\tau, T^{-1}\right]}
      _{\abs{\cdot}\le C_1 \eps^\alpha\abs{T^{-1}\cdot}}
   \Bigl(
   \xi
   -\eps^24\abs{u}^2\eta^\prime
   -\eps^28\inner{u}{\eta^\prime}u
   \Bigr)
}
   \\
   &\quad
   +\INNER{u}{
   32\abs{u}^2\eps^2 T^{-1}\eta^\prime
   +64\inner{u}{\eps^2\eta^\prime}T^{-1} u
   } u^\prime
   .
\\
\end{split}
\end{equation*}
Equality~3 interchanges $\p_\tau$ and $T^{-1}$ at the cost of a
commutator $[\p_\tau,T^{-1}]$ then estimated by the commutator
Lemma~\ref{le:commutators}~{\color{gray}1} with constant $C_1$.
The underlined terms, by~(\ref{eq:di-eta}), combine nicely
to equality one in
\begin{equation}\label{eq:CHECK-THEN-DELETE-LABEL}
\begin{split}
   &\Abs{\underline{T^{-1}
   \bigl(
   {\color{cyan}\eta}-4\abs{u^2}{\color{red}\p_\tau\xi}
   \bigr)
   -8\INNER{u}{T^{-1}{\color{red}\xi}} u^\prime
   }}
\\
   &=\Abs{T^{-1}\left({\color{cyan}\eta}-I_u\xi
   +8\inner{u}{{\color{red}\xi}}u^\prime\right)
   -8\INNER{u}{T^{-1}{\color{red}\xi}} u^\prime}
\\
   &\le\Abs{I_u\xi-{\color{cyan}\eta}}
   +8\Abs{\inner{u}{{\color{red}\xi}}T^{-1} u^\prime
   -\INNER{u}{T^{-1}{\color{red}\xi}} u^\prime}
\\
   &\le
   \Abs{I_u\xi-{\color{cyan}\eta}}
   +C_3 \underline{\underline{\eps^{\frac{\alpha}{2}}\Abs{\xi}}}
   .
\end{split}
\end{equation}
The two inequalities use, respectively, the triangle inequality and
Lemma~\ref{le:comm-inn-prod-v2} with constant $C_3$.
We go back to the previous chain of identities and use
Lemma~\ref{le:4.1.5} and Lemma~\ref{le:commutators}~{\color{gray}1},
combining all constants in a constant $\kappa$, to~get
\begin{equation*}
\begin{split}
   \Abs{\eta-I_u\xi_0}
   &\le \Abs{I_u\xi-{\color{cyan}\eta}}
   +\underline{\underline{{\color{cyan}8\abs{u}^2
   \eps^{\frac{\alpha}{2}}\Abs{\eta^\prime}}}}
   +\kappa\Bigl(
   \underline{\underline{\eps^{\frac{\alpha}{2}}\Abs{\xi}}}
   +\eps^2 \Abs{\eta^\prime}
   +{\color{cyan}\eps^{\alpha}{\color{magenta}\Abs{\eta}}}
   \\
   &\qquad\quad
{\color{brown}
   +\eps^\alpha\Abs{\xi}+\eps^{2+\alpha}\Abs{\eta^\prime}
   +\eps^{2+\alpha}\Abs{\eta^\prime}
}
   +\eps^2\Abs{\eta^\prime}+\eps^2\Abs{\eta^\prime}
   \Bigr)
   .
\end{split}
\end{equation*}
Choosing $\eps_0$ small proves the second estimate asserted by the
lemma.

\smallskip\noindent
III.~Since $\abs{\zeta-\Ii\xi_0}_{0,2,\eps}\le
\abs{\xi-\xi_0}+\eps\abs{\eta-I_u\xi_0}$
by~(\ref{eq:eps-norms}), I and II imply III.

\smallskip\noindent
IV.~Clearly $\abs{\xi_0}^2
\le\abs{\xi_0}^2+\eps^2 \abs{I_u\xi_0}^2
=\abs{\Ii\pi_\eps\zeta}_{0,2,\eps}^2$.
This proves assertion one.
Assertion two, summand one of $(0,2,\eps)$-norm:
By~(\ref{eq:pi_eps}) and Lemma~\ref{le:4.1.5} we get
\begin{equation*}
\begin{split}
   \abs{\xi_0}
   &\le
   \abs{\xi}
   +\eps^{2-\frac{\alpha}{2}}\abs{\eta}
   +\eps^28\Abs{u}\Abs{u^\prime}\Abs{\eta}
   =\abs{\xi}
   +\eps\abs{\eta}
   \left(\eps^{1-\frac{\alpha}{2}}+\eps8\Abs{u}\Abs{u^\prime}\right)
   \le\sqrt{2}\abs{\zeta}_{0,2,\eps}
   .
\end{split}
\end{equation*}
We picked $\eps_0$ again smaller so the factor at
$\eps\abs{\eta}$ is $<\sqrt{2}$.
Assertion two, second summand of $(0,2,\eps)$-norm:
Consider in II the initial long chain of identities.
Dropping all the cyan terms in II, they come from $\eta$,
and combining all constants in a constant $C_u$,
by the eater Lemma~\ref{le:4.1.5} we estimate term by term
\begin{equation*}
\begin{split}
   \eps\Abs{I\pi_\eps\zeta}=\eps\Abs{I_u\xi_0}
   &\le 
{\color{red}
   \underline{\eps^{1-\frac{\alpha}{2}}\Abs{\xi}}
}
   +\underline{\underline{4\eps^{2-\alpha}\eps\Abs{\eta}}}
   +C_u\Bigl(
   \eps\Abs{\xi}
   +\eps^3\Abs{\eta}
   \\
   &\quad
{\color{brown}
   +\,\eps^{1+\alpha}\Abs{\xi}+\eps^{3+\alpha-\frac{\alpha}{2}}\Abs{\eta}
   +\eps^{3+\alpha-\frac{\alpha}{2}}\Abs{\eta}
}
   +\eps^{2-\frac{\alpha}{2}}\eps\Abs{\eta}+\eps^3\Abs{\eta}
   \Bigr)
\end{split}
\end{equation*}
where we used Lemma~\ref{le:4.1.5} to estimate
$\underline{\underline{\eps16\abs{u}^4\eps^2T^{-1}\eta^{\prime\prime}}}$.
To get the first and the last $\eps^3\abs{\eta}$ we used integration by parts
to write $\inner{u}{\eta^\prime}=-\inner{u^\prime}{\eta}$.
Now pick $\eps_0>0$ so small that the coefficient sum of $\abs{\xi}$
and that of $\eps\abs{\eta}$ each becomes $<5$ for $\eps<\eps_0$.
This concludes the proof of IV and Lemma~\ref{le:4.1.4}.
\end{proof}

\newpage
\boldmath
\subsection{Surjectivity}
\label{sec:surjectivity-key}
\unboldmath

\boldmath
\subsubsection{Parabolic estimates}
\unboldmath

\begin{lemma}\label{le:Fredholm}
Let $T\colon X\to Y$ be a Fredholm operator between Banach spaces
and $S\colon X\to Z$ a linear map to a finite dimensional normed space.
Then
$$
   T\oplus S\colon X\to Y\oplus Z
   ,\qquad
   \INDEX(T\oplus S)
   =\INDEX\, T-\dim Z
   ,
$$
is a Fredholm operator of index as displayed.
\end{lemma}

\begin{proof}
Case $S=0$:
In this case $\ker(T\oplus 0)=\ker T$ and
$\im(T\oplus 0)=\im T\times \{0\}$, hence
$
   \coker(T\oplus 0)=(\coker T)\oplus Z
$.
It follows that
\begin{equation*}
\begin{split}
   \INDEX(T\oplus 0):
   &=\dim\ker(T\oplus 0)-\dim\coker(T\oplus 0)
\\
   &=\dim\ker T-\dim\coker(T\oplus Z)
\\
   &=\dim\ker T-\dim\coker T-\dim Z
\\
   &=\INDEX T-\dim Z
   .
\end{split}
\end{equation*}
General case: The operator
$
   0\oplus S\colon X\to 0\oplus Z\subset Y\oplus Z
$
is compact, since $Z$ is of finite dimension.
Fredholm property and index are invariant under compact
perturbation. This proves Lemma~\ref{le:Fredholm}.
\end{proof}

\begin{proposition}[parabolic injectivity estimate,~{\cite[Le.\,D.7]{salamon:2006a}}]\label{prop:D.7}
Let $u$ be a basic path.
Suppose the Fredholm operator $D_u^0\colon \hh^1\to\hh^0$,
see Lemma~\ref{thm:BB}, is \underline{surjective}.
Then there are constants $c_2,\tilde c_2>0$ such that
\begin{equation}\label{eq:D.7}
\begin{split}
{\color{gray}
   \norm{\xi^\prime}
   \le\;
}
   \norm{\xi}+\norm{\xi^{\prime\prime}}+\norm{\p_s\xi}
   &\le c_2\norm{(D_u^0)^*\xi}
\\
{\color{gray}
   \norm{\xi^\prime}
   \le\;
}
   \norm{\xi}+\norm{\xi^{\prime\prime}}+\norm{\p_s\xi}
   &\le \tilde c_2\left(\norm{\xi-(D_u^0)^*\phi}
   +\norm{D_u^0\xi}\right)
\end{split}
\end{equation}
for all compactly supported vector fields
$\xi,\phi\in C_0^\infty(\R\times\SS^1,\C)$.
\end{proposition}

\begin{proof}
The {\color{gray}gray} inequality is by integration by parts and
Young, indeed
\begin{equation}\label{eq:prime-primeprime}
   \norm{\xi^\prime}^2
   =\inner{\xi^\prime}{\xi^\prime}
   =-\inner{\xi^{\prime\prime}}{\xi}
   \le\tfrac12\left(\norm{\xi^{\prime\prime}}^2+\norm{\xi}^2\right)
   \le\left(\norm{\xi^{\prime\prime}}+\norm{\xi}\right)^2
   .
\end{equation}
We prove the remaining two inequalities:
Since $coker D_u^0\simeq \ker (D_u^0)^*$
the first one is the injectivity estimate for $ (D_u^0)^*$.
Following~{\cite[Le.\,D.7]{salamon:2006a}},
to prove the other inequality we consider the operator
$$
   \Dfrak\colon\hh^1\to\hh^0\oplus\frac{\hh^0}{\im (D_u^0)^*}
   ,\quad
   \xi\mapsto \left(D_u^0\xi,[\xi]\right)
   .
$$
We claim that $\Dfrak$ is an injective Fredholm operator.
To see that it is Fredholm note that since $D_u^0$ is Fredholm, so
is $(D_u^0)^*$ as well, and therefore the quotient space
$\hh^0/\im (D_u^0)^*$ is a finite dimensional
vector space. Hence the Fredholm property follows from
Lemma~\ref{le:Fredholm}.
To see that it is injective
suppose that $\xi\in\ker\Dfrak$.
This means that $\xi\in\ker D_u^0$
and $\xi\in\im(D_u^0)^*$.
I.e. there exists $\phi\in\hh^1$ such that $\xi=(D_u^0)^*\phi$
and $0=D_u^0\xi=D_u^0 (D_u^0)^*\phi$.
Taking the inner product with $\phi$ of the last equation 
we obtain $0=\inner{\phi}{D_u^0 (D_u^0)^*\phi}=\norm{(D_u^0)^*\phi}^2$.
Hence $0=(D_u^0)^*\phi=\xi$.
Hence the second inequality in the proposition is the injectivity
estimate for $\Dfrak$.
This finishes the proof of Proposition~\ref{prop:D.7}.
\end{proof}

\boldmath
\subsubsection{Injectivity estimate for $(D_u^\eps)^*$ -- weak norm}
\unboldmath

\begin{proposition}[weak $\eps$-injectivity]\label{prop:4.1.2}
Let $u$ be a basic path
such that $D_u^0$ is \underline{surjective}.
Then there are constants $c_1>0$ and $\eps_0\in(0,1)$
such that
\begin{equation}\label{eq:weak-key}
\begin{split}
   \norm{\zeta}_{0,2,\eps}
   \le\norm{\xi}+\norm{\eta}
   &\le
   c_1\left(\eps^{\frac{2}{3}}
   \Norm{{D_u^\eps}^*\zeta}_{0,2,\eps}
   +\norm{\pi_\eps{D_u^\eps}^*\zeta}\right)
\end{split}
\end{equation}
for every $\zeta=(\xi,\eta)\in C^\infty_0(\R\times\SS^1,\C^2)$
and where $\alpha=\tfrac{4}{3}$ and $\beta=2$.
\end{proposition}

It is this estimate that suggests to choose $\alpha=\frac{4}{3}$
in definition~(\ref{eq:pi_eps}) of the projection $\pi_\eps$.
To exhibit this we still work with $\alpha$ in the proof.

\begin{proof}
Let $c_2$ be the parabolic injectivity constant in Proposition~\ref{prop:D.7}.
With $I_u=di|_u$ given by~(\ref{eq:lin-can-i}),
choosing $c_2$ larger if necessary we may assume that
\begin{equation*}
\small
\begin{split}
   \norm{I_u\xi}
   =\Norm{4\abs{u}^2\xi^\prime+8\inner{\xi}{u} u^\prime}
   \le\sup_{s\in\R} 4\abs{u_s}^2\norm{\xi^\prime}
   +8\norm{u}_\infty\norm{u^\prime}_\infty\norm{\xi}
   \le c_2\norm{{D_u^0}^*\xi}
\end{split}
\end{equation*}
for every $\xi\in C^\infty_0(\R\times\SS^1,\C)$.
We abbreviate $\gamma_u:=\sup_{s\in\R}4\abs{u_s}^2$.

\smallskip\noindent
Assertion one is trivial by~(\ref{eq:0,2,eps-sum}).
We prove the $\norm{\xi}$-estimate.
To find out which $\alpha\in[1,2]$ is best we temporarily work with
general $\alpha$.
Add zero and use Lemma~\ref{le:4.1.4} (constants $\eps_0$ and
$\kappa\ge1$) and the injectivity estimate of ${D_u^0}^*$ to get
\begin{equation*}
\small
\begin{split}
   &\norm{\xi}
   \le\norm{\xi-\pi_\eps\zeta}
   +c_2\norm{{D_u^0}^*\pi_\eps\zeta}
\\
   &\le
{\color{cyan}
   \eps^{\frac{\alpha}{2}+1}\tfrac{\gamma_u}{\eps}
   \norm{\tfrac{\eta-I_u\xi}{4\abs{u}^2}}
   +4\gamma_u\underline{\eps^\alpha}\norm{\eta^\prime}
}
   +\kappa \eps^\alpha\norm{\xi}
   +
{\color{brown}
   c_2\norm{{D_u^0}^*\pi_\eps\zeta-\pi_\eps {D_u^\eps}^*\zeta}
}
   +c_2\norm{\pi_\eps{D_u^\eps}^*\zeta}
\\
   &\stackrel{{\color{gray}3}}{\le}
{\color{cyan}
   \underline{\eps^{\alpha}} 4\gamma_u\kappa_u
   \left(\Norm{{D_u^\eps}^*\zeta}_{0,2,\eps}
   +\Norm{\xi}+\Norm{\eta}
   \right)
}
   +
   \kappa \eps^\alpha\norm{\xi}
   +c_2\norm{\pi_\eps{D_u^\eps}^*\zeta}]
   \;\;
   {\color{gray}
   \text{\tiny , $\eps^\alpha\le\eps^{2-\alpha}$ $\forall\alpha\ge1$}
   }
   \\
   &\quad
   +
{\color{brown}
   c_2c_3
   \left(
\underline{
   {\color{red}\eps^{\frac{\alpha}{2}+1}}\tfrac{\gamma_u}{\eps}
   \norm{\tfrac{I_u\xi-\eta}{4\abs{u}^2}}
   +{\color{red}\eps^{2-\alpha}}\norm{\eta^\prime}
}
   +{\color{red}\eps^{\frac{\alpha}{2}}}\norm{\xi}
   +{\color{red}\eps^{\frac{\alpha}{2}}}\norm{\eta}
    \right)
}
   \quad
   {\color{gray}\;\;
   \text{\tiny , $\eps^{\frac{\alpha}{2}+1}\le\eps^{2-\alpha}$
   $\forall\alpha\ge\tfrac{2}{3}$}
   }
\\
   &\stackrel{{\color{gray}4}}{\le}
   {\color{red}\eps^{2-\alpha}}
   {\color{cyan}\kappa_u(1+{\color{brown}c_2\hat c_3})}
   \left(\Norm{{D_u^\eps}^*\zeta}_{0,2,\eps}
   +\Norm{\xi}
   +\Norm{\eta}
   \right)
   +c_2\norm{\pi_\eps{D_u^\eps}^*\zeta}
   {\color{gray}\;
   \text{\scriptsize ,
   ${\color{brown}\hat c_3}:=c_3\max\{\gamma_u,1\}$}
   }
   \\
   &\quad
   +(\eps^{\frac{\alpha}{2}} \kappa+c_2c_3)
      {\color{red}\eps^{\frac{\alpha}{2}}}\norm{\xi}
   +c_2c_3
   {\color{red}\eps^{\frac{\alpha}{2}}} \norm{\eta}
\\
   &=
    {\color{red}\eps^{2-\alpha}} {\color{cyan} \kappa_u 
   (1+{\color{brown}c_2\hat c_3 })}
   \Norm{{D_u^\eps}^*\zeta}_{0,2,\eps}
   +c_2\norm{\pi_\eps{D_u^\eps}^*\zeta}
   \\
   &\quad
   +(\eps^{\frac{\alpha}{2}}\kappa+c_2c_3
      +\underline{\underline{\eps^{2-\frac{3\alpha}{2}}}}
      {\color{cyan}\kappa_u(1+{\color{brown}c_2\hat c_3})})
      {\color{red}\eps^{\frac{\alpha}{2}}}\norm{\xi}
   +(c_2c_3
   +\eps^{2-\frac{3\alpha}{2}}{\color{cyan}\kappa_u
   (1+{\color{brown}c_2\hat c_3})})
      {\color{red}\eps^{\frac{\alpha}{2}}}\norm{\eta}
   .
\end{split}
\end{equation*}
Inequality two is by adding zero and the triangle inequality.
Inequality three is by the
{\color{cyan} fundamental estimate for ${D_u^\eps}^*$ with constant
$\kappa _u$}, Proposition~\ref{prop:4.1.6-fundamental-est} and uses
that $\eps^{\frac{\alpha}{2}+1}\le\underline{\eps^\alpha}$ since
$\alpha\le 2$.
We also estimated the operator difference by Lemma~\ref{le:4.1.3-v2}
with constant $c_3$.
Inequality four is again by the fundamental estimate and since
$\eps^{\frac{\alpha}{2}+1}\le\eps\eps^{1-\alpha}$ whenever
$\alpha\ge\frac{2}{3}$.
We also use $\eps^\alpha\le\eps^{2-\alpha}$.
Step~5 five just reorders the summands. 
Choose $\eps_0\in(0,1)$ so small that
\begin{equation}\label{eq:cond-xi}
   C_u {\eps_0}^{\frac{\alpha}{4}}
   :=
   (\kappa +c_2c_3
   +{\color{cyan} \kappa_u  (1+{\color{brown}c_2\hat c_3})} +1)
   {\eps_0}^{\frac{\alpha}{{\color{red}4}}}
   <\tfrac{1}{2}
   .
\end{equation}
For $\underline{\underline{\alpha\le\frac{4}{3}}}$
we can incorporate the term $\norm{\xi}$
into the left hand side
and obtain
\begin{equation}\label{eq:result-xi}
   \norm{\xi}
   <
   \eps^{2-\alpha}2\kappa_u  (1+c_2\hat c_3)
      \Norm{{D_u^\eps}^*\zeta}_{0,2,\eps}
   +2c_2\norm{\pi_\eps{D_u^\eps}^*\zeta}
   +\eps^{\frac{\alpha}{4}}\norm{\eta}
   .
\end{equation}
Analogously, we prove the estimate for $\norm{\eta}$, namely
with $\xi_0:=\pi_\eps\zeta$ we have
\begin{equation*}
\small
\begin{split}
   \norm{\eta}
   &\le\norm{\eta-I_u\xi_0}
   +\Norm{4\abs{u}^2\xi_0^\prime+8\inner{u}{\xi_0} u^\prime}
   {\color{gray}\qquad
   \text{\scriptsize ,
   $\hat c_2:=c_2 8\norm{u}_\infty
   \max\{\norm{u}_\infty,\norm{u^\prime}_\infty\}$}
   }
\\
   &\le\norm{\eta-I_u\pi_\eps\zeta}
   +\hat c_2\norm{{D_u^0}^*\xi_0}
\\
   &\le
{\color{cyan}
   \eps\tfrac{\gamma_u}{\eps}\norm{\tfrac{\eta-I_u\xi}{4\abs{u}^2}}
}
   +9\norm{u}_\infty^2
{\color{cyan}
   {\color{brown}\eps^{\frac{\alpha}{2}}}\norm{\eta^\prime}
}
   +\kappa 
   \bigl(\eps^{\frac{\alpha}{2}}\norm{\xi}
   +{\color{blue}\eps^\alpha}\norm{\eta}\bigr)
   {\color{gray}\;\;
   \text{\scriptsize ,
   $\hat \kappa_u:=\kappa_u\max\{\gamma_u,9\norm{u}_\infty^2\}$}
   }
   \\
   &\quad
   +
{\color{brown}
   \hat c_2\norm{{D_u^0}^*\pi_\eps\zeta-\pi_\eps {D_u^\eps}^*\zeta}
}
   +\hat c_2\norm{\pi_\eps{D_u^\eps}^*\zeta}
\\
   &\stackrel{{\color{gray}4}}{\le}
{\color{cyan}
   {\color{brown}\eps^{\frac{\alpha}{2}}}\hat \kappa_u
   \left(\Norm{{D_u^\eps}^*\zeta}_{0,2,\eps}
   +\Norm{\xi}
   +\Norm{\eta}
   \right)
}
   +\kappa \eps^{\frac{\alpha}{2}}\norm{\xi}
   +\kappa {\color{blue}\eps^\alpha}\norm{\eta}
   +\hat c_2\norm{\pi_\eps{D_u^\eps}^*\zeta}
   \\
   &\quad
   +
{\color{brown} 
   \hat c_2 c_3
   \left(
\underline{
   {\color{red}\eps^{\frac{\alpha}{2}+1}}\tfrac{\gamma_u}{\eps}
   \norm{\tfrac{I_u\xi-\eta}{4\abs{u}^2}}
   +{\color{red}\eps^{2-\alpha}}\norm{\eta^\prime}
}
   +{\color{red}\eps^{\frac{\alpha}{2}}}\norm{\xi}
   +{\color{red}\eps^{\frac{\alpha}{2}}}\norm{\eta}
    \right)
}
   {\color{gray}\;\;
   \text{\scriptsize ,
   $\hat c_3:=c_3\max\{\gamma_u,1\}$}
   }
\\
   &\stackrel{{\color{gray}5}}{\le}
{\color{cyan}
   \max\{
   {\color{brown}\eps^{\frac{\alpha}{2}}}, \underline{{\color{red}\eps^{2-\alpha}}}
   \}
   \hat\kappa_u (1+{\color{brown}\hat c_2\hat c_3})
   \left(\Norm{{D_u^\eps}^*\zeta}_{0,2,\eps}
   +\Norm{\xi}
   +\Norm{\eta}
   \right)
}
   +\hat c_2\norm{\pi_\eps{D_u^\eps}^*\zeta}
   \\
   &\quad
   +(\kappa \eps^{\frac{\alpha}{2}}+\hat c_2c_3{\color{red}\eps^{\frac{\alpha}{2}}})
      \Norm{\xi}
   +(\kappa {\color{blue}\eps^\alpha}
      +\hat c_2c_3{\color{red}\eps^{\frac{\alpha}{2}}})
      \Norm{\eta}
\\
   &\stackrel{{\color{gray}6}}{\le}
   {\color{cyan}
   \eps^{\frac{2}{3}}
   \hat\kappa_u (1+{\color{brown}\hat c_2\hat c_3})
   }
   \Norm{{D_u^\eps}^*\zeta}_{0,2,\eps}
   +\hat c_2\norm{\pi_\eps{D_u^\eps}^*\zeta}
   \\
   &\quad
   +
   \left(
   \kappa
   +\hat c_2c_3
   +{\color{cyan} \hat\kappa_u (1+{\color{brown}\hat c_2\hat c_3})}
   \right)
   {\color{red}\eps^{\frac{\alpha}{2}}}\norm{\xi}
   +
   \left(
   \kappa\eps^{\frac{2}{3}}
   +\hat c_2c_3
   +{\color{cyan} \hat\kappa_u (1+{\color{brown}\hat c_2\hat c_3})}
   \right)
   {\color{red}\eps^{\frac{\alpha}{2}}}\norm{\eta}
   .
\end{split}
\end{equation*}
Inequality 4 uses that $\eps\le e^{\frac{\alpha}{2}}$ since $\alpha\le2$.
In inequality 5 we get the strongest estimate for $\alpha=\frac{4}{3}$
since in this case $e^{\frac{\alpha}{2}}=\eps^{2-\alpha}= e^{\frac{2}{3}}$.
We use a hat-ed version of~(\ref{eq:cond-xi}) to incorporate the
term $\norm{\eta}$ into the left hand side. We get
\begin{equation}\label{eq:result-eta}
   \norm{\eta}
   \le
   2\eps^{\frac{2}{3}}\hat\kappa_u(1+\hat c_2\hat c_3)
   \Norm{{D_u^\eps}^*\zeta}_{0,2,\eps}
   +2\hat c_2\norm{\pi_\eps{D_u^\eps}^*\zeta}
   +\eps^{\frac{\alpha}{4}}\norm{\xi}
   .
\end{equation}
Plug~(\ref{eq:result-eta}) into~(\ref{eq:result-xi})
to obtain the claimed $\norm{\xi}$ estimate in the proposition.
Vice versa, one obtains the $\norm{\eta}$ estimate.
This proves Proposition~\ref{prop:4.1.2}.
\end{proof}

\boldmath
\subsubsection{Surjectivity of $D_u^\eps$}
\unboldmath

\begin{theorem}[linear estimate]\label{thm:lin-est}
Let $u$ be a basic path. Then $\exists c_4>0$ with
$$
   \norm{\zeta}_{1,2,\eps}
   \le c_4\left(\eps^2 \norm{{D_{u,v}^\eps}^*\zeta}_{0,2,\eps}
   +\norm{\zeta}_{0,2,\eps}\right)
$$
whenever $\eps\in(0,1]$ and $\zeta\in C_0^\infty(\R\times\SS^1,\C^2)$.
The estimate also holds for $D_{u,v}^\eps$.
\end{theorem}

\begin{proof}
Theorem\,4.3.2
in~\cite{weber:1999a}.
\end{proof}

\begin{theorem}[$\eps$-surjectivity]\label{thm:eps-surjectivity}
Let $u$ be a basic path and suppose that $D_u^0$ is \underline{surjective}.
Then there are constants $c_5>0$ and $\eps_0\in(0,1)$ such
that for any $\eps\in(0,\eps_0)$ there is the injectivity estimate
for the adjoint operator
$$
   \norm{\zeta}_{1,2,\eps}
   \le c_5 \norm{{D_u^\eps}^*\zeta}_{0,2,\eps}
$$
for every $\zeta\in C_0^\infty(\R\times\SS^1,\C^2)$,
equivalently $D_u^\eps\colon\HH^1\to\HH^0$ is surjective.
\end{theorem}

\begin{proof}
In Theorem~\ref{thm:lin-est} use Proposition~\ref{prop:4.1.2}
on $\norm{\zeta}_{0,2,\eps}$,
then Lemma~\ref{le:4.1.4}.
\end{proof}

\subsubsection{Right inverse and key estimate}
\unboldmath

If $D_u^\eps$ is surjective, then ${D_u^\eps}^*$ is injective since
$\ker {D_u^\eps}^*=\coker D_u^\eps$.
Since $\coker {D_u^\eps}^*=\ker D_u^\eps$,
the composition of bounded linear operators
\begin{equation*}\label{eq:T^eps}
\begin{tikzcd} [row sep=tiny, column sep=large]
\HH^2
\arrow[r, tail, "{D_u^\eps}^*"]
  &\HH^1
  \arrow[r, two heads, "D_u^\eps"]
    &\HH^0
\end{tikzcd} 
\end{equation*}
is a bounded bijection. So the inverse
$\left(D_u^\eps{D_u^\eps}^*\right)^{-1}$ is bounded.

\begin{definition}[right inverse]\label{def:Q_u^eps}
The compositions of bounded linear operators
\begin{equation*}
\begin{split}
   Q_u^0:
   &={D_u^0}^*\bigl(D_u^0{D_u^0}^*\bigr)^{-1}
   \colon\hh^0\to\hh^1
\\
   Q_u^\eps:
   &={D_u^\eps}^*\bigl(D_u^\eps{D_u^\eps}^*\bigr)^{-1}
   \colon\HH^0\to\HH^1
\end{split}
\end{equation*}
define a \textbf{right inverse} of $D_u^\eps\colon\HH^1\to\HH^0$,
respectively of $D_u^0\colon\hh^1\to\hh^0$.
\end{definition}

\begin{theorem}[key estimate]\label{thm:key}
Set $\alpha=\frac{4}{3}$ and $\beta=2$
in $\pi_\eps$; see~(\ref{eq:pi_eps}).
Let $u$ be a basic path such that $D_u^0$ is \underline{surjective}.
%
Then there exist constants $c>0$ and
$\eps_0\in(0,1)$ such that for any $\eps\in(0,\eps_0)$
the following estimates hold true
\begin{equation}\label{eq:key}
\begin{split}
   \Norm{{D_u^\eps}^*\zeta}_{1,2,\eps}
   &\le c\left(\Norm{D_u^\eps{D_u^\eps}^*\zeta}_{0,2,\eps}
   +{\color{red}\eps^{\frac{1}{3}}\Norm{(\xi^*)^\prime}}\right)
\\
   \Norm{\xi^*}
   \le\Norm{\zeta^*}_{0,2,\eps}
   &\le c\left(\eps^{\frac{2}{3}}\Norm{D_u^\eps\zeta^*}_{0,2,\eps}
   +\Norm{\pi_\eps D_u^\eps\zeta^*}
   +{\color{red}\eps^{\frac{1}{3}}\Norm{(\xi^*)^\prime}}
   \right)
\\
   \Norm{\eta^*}
   &\le c\left(\eps^{\frac{2}{3}}\Norm{D_u^\eps\zeta^*}_{0,2,\eps}
   +\Norm{\pi_\eps D_u^\eps\zeta^*}
   +{\color{red}\Norm{(\xi^*)^\prime}}
   \right)
\end{split}
\end{equation}
for every $\zeta=(\xi,\eta)\in C_0^\infty(\R\times\SS^1,\C^2)$
where $\zeta^*=(\xi^*,\eta^*):={D_u^\eps}^*(\xi,\eta)$.
\end{theorem}

\begin{proof}
Given $u$, let $\eps_0\in(0,1)$ and $c_1>0$
be the constants in Proposition~\ref{prop:4.1.2}.  Choose $\eps_0$
smaller, if necessary, so Lemma~\ref{le:4.1.4}
(thus Lemma~\ref{le:4.1.5}) apply.
Pick $\eps\in(0,\eps_0)$.
Pick $\zeta=(\xi,\eta)\in C_0^\infty(\R\times\SS^1,\C^2)$ and denote
$$
   \zeta^*:=(\xi^*,\eta^*):=(D_u^\eps)^*\zeta
   ,\qquad
   \gamma_u:=\sup_{s\in\R}4\abs{u_s}^2
   .
$$
Let $\tilde c_2$ be as in Proposition~\ref{prop:D.7} (parabolic injectivity)
and $c_3$ as in Lemma~\ref{le:4.1.3-v2} (operator difference).
By Proposition~\ref{prop:D.7} with $\xi=\pi_\eps\zeta^*$ and
$\phi=\pi_\eps\zeta$ we get inequality one in what follows,
then add zero to get inequality two
\begin{equation*}
\small
\begin{split}
   \norm{\pi_\eps\zeta^*}
   &\le \tilde c_2\norm{\pi_\eps\zeta^* -{D_u^0}^*\pi_\eps\zeta}
   +\tilde c_2\norm{D_u^0\pi_\eps\zeta^*}
\\
   &\le
   \tilde c_2
{\color{brown}
   \norm{\pi_\eps{D_u^\eps}^*\zeta-{D_u^0}^*\pi_\eps\zeta}
}
   +\tilde c_2
{\color{cyan}
   \norm{D_u^0\pi_\eps\zeta^*-\pi_\eps D_u^\eps\zeta^*}
}
   +\tilde c_2\norm{\pi_\eps D_u^\eps\zeta^*}
\\
   &\stackrel{{\color{gray}3}}{\le}
{\color{brown}
   \tilde c_2c_3
   \left(
   \eps^{1+\frac{\alpha}{2}}\tfrac{\gamma_u}{\eps}
   \norm{\tfrac{di|_u\xi-\eta}{4\abs{u}^2}}
\underline{
   +\eps^{2-\alpha}\norm{\eta^\prime}
}
   +{\color{blue}\eps^{\frac{\alpha}{2}}}\norm{\xi}
   +{\color{blue}\eps^{\frac{\alpha}{2}}}\norm{\eta}
    \right)
}
   +\tilde c_2\Norm{\pi_\eps D_u^\eps\zeta^*}
   \\
   &\quad
   +\tilde c_2
{\color{cyan}
   c_3
   \left(
   \eps^{1+\frac{\alpha}{2}}\tfrac{\gamma_u}{\eps}
   \norm{\tfrac{di|_u\xi^*-\eta^*}{4\abs{u}^2}}
\underline{
   +\eps^{2-\alpha}\norm{(\eta^*)^\prime}
}
   +{\color{blue}\eps^{\frac{\alpha}{2}}}\norm{\xi^*}
   +{\color{blue}\eps^{\frac{\alpha}{2}}}\norm{\eta^*}
    \right)
}
\\
   &\quad
   {\color{gray}\;\;
   \text{\scriptsize ,
   $\hat c_3:=c_3\max\{\gamma_u,1\}$}
   }
\\
   &\stackrel{{\color{gray}4}}{\le}
{\color{brown}
   \tilde c_2\hat c_3
   \Bigl(
   \kappa_u\eps^{2-\alpha}
\overbrace{
   \norm{{D^\eps_u}^*\zeta}_{0,2,\eps}
}^{\le\norm{\xi^*}+\eps\norm{\eta^*}}
   +
\overbrace{
   \kappa_u\eps^{2-\alpha}
   \bigl(
   \norm{\xi}+\norm{\eta}
   \bigr)
   +{\color{blue}\eps^{\frac{\alpha}{2}}}\norm{\xi}
   +{\color{blue}\eps^{\frac{\alpha}{2}}}\norm{\eta}
}^{\le \eps^{\frac{\alpha}{2}}\kappa_u 2c_1(\eps^{2-\alpha}+10)
      \Norm{\zeta^*}_{0,2,\eps} (\ref{eq:weak-key}) (\ref{eq:4.1.4})}
   \Bigr)
}
   +\tilde c_2\Norm{\pi_\eps D_u^\eps\zeta^*}
   \\
   &\quad
   +\tilde c_2
{\color{cyan}
   \hat c_3
   \Bigl(
   \kappa_u\eps^{2-\alpha}
   \bigl(
   \norm{D^\eps_u\zeta^*}_{0,2,\eps}+\norm{\xi^*}
   +\norm{\eta^*}
   \bigr)
   +{\color{blue}\eps^{\frac{\alpha}{2}}}\norm{\xi^*}
   +{\color{blue}\eps^{\frac{\alpha}{2}}}\norm{\eta^*}
    \Bigr)
}
\\
   &\stackrel{{\color{gray}5}}{\le}
{\color{cyan}
   \tilde c_2\hat c_3\kappa_u \eps^{\frac{2}{3}}
   \Norm{D_u^\eps\zeta^*}_{0,2,\eps}
}
   +\tilde c_2\Norm{\pi_\eps D_u^\eps\zeta^*}
   +c_u\bigl(
   \eps^{\frac{2}{3}}\norm{\xi^*}
   +\eps^{\frac{2}{3}}\norm{\eta^*}
   \bigr)
   .
\end{split}
\end{equation*}
Inequality~3 uses \underline{both} versions of the operator difference
Lemma~\ref{le:4.1.3-v2}.
Inequality~4 is by the fundamental estimate
Proposition~\ref{prop:4.1.6-fundamental-est}
for $(D_u^\eps)^*$ to deal with $\eta^\prime$
and for $D_u^\eps$ to deal with $(\eta^*)^\prime$, constant $\kappa_u$.
Inequality~5 uses the fact that
$\Norm{(D_u^\eps)^*\zeta}_{0,2,\eps}\le\norm{\xi^*}+\eps\norm{\eta^*}$
as well as estimate~(\ref{eq:weak-key}) and 
line four in~(\ref{eq:4.1.4}).

\smallskip
Using the prepared estimate for $\pi_\eps\zeta^*$
we now estimate the first component $\xi^*$.
By Lemma~\ref{le:4.1.4} with constant $\kappa$ we get
\begin{equation*}
\small
\begin{split}
   \norm{\xi^*}
   &\le \norm{\xi^*-\pi_\eps\zeta^*}
   +\norm{\pi_\eps\zeta^*}
\\
   &\le {\color{cyan} 
   \eps^{1+\frac{\alpha}{2}}\tfrac{\gamma_u}{\eps}
   \norm{\tfrac{\eta^*-di|_u\xi^*}{4\abs{u}^2}}
   +4\gamma_u\eps^\alpha\norm{(\eta^*)^\prime}
   }
   +\kappa\underline{\eps^\alpha}\norm{\xi^*}
   +
{\color{brown}
   \norm{\pi_\eps\zeta^*}
}
   {\color{gray}\qquad
   \text{\scriptsize ,
   $\hat \kappa_u:=\kappa_u 4\gamma_u$}
   }
\\
   &\stackrel{{\color{gray}3}}{\le}
   {\color{cyan}
   \hat\kappa_u
   \underline{\eps^{\alpha}}
   \left(\Norm{D_u^\eps\zeta^*}_{0,2,\eps}
   +\Norm{\xi^*}
   +\Norm{\eta^*}
   \right)
}
   +\kappa\underline{\eps^\alpha}\norm{\xi^*}
   \\
   &\quad
{\color{brown}
   \tilde c_2\hat c_3\kappa_u \eps^{\frac{2}{3}}
   \Norm{D_u^\eps\zeta^*}_{0,2,\eps}
   +\tilde c_2\Norm{\pi_\eps D_u^\eps\zeta^*}
   +c_u\left(
   \eps^{\frac{2}{3}}\norm{\xi^*}
   +\eps^{\frac{2}{3}}\norm{\eta^*}
   \right)
}
\\
   &\stackrel{{\color{gray}4}}{\le}
   \bigl(\hat\kappa_u\eps^{\frac{2}{3}}+\tilde c_2\hat c_3\kappa_u\bigr)
   \eps^{\frac{2}{3}}\norm{D_u^\eps\zeta^*}_{0,2,\eps}
   +\tilde c_2\norm{\pi_\eps D_u^\eps\zeta^*}
   \\
   &\quad
   +\bigl(\eps^{\frac{2}{3}} \hat\kappa_u+\eps^{\frac{2}{3}}\kappa+c_u\bigr)
   \eps^{\frac{2}{3}}\norm{\xi^*}
   +\bigl(\eps^{\frac{2}{3}}\hat\kappa_u
   +c_u\bigr)
   \eps^{\frac{2}{3}}\norm{\eta^*}
   .
\end{split}
\end{equation*}
Inequality 3 is by the fundamental estimate,
Proposition~\ref{prop:4.1.6-fundamental-est},
with constant $\kappa_u$.
We also used the previously prepared estimate for $\norm{\pi_\eps\zeta^*}$.
Inequality~4 re-orders the summands.
Choose $\eps_0\in(0,1)$ so small
that
\begin{equation}\label{eq:cond-xi-2}
   C_u\eps_0^{\frac{1}{3}}
   :=\left(\hat\kappa_u+\kappa+c_u+1\right)
   \eps_0^{\frac{1}{3}}
   <\tfrac{1}{2}
   .
\end{equation}
Then we can incorporate the term $\norm{\xi^*}$ into the left hand side
and obtain
\begin{equation}\label{eq:result-xi*}
\begin{split}
   \norm{\xi^*}
   &\le
    2\left(\hat\kappa_u+\tilde c_2\hat c_3\right)
   \eps^{\frac{2}{3}}\norm{D_u^\eps\zeta^*}_{0,2,\eps}
   +2\tilde c_2\norm{\pi_\eps D_u^\eps\zeta^*}
   +\eps^{\frac{1}{3}}\norm{\eta^*}
   .
\end{split}
\end{equation}
Analogously as for $\norm{\xi^*}$, we prepare the estimate for
$\norm{\eta^*}$. By~(\ref{eq:lin-can-i}) we get
\begin{equation*}
\small
\begin{split}
   &\Norm{I_u\pi_\eps\zeta^*}
\\
   &=\Norm{4\abs{u}^2(\pi_\eps\zeta^*)^\prime
   +
{\color{brown}
   8\inner{u}{\pi_\eps\zeta^*} u^\prime
}
   }
\\
   &\le\Norm{4\abs{u}^2
   \left([\p_\tau,T^{-1}]-T^{-1}{\color{red}\p_\tau}\right)
   \left({\color{red}\xi^*}-{\color{cyan}\eps^2 4\abs{u}^2(\eta^*)^\prime
   -8\eps^2\inner{u}{(\eta^*)^\prime} u}\right)}
   +
{\color{brown} 
   C\Norm{\pi_\eps\zeta^*}
}
\\
   &\le\gamma_u C_1 \eps^\alpha\norm{\pi_\eps\zeta^*}
   +
   \Norm{4\abs{u}^2T^{-1}{\color{red}\p_\tau}\left({\color{red}\xi^*}
   -{\color{cyan}\eps^2 4\abs{u}^2(\eta^*)^\prime
   -8\eps^2\inner{u^\prime}{\eta^*} u}\right)}
   +
{\color{brown} 
   C\Norm{\pi_\eps\zeta^*}
}
\\
   &\le
   (\gamma_u C_1+C)
   \Bigl(
   {\color{cyan}
   \tilde c_2\hat c_3\kappa_u \eps^{\frac{2}{3}}
   \Norm{D_u^\eps\zeta^*}_{0,2,\eps}
}
   +\tilde c_2\Norm{\pi_\eps D_u^\eps\zeta^*}
   +c_u\bigl(
   \eps^{\frac{2}{3}}\norm{\xi^*}
   +\eps^{\frac{2}{3}}\norm{\eta^*}
   \bigr)
   \Bigr)
\\
   &\quad
   +\gamma_u{\color{red}\norm{(\xi^*)^\prime}}
   +4\eps^{2-\alpha}\norm{\eta^*}
   +8\gamma_u\norm{u^\prime}_\infty\norm{u}_\infty\eps^2\norm{\eta^*}
\\
   &\stackrel{{\color{gray}4}}{\le} d_u
   \left(
   \eps^{\frac{2}{3}}\Norm{D_u^\eps\zeta^*}_{0,2,\eps}
   +\Norm{\pi_\eps D_u^\eps\zeta^*}
   +\eps^{\frac{2}{3}}\norm{\xi^*}
   +\eps^{\frac{2}{3}}\norm{\eta^*}
   \right)
   +\gamma_u{\color{red}\norm{(\xi^*)^\prime}}
   .
\end{split}
\end{equation*}
Inequality one is by definition~(\ref{eq:pi_eps}) of $\pi_\eps$.
Inequality two holds by the commutator
Lemma~\ref{le:commutators}~{\color{gray}1} 
for some constant $C_1=C_1(u)$.
We also integrated by parts
$\inner{u}{(\eta^*)^\prime}=-\inner{u^\prime}{\eta^*}$.
Inequality three uses the estimate for $\Norm{\pi_\eps\zeta^*}$
prepared earlier in this proof.
We also applied the derivative eater Lemma~\ref{le:4.1.5}.
Inequality four just summarizes the estimate.

Next we add zero and then use Lemma~\ref{le:4.1.4} with constant
$\kappa$ to get
\begin{equation*}
\begin{split}
   \norm{\eta^*}
   &\le
   \norm{\eta^*-I_u \pi_\eps\zeta^*}
   +\Norm{I_u \pi_\eps\zeta^*}
\\
   &\le
{\color{cyan}
   \eps \tfrac{1}{\eps}\norm{\eta^*-I_u\xi^*}
   +3\gamma_u
   \eps^{\frac{\alpha}{2}}\norm{(\eta^*)^\prime}
}
   +\kappa\eps^{\frac{\alpha}{2}}\norm{\xi^*}
   +\kappa\eps^\alpha\norm{\eta^*}
{\color{brown}
   +\norm{I_u\pi_\eps\zeta^*}
}
\\
   &\le
{\color{cyan}
   \eps^{\frac{\alpha}{2}}(1+3\gamma_u)\kappa_u
   \left(\Norm{D_u^\eps\zeta^*}_{0,2,\eps}
   +\Norm{\xi^*}
   +\Norm{\eta^*}
   \right)
}
   +\kappa\eps^{\frac{\alpha}{2}}\norm{\xi^*}
   +\kappa\eps^\alpha\norm{\eta^*}
\\
   &\quad
   +
{\color{brown}
   d_u
   \left(
   \eps^{\frac{2}{3}}\Norm{D_u^\eps\zeta^*}_{0,2,\eps}
   +\Norm{\pi_\eps D_u^\eps\zeta^*}
   +\eps^{\frac{2}{3}}\norm{\xi^*}
   +\eps^{\frac{2}{3}}\norm{\eta^*}
   \right)
   +\gamma_u{\color{red}\norm{(\xi^*)^\prime}}
}
\\
   &\le e_u
   \Bigl(
   \eps^{\frac{2}{3}}\Norm{D_u^\eps\zeta^*}_{0,2,\eps}
   +
   \Norm{\pi_\eps D_u^\eps\zeta^*}
   +\eps^{\frac{2}{3}}\norm{\xi^*}
   +
   \eps^{\frac{2}{3}}\norm{\eta^*}
   \Bigr)
   +\gamma_u{\color{red}\norm{(\xi^*)^\prime}}
   .
\end{split}
\end{equation*}
Inequality 3 is by the fundamental estimate,
Proposition~\ref{prop:4.1.6-fundamental-est},
for $D_u^\eps$ with constant $\kappa_u$.
Inequality~4 re-orders the summands for some constant $e_u$.
Choose $\eps_0\in(0,1)$ so small
that
\begin{equation}\label{eq:cond-eta-2}
   D_u\eps_0^{\frac{1}{3}}
   :=\left(e_u+1\right)
   \eps_0^{\frac{1}{3}}
   <\tfrac{1}{2}
   .
\end{equation}
Then we can incorporate the term $\norm{\eta^*}$ into the left hand side
and obtain
\begin{equation}\label{eq:result-eta*}
\begin{split}
   \norm{\eta^*}
   &\le
    2e_u\eps^{\frac{2}{3}}\Norm{D_u^\eps\zeta^*}_{0,2,\eps}
   +2e_u\norm{\pi_\eps D_u^\eps\zeta^*}
   +\eps^{\frac{1}{3}}\norm{\xi^*}
   +2\gamma_u{\color{red}\norm{(\xi^*)^\prime}}
   .
\end{split}
\end{equation}
Note that adding $+1$ in~(\ref{eq:cond-eta-2})
implies that $\eps^{\frac{1}{3}}<\frac12$.
Inserting~(\ref{eq:result-eta*}) into~(\ref{eq:result-xi*}) proves the
$\norm{\xi^*}$ estimate in~(\ref{eq:key}).
Vice versa, inserting~(\ref{eq:result-xi*})
into~(\ref{eq:result-eta*}) proves the
$\norm{\eta^*}$ estimate in~(\ref{eq:key}).
The estimates for $\xi^*$ and $\eta^*$ just proved
imply the estimate for  $\norm{\zeta^*}_{0,2,\eps}$ in~(\ref{eq:key}).
%
%
We get the estimate for  $\norm{\zeta^*}_{1,2,\eps}$ as follows.
By Theorem~\ref{thm:lin-est} for $D_u^\eps$ applied to $\zeta^*$ we
get inequality one
\begin{equation*}
\begin{split}
   \Norm{\zeta^*}_{1,2,\eps}
   &\le c_4\left(\eps^2 \Norm{D_u^\eps\zeta^*}_{0,2,\eps}
   +\Norm{\zeta^*}_{0,2,\eps}\right)
\\
   &
   \le \tilde c
   \left(
   \eps^{\frac{2}{3}}\Norm{D_u^\eps\zeta^*}_{0,2,\eps}
   +\Norm{\pi_\eps D_u^\eps\zeta^*}
   +{\color{red}\eps^{\frac{1}{3}}\Norm{(\xi^*)^\prime}}
   \right)
\\
   &\le10\tilde c \Norm{D_u^\eps\zeta^*}_{0,2,\eps}
   +\tilde c{\color{red}\eps^{\frac{1}{3}}\Norm{(\xi^*)^\prime}}
   .
\end{split}
\end{equation*}
Inequality two is by the estimate for $\norm{\zeta^*}_{0,2,\eps}$
in~(\ref{eq:key}) just proved.
Inequality three estimates $\pi_\eps$
according to~(\ref{eq:4.1.4}).
This proves Theorem~\ref{thm:key}.
\end{proof}

\newpage 
\boldmath
\section{Case \boldmath$D_u^0$ surjective}
\label{sec:kernel-iso-Tt}
\unboldmath

We show that the vector spaces $\ker D_u^0$ and $\ker D_u^\eps$ are
isomorphic for any small $\eps>0$ by constructing two injective
linear maps
\begin{equation*}
\begin{tikzcd}[column sep=large]
\ker D_u^0
\arrow[rr, tail, shift left=0.8ex, 
            "{\text{$\mathcal{T}_u^\eps$ (\ref{eq:Tt_u^eps})}}"]
  &&\ker D_u^\eps
  \arrow[ll, tail, shift left=0.8ex,
              "{\text{$\mathfrak{t}_u^\eps$ (\ref{eq:tfrak^eps})}}"]
   .
\end{tikzcd} 
\end{equation*}
The dimension of $\ker D_u^\eps$ is finite, since $D_u^\eps$ is
Fredholm by~\cite[Thm.\,A]{Frauenfelder:2026d}.
Hence the dimension of $\ker D_u^0$ is also finite,
since $\Tt_u^\eps$ is a linear injection for small $\eps>0$
by Theorem~\ref{thm:inj-1}.
Now there is equality $\dim\ker D_u^0=\dim\ker D_u^\eps$,
since $\tfrak_u^\eps$ is also a linear injection
by Theorem~\ref{thm:surj-1}.
Consequently both linear maps
$\Tt_u^\eps$ and $\tfrak_u^\eps$ are isomorphisms.
This proves

\begin{theoremABC}\label{thm:kernel-isomorphism}
For a basic path $u$ there exists $\eps_0>0$ and
an isomorphism $\Tt_u^\eps\colon\ker D_u^0\to\ker D_u^\eps$
between finite dimensional vector spaces
$\forall\eps\in(0,\eps_0)$.
\end{theoremABC}

\begin{proof}
Theorem~\ref{thm:inj-1} and Theorem~\ref{thm:surj-1}.
\end{proof}

\boldmath
\subsection{The isomorphism $\Tt_u^\eps\colon\ker D_u^0\to\ker D_u^\eps$}
\unboldmath

By Proposition~\ref{prop:eta-xi} for $\xi\in \ker D^0_u$
and with $\eta_\xi$ as in~(\ref{eq:lin-can-i}) there is the identity
\begin{equation}\label{eq:small-initial-value}
   D_u^\eps
   \begin{pmatrix}\xi\\\eta_\xi\end{pmatrix}
   =
   \begin{pmatrix}
   0\\\p_s\eta_{\xi}
   \end{pmatrix}
\end{equation}
which we use in the following definition.
Recall $\Ii$ from~(\ref{eq:lin-can-iota}).

\begin{definition}\label{def:Tt_u^eps}
Let $u$ be a basic path and $\eps>0$
small. Define the map
\begin{equation}\label{eq:Tt_u^eps}
\begin{tikzcd} [row sep=tiny, column sep=large]
\Tt_u^\eps\colon \hh^1\supset \ker D_u^0
\arrow[r, tail, "\Ii"]
  &\HH^1
  \arrow[r, two heads, "\1-Q_u^\eps D_u^\eps"]
    &\ker D_u^\eps\subset \HH^1
\\
{\color{white}.}\qquad\qquad\xi
\arrow[r, mapsto]
  &\begin{pmatrix}\xi\\\eta_\xi\end{pmatrix}
  \arrow[r, mapsto]
  &\zeta_\xi-\zeta^*
   =\begin{pmatrix}\xi-\xi^*\\\eta_\xi-\eta^*\end{pmatrix}
\end{tikzcd} 
\end{equation}
where $Q_u^\eps$ is the right inverse of $D_u^\eps$ from
Definition~\ref{def:Q_u^eps} and
\begin{equation}\label{eq:zeta**}
   \zeta_\xi
   :=\Ii\xi
   =\begin{pmatrix}\xi\\\eta_\xi\end{pmatrix}
   ,\qquad
   \zeta^*
   =\begin{pmatrix}\xi^*\\\eta^*\end{pmatrix}
   :=Q_u^\eps\begin{pmatrix}0\\\p_s \eta_\xi\end{pmatrix}
   .
\end{equation}
The map $\Tt_u^\eps$ indeed takes values in $\ker D_u^\eps$
by~(\ref{eq:small-initial-value}) and since $D_u^\eps Q_u^\eps=\Id$.
\end{definition}

\boldmath
\subsection{Parabolic bootstrapping along $\ker D_u^0$ and
$\ker (D_u^0)^*$}
\label{sec:par-boot}
\unboldmath

The whole \S\ref{sec:par-boot} applies to the kernel of
$\pm\p_s+A_s^0$, i.e. the kernel of $D_u^0$ (upper sign)
and of $(D_u^0)^*$ (lower sign).
By~(\ref{eq:D_u^0})
any $\xi\in\ker (\pm\p_s+A_s^0)$
satisfies the first of the following identities
\begin{align}
   \left(\pm\p_s-4\abs{u}^2\p_\tau^2\right)\xi
   &=
   -4\abs{u^\prime}^2\xi
   +\tfrac{2\xi}{\abs{u}^4}
   -M_u\xi
   +8\inner{u}{\xi} u^{\prime\prime}
   +8\inner{u^{\prime\prime}}{\xi}u
   -\tfrac{8\inner{u}{\xi}u}{\abs{u}^6}
   \nonumber
\\
   \left(\pm\p_s-4\abs{u}^2\p_\tau^2\right)\xi^\prime
   &=
   -4\abs{u^\prime}^2\xi^\prime
   +\tfrac{2\xi^\prime}{\abs{u}^4}
   -(M_u)^\prime\xi-M_u\xi^\prime
   \nonumber
   \\
   &\quad
   +8\inner{u}{\xi} u^{\prime\prime\prime}
   +8\inner{u^{\prime\prime}}{\xi}u^\prime
   -\tfrac{8\inner{u}{\xi}u^\prime}{\abs{u}^6}
   \label{eq:boot-2}
   .
\end{align}
Identity two follows from identity one by applying $\p_\tau$,
taking into account that $\inner{\cdot}{\cdot}$ is
the slice-wise, ie. the $L^2(\SS^1,\C)$, inner product and $\abs{\cdot}$
the induced norm.

\boldmath
\subsubsection*{Bootstrap inequality}
\unboldmath

\begin{lemma}\label{le:par-boot}
Assume $u$ is a basic path. Then
\begin{equation}\label{eq:par-boot}
\begin{split}
   \norm{\p_s \xi }^2
   +\Norm{4\abs{u}^2 \xi ^{\prime\prime}}^2
   &\le\Norm{\left(\pm\p_s- 4\abs{u}^2\p_\tau^2\right) \xi }^2
   +c_u\norm{ \xi ^\prime}^2
\end{split}
\end{equation}
for every $ \xi \in C^\infty_0(\R\times\SS^1,\C)$
where $\norm{\cdot}=\Norm{\cdot}_{L^2(\R\times\SS^1,\C)}$
and $\Abs{\cdot}=\Abs{\cdot}_{L^2(\SS^1,\C)}$.
\end{lemma}

\begin{proof}
Multiplying out the inner product we get 
\begin{equation}\label{eq:jgbhgvgh}
\small
\begin{split}
   \INNER{\pm\p_s \xi-4\abs{u}^2 \xi ^{\prime\prime}}
   {\pm\p_s \xi-4\abs{u}^2 \xi ^{\prime\prime}}
   &=\norm{\p_s \xi }^2+\norm{4\Abs{u}^2 \xi ^{\prime\prime}}^2
   \mp 2\inner{\p_s \xi }{4\Abs{u}^2 \xi ^{\prime\prime}}
   .
\end{split}
\end{equation}
Now we  consider the mixed term.
Applying twice integration by parts with respect to the $\tau$-variable
yields equality 1 in what follows, whereas once integrating by
parts with respect to the $s$-variable yields equality 2
\begin{equation*}
\begin{split}
   &\int_{-\infty}^\infty
   \inner{\p_s \xi _s}{4\Abs{u_s}^2 \xi _s^{\prime\prime}}_{L^2(\SS^1)} ds
\\
   &\stackrel{{\color{gray}1}}{=}\int_{-\infty}^\infty
   \inner{\p_s \xi _s^{\prime\prime}}{4\Abs{u_s}^2 \xi _s}_{L^2(\SS^1)} ds
\\
   &\stackrel{{\color{gray}2}}{=}\int_{-\infty}^\infty
   \inner{ \xi _s^{\prime\prime}}{-8\inner{u_s}{\p_su_s} \xi
     _s-4\Abs{u_s}^2\p_s \xi _s}_{L^2(\SS^1)} ds
   .
\end{split}
\end{equation*}
Now we take the final summand to the left hand side
to get equality 2 below
\begin{equation*}
\begin{split}
   2\inner{\p_s \xi }{4\Abs{u}^2 \xi ^{\prime\prime}} :
   &=2 \int_{-\infty}^\infty
   \inner{\p_s \xi _s}{4\Abs{u_s}^2 \xi _s^{\prime\prime}}_{L^2(\SS^1)} ds
\\
   &\stackrel{{\color{gray}2}}{=}-\int_{-\infty}^\infty
   \inner{ \xi _s^{\prime\prime}}{8\inner{u_s}{\p_su_s} \xi _s}_{L^2(\SS^1)} ds
\\
   &\stackrel{{\color{gray}3}}{=}\int_{-\infty}^\infty 8\inner{u_s}{\p_su_s}
   \Abs{ \xi _s^\prime}^2 ds
   .
\end{split}
\end{equation*}
Equality 3 is again by integration by parts with respect to the
$\tau$-variable.
We estimate the absolute value as follows
\begin{equation*}
   \Abs{2\inner{\p_s \xi }{4\Abs{u}^2 \xi ^{\prime\prime}}}
   \le c_u\norm{\xi ^\prime}^2
   .
\end{equation*}
Using this estimate in identity~(\ref{eq:jgbhgvgh}) proves Lemma~\ref{le:par-boot}.
\end{proof}

\newpage 
\boldmath
\subsection{Injectivity of $\Tt_u^\eps$}
\label{sec:inj-Tt-hat}
\unboldmath

\begin{theorem}[injective]\label{thm:inj-1}
Given $u$, then there exists a constant $\eps_0\in(0,1)$
such that $\forall\eps\in(0,\eps_0)$ the linear map
$\Tt_u^\eps\colon \ker D_u^0\to\ker D_u^\eps$ is injective.
\end{theorem}

\begin{proof}
To show injectivity of $\Tt_u^\eps$, suppose
$\xi\in\ker\Tt_u^\eps \subset\ker D_u^0$.
Set $(\xi^*,\eta^*):=Q_u^\eps(0,\p_s\eta_\xi)$,
see~(\ref{eq:zeta**}), then
$
   D_u^\eps(\xi^*,\eta^*)
   =(0,\p_s\eta_\xi)
$,
see~(\ref{eq:small-initial-value}).
Definition~\ref{def:Tt_u^eps} of $\Tt_u^\eps$
together with estimate~(\ref{eq:0,2,eps-sum}) for the
$(0,2,\eps)$-norm yield inequality one:
\begin{equation*}
\small
\begin{split}
   0=
   \sqrt{2}\norm{\Tt_u^\eps \xi}_{0,2,\eps}
   &\ge
   \norm{\xi-\xi^*}+\eps\norm{\eta_\xi-\eta^*}
\\
   &\ge
   \left(\norm{\xi}-\norm{\xi^*}\right)
   +\eps\left(\norm{\eta_\xi}-\norm{\eta^*}\right)
\\
   &\ge
   \bigl(1-\hat c_u\eps^{\frac{2}{3}}-\hat c_u\eps^{\frac{5}{3}}\bigr)\norm{\xi}
   +\eps\norm{\eta_\xi}
   \ge
   \tfrac12\norm{\xi}
   .
\end{split}
\end{equation*}
Inequality two is a consequence of the triangle inequality.
Inequality three uses the estimates for terms~1 and~2
\emph{provided below}.
Inequality four holds true by choosing $\eps_0>0$ sufficiently small.
So $\xi=0$ and this proves Theorem~\ref{thm:inj-1}.

\medskip\noindent
By Proposition~\ref{prop:D.7} with $\phi=0$ and constant $c_2$
using that $\xi\in\ker D_u^0$ we get
\begin{equation}\label{eq:par-ker-est}
\begin{split}
   \norm{\xi}_{W^{1,2}_{\hfrak_0}\cap L^2_{\hfrak_1}}+\norm{\xi^\prime}
   &\le\norm{\xi}+\norm{\p_s\xi}+\norm{\xi^\prime}+\norm{\xi^{\prime\prime}}
   \le c_2 \norm{\xi}
\end{split}
\end{equation}
by~(\ref{eq:prime-primeprime}).
For derivatives of the linearization $\eta_\xi:=di|_u\xi$
see~(\ref{eq:eta_xi}).

\smallskip\noindent
\textbf{Term~1.}
The key estimate~(\ref{eq:key}) for $\alpha=\frac{4}{3}$ and 
$D_u^\eps(\xi^*,\eta^*)=(0,\p_s\eta_\xi)$~yield
\begin{equation}\label{eq:Term-1}
\begin{split}
   \norm{\xi^*}
   &\le
\underline{
   c\bigl(\eps^{\frac{2}{3}}\norm{(0,\p_s\eta_\xi)}_{0,2,\eps}
   +\norm{\pi_\eps (0,\p_s\eta_\xi)}
{\color{red}
   +\eps^{\frac{2}{3}}\norm{(\xi^*)^\prime}
}
   \bigr)
}
\\
   &=c \eps^{1+\frac{2}{3}}\norm{\p_s\eta_\xi}
   +c\eps^2\norm{4\abs{u}^2T^{-1}\p_\tau\p_s\eta_\xi
   -8T^{-1}\inner{u^\prime}{\eta_\xi}u}
{\color{red}
   +c\eps^{\frac{2}{3}}\norm{\xi^\prime}
}
\\
   &\le
   cc_u\eps^{1+\frac{2}{3}} \norm{\xi}
   +c\tilde c_u\eps^{2-\frac{2}{3}}\norm{\xi}
   +c\tilde{\tilde c}_u\eps^2 \norm{\xi}
{\color{red}
   +cc_2\eps^{\frac{2}{3}}\norm{\xi}
}
\\
   &\le \hat c_u 
{\color{red}
   \eps^{\frac{2}{3}} \norm{\xi}
   .
}
\end{split}
\end{equation}
The equality uses the definition of $\pi_\eps$ and that
$\xi\in\ker\Tt_u^\eps$ implies the equality
\begin{equation}\label{eq:par-reg-1}
   \xi^*=\xi
\end{equation}
see~(\ref{eq:Tt_u^eps}).
It remains to prove inequality 2: There are four summands.
\\
Summand one:
By estimate~(\ref{eq:par-boot}) with $\xi$ replaced by $\xi^\prime$
and by~(\ref{eq:boot-2}) we get
\begin{equation*}
\small
\begin{split}
   \norm{\p_s \xi^\prime }
   &\le\Norm{\left(\p_s-4\abs{u}^2\p_\tau^2\right) \xi^\prime }
   +\sqrt{c_u}\norm{ \xi^{\prime\prime}}
   \le\tilde c_u\left(\norm{\xi}+\norm{\xi^\prime}
   +\norm{\xi^{\prime\prime}}\right)
   \le c_2\tilde c_u \norm{\xi}
\end{split}
\end{equation*}
where inequality 3 is by~(\ref{eq:par-ker-est}).
Thus, by formula~(\ref{eq:eta_xi}) for $\p_s\eta_\xi$, we get
\begin{equation}\label{eq:p_s-eta_xi}
   \norm{\p_s\eta_\xi}\le c_u \norm{\xi}
\end{equation}
for some constant $c_u$ depending on $u$.
\\
Summand two: By Lemma~\ref{le:4.1.5} for $\alpha=\frac{4}{3}$
we remove $T^{-1}\p_\tau$ at the cost of $\eps^{\frac{2}{3}}$ in
order to get to $\norm{\p_s\eta_\xi}$ which we estimated right above.
\\
Summand three: Use again Lemma~\ref{le:4.1.5} for $\alpha=\frac{4}{3}$
to remove $T^{-1}$ at no cost of $\eps$ to get to $\norm{\eta_\xi}$
which, using~(\ref{eq:par-ker-est}), is bounded by a constant times
$\norm{\xi}$.
\\
Summand four: Apply~(\ref{eq:par-ker-est}).

\smallskip\noindent
\textbf{Term~2.}
The key estimate~(\ref{eq:key}) with $\alpha=\frac{4}{3}$ yields
inequality 1 in the following
\begin{equation*}
\begin{split}
   \eps\norm{\eta^*}
   &\stackrel{{\color{gray}1}}{\le} 
   \eps^{\frac{1}{3}}
\underline{
   c\eps^{\frac{2}{3}}
   \bigl(\eps^{\frac{2}{3}}
   \norm{(0,\p_s\eta_\xi)}_{0,2,\eps}
   +\norm{\pi_\eps (0,\p_s\eta_\xi)}
{\color{red}
   +\norm{(\xi^*)^\prime}
}
   \bigr)
}
   \le \eps^{\frac{1}{3}} \hat c_u \eps^{\frac{2}{3}} \norm{\xi}
   .
\end{split}
\end{equation*}
Inequality 2 uses \underline{estimate~(\ref{eq:Term-1})}.
This proves Theorem~\ref{thm:inj-1}.
\end{proof}

\boldmath
\subsection{$\eps$-elliptic estimates for $D_u^\eps$}
\label{sec:ell-ests}
\unboldmath

Fix $\eps\in(0,1]$.
Throughout we let $\zeta=(\xi,\eta)\in C_0^\infty(\R\times\SS^1,\C^2)$
and set
\begin{equation}\label{eq:zeta-tilde}
   (Q,P) :=D_u^\eps (\xi,\eta)
\end{equation}
where $D_u^\eps$ is given by~(\ref{eq:D_u^eps}).
In Section~\ref{sec:surjectivity} we will use the case $(Q,P)=(0,0)$,
while the general case is used in Section~\ref{sec:injection-2-hat}.

\begin{theorem}\label{thm:F-G}
For any basic path $u$ there is a constant $c_u$
such 
that
\begin{equation*}
\small
\begin{split}
   &\norm{\xi^\prime}
   +\norm{\p_s \xi}
   +\norm{\p_s \xi^\prime}
   +\eps\norm{\p_s\p_s \xi}
   +\norm{\eta}
   +\norm{\eta^\prime}
   +\eps\norm{\p_s \eta}
   +\eps\norm{\p_s \eta^\prime}
   +\eps^2\norm{\p_s\p_s \eta}
\\
   &\le c_u
   \Bigl(
   \norm{\xi}
   +
{\color{magenta}
   \norm{Q}
   +\norm{Q^\prime}
   +\norm{\p_s Q}
   +\eps\norm{\p_s Q^\prime}
  +\eps^2\norm{\p_s\p_s Q}
}
\\
   &\quad
{\color{magenta}
   +\eps\norm{P}
   +\eps^2\norm{\p_s P}
   +\eps^2\norm{P^{\prime\prime}}
   +\eps^2\norm{\p_s P^{\prime\prime}}
   +\eps^3\norm{\p_s\p_s P^\prime}
   \Bigr)
}
\end{split}
\end{equation*}
whenever $\eps\in(0,1]$
and $(\xi,\eta)\in C_0^\infty(\R\times\SS^1,\C^2)$
with $D_u^\eps(\xi,\eta)=(Q,P)$.
\end{theorem}

\smallskip
Now we define the functions $f,g\colon\R\times\SS^1\to\R$ by
\begin{align*}
   2f:
   &={\color{red}\abs{\xi}_\C^2}
   +\abs{\p_s \xi}_\C^2+\eps^2\abs{\p_s \eta}_\C^2
\\
   2g:
   &=
   {\color{red}\abs{\xi^\prime}_\C^2+\eps^2\abs{\p_s\xi}_\C^2}
   +\abs{\p_s \xi^\prime}_\C^2
   +\eps^2\abs{\p_s\p_s \xi}_\C^2
   +\eps^2\abs{\p_s \eta^\prime}_\C^2
   +\eps^4\abs{\p_s\p_s \eta}_\C^2
\end{align*}
pointwise at $(s,\tau)\in\R\times\SS^1$.
For $s\in\R$ we abbreviate
\begin{align}
   2F(s):
   &=
   2\int_0^1 f(s,t)\, dt
   \nonumber
\\
   &=   \label{eq:FG}
   {\color{red}\abs{\xi_s}^2}+\abs{\p_s\xi_s}^2+\eps^2\abs{\p_s\eta_s}^2
   \nonumber
\\
   2G(s):
   &=
   2\int_0^1 g(s,t)\, dt
\\
   &=
   {\color{red}\abs{\xi_s^\prime}^2
   +\eps^2\abs{\p_s\xi_s}^2}
   +\abs{\p_s \xi_s^\prime}^2
   +\eps^2\abs{\p_s\p_s \xi_s}^2
   +\eps^2\abs{\p_s \eta_s^\prime}^2
   +\eps^4\abs{\p_s\p_s \eta_s}^2
   .
   \nonumber
\\
   \widetilde H(s):
   &=
   \Abs{Q^\prime}^2
   +\Abs{\p_s Q}^2
   +\eps^2\Abs{\p_s Q^\prime}^2
  +\eps^4\Abs{\p_s\p_s Q}^2
   \\
   &\quad
   +\eps^4\Abs{P}^2
   +\eps^4\Abs{\p_s P}^2
   +\eps^4\Abs{P^{\prime\prime}}^2
   +\eps^4\Abs{\p_s P^{\prime\prime}}^2
   +\eps^6\Abs{\p_s\p_s P^\prime}^2
   .
   \nonumber
\end{align}
An essential ingredient to prove Theorem~\ref{thm:F-G}
is the following proposition.

\begin{proposition}\label{prop:F-G}
For any $\delta>0$ there exists a constant
$C_u=C_u(\delta)>0$ such that for every $s\in\R$ it holds
$$
   \int_{s-1/2}^{s+1/2} G(\sigma)\, d\sigma
   \le
   \kappa\delta \int_{s-1}^{s+1}\widetilde H(\sigma)\, d\sigma
   +C_u\int_{s-1}^{s+1} F(\sigma)\, d\sigma
$$
where $\kappa>0$ is a constant independent of $u$ and $\delta$.
\end{proposition}

To prove the proposition we follow~\cite[Le.\,6.4]{salamon:2006a}
with modifications in order to accommodate non-localities.
We apply the \emph{non-local} operator
$$
   L_\eps:=\eps^2\p_s^2+\p_\tau^2-\varrho\p_s
   ,\qquad
   \varrho_s:=\tfrac{1}{4\abs{u_s}^2}
   ,
$$
to the function $f$ and, after a lengthy calculation,
we get the following identity
\begin{equation}\label{eq:SW-44}
   L_\eps f
   =2g+X^0+X+\eps^2 Y
   \colon\R\times\SS^1\to\R
\end{equation}
where $X^0,X,Y\colon\R\to\R$
are defined via the slice-wise $L^2$-inner product by
\begin{equation}\label{eq:X-X-Y}
   X^0_s:=\INNER{\xi_s}{L_\eps\xi_s}
   ,\qquad
   X_s:=\INNER{\p_s\xi_s}{L_\eps\p_s\xi_s}
   ,\qquad
   Y_s:=\INNER{\p_s\eta_s}{L_\eps\p_s\eta_s}
   .
\end{equation}

\begin{lemma}\label{le:f-g-est-1}
For any $\delta>0$ there exists a constant $\mu=\mu(u,\delta)>0$ such
that the functions $X^0, X, Y\colon \R\to\R$
satisfy the inequality
\begin{equation}\label{eq:SW-45}
\begin{split}
   \Abs{X^0}_\R+\Abs{X}_\R+\eps^2\Abs{Y}_\R
   \le \mu F+ G+\delta \widetilde H .
\end{split}
\end{equation}
pointwise at $s\in\R$ where $F,G, \widetilde H$ are defined by~(\ref{eq:FG}).
\end{lemma}

By~(\ref{eq:SW-44}) and~(\ref{eq:SW-45}) we obtain
\begin{equation*}
\begin{split}
   L_\eps f+\mu F
   &\ge 2g-\Abs{X^0}_\R-\Abs{X}_\R-\eps^2\Abs{Y}_\R+\mu F
   \ge 2g-G-\delta \widetilde H
   .
\end{split}
\end{equation*}
Now integrate this estimate in the variable
$\tau$ over the circle $\SS^1$ to obtain
\begin{equation}\label{eq:F-prime-prime}
   \eps^2 \tfrac{d^2}{ds^2} F
   -\varrho \tfrac{d}{ds} F
   +\mu F
   \ge G
   -\delta \widetilde H
\end{equation}
pointwise at $s\in\R$ and for $F$ and $G$ as defined by~(\ref{eq:FG}).
Lemma~\ref{le:B.6} for the functions\footnote{
  Due to Hypothesis~\ref{hyp:standing} the map
  $\R\ni s\mapsto\alpha_s:=1/4\abs{u_s}^2\in [a,b]\subset(0,\infty)$
  is continuous. It takes values in a compact interval
  as $u_s$ is never the zero loop and has boundary loops $u_\mp$.
  }
$\alpha:=1/4\abs{u_s}^2$
and $H:=\mu F+\delta \widetilde H$ and a covering argument
prove Proposition~\ref{prop:F-G},
once Lemma~\ref{le:f-g-est-1} is proved,
whose proof we prepare now.
\\
Recall that $\inner{\cdot}{\cdot}$ and $\abs{\cdot}$ are the
slice-wise inner product and norm, respectively.
For $\zeta=(\xi,\eta)\in C_0^\infty(\R\times\SS^1,\C^2)$
we define $(Q,P) :=D_u^\eps (\xi,\eta)$.
By~(\ref{eq:D_u^eps}) these are two equations. \textbf{Equation one} is
\begin{align}
   \p_s\xi
   &=   \label{eq:I-2}
    \eta^\prime
   +\varrho H_u\eta
   +N_u\xi
   +Q
   ,\qquad
   \varrho:=\tfrac{1}{4\abs{u}^2}
   ,
   \\
  H_{u_s}\eta_s :
   &=    
   -8\inner{u_s^\prime}{\eta_s}\, u_s
   ,
   \nonumber
   \\
   N_{u_s}\xi_s:
   &=    
   -M_{u_s}\xi_s
   +\tfrac{2}{\abs{u_s}^4}\,\xi_s
   -4\abs{u_s^\prime}^2 \xi_s
   -\tfrac{8 \inner{u_s}{\xi_s}}{\abs{u_s}^6} u_s
   +\tfrac{16\abs{u_s^\prime}^2 \inner{u_s}{\xi_s}}{\abs{u_s}^2} u_s
   .
   \nonumber
\end{align}
\textbf{Equation two} is
\begin{align}
   \eps^2\p_s\eta
   &=   \label{eq:II-2}
   \varrho\eta
   -\xi^\prime
   +\varrho K_u\xi
   +\eps^2 P
   ,\qquad
   K_{u_s}\xi_s:
   =-8\inner{u_s}{\xi_s} u_s^\prime
   .
\end{align}
Resolving equation two for $\xi^\prime$ and then taking the
$s$-derivative we obtain
\begin{align}
   \xi^\prime
   &=   
   \varrho\eta
   +\varrho K_u\xi
   -\eps^2\p_s\eta
   +\eps^2 P^\prime
   \nonumber
\\
   \p_s\xi^\prime
   &=   \label{eq:eps^2-p_s-eta}
   (\p_s \varrho)\eta+\varrho\p_s\eta
   +(\p_s (\varrho K_u))\xi+\varrho K_u\p_s\xi
   -\underline{\eps^2\p_s\p_s\eta}
   +\eps^2\p_sP^\prime
   .
\end{align}
Resolve equation two for $\eta$ and
equation one for $\eta^\prime$, then insert $\eta$, to get
\begin{equation}\label{eq:eps2-eta}
\begin{split}
   \eta
   &=\tfrac{1}{\varrho}\eps^2\p_s\eta
   +\tfrac{1}{\varrho}\xi^\prime
   -K_u\xi
   -\tfrac{1}{\varrho}\eps^2 P
\\
   \eta^\prime
   &=\p_s\xi
\underline{
   \,-\,\varrho H_u\eta
}
   -N_u\xi
   -Q^\prime
\\
   &=\p_s\xi
\underline{
   \,-\,\eps^2 H_u \p_s\eta
   -H_u \xi^\prime
   +\varrho H_u K_u \xi
   +\eps^2 H_u P
}
   -N_u\xi
   -Q^\prime
   .
\end{split}
\end{equation}
Applying $\p_\tau$ to the identity for $\xi^\prime$ and then inserting the
identity for $\eta^\prime$ we get
\begin{equation}\label{eq:eps2-eta-2}
\begin{split}
   \xi^{\prime\prime}
   &=\varrho\eta^\prime
   +\varrho K_u^\prime\xi
   +\varrho K_u\xi^\prime
   -\eps^2\p_s\eta^\prime
   +\eps^2 P^{\prime\prime}
\\
   &=\varrho\Bigl(
   \p_s\xi
   -\eps^2 H_u \p_s\eta
   -H_u \xi^\prime
   +\varrho H_u K_u \xi
   +\eps^2 H_u P
   -N_u\xi
   -Q^\prime
   \Bigr)
   \\
   &\quad
   +\varrho K_u^\prime\xi
   +\varrho K_u\xi^\prime
   -\eps^2\p_s\eta^\prime
   +\eps^2 P^{\prime\prime}
   .
\end{split}
\end{equation}
Apply $-\varrho\p_s$ to~(\ref{eq:I-2})
and then $\p_s$ again to get the first two identities
\begin{equation}\label{eq:777gg}
\small
\begin{split}
   -\varrho\p_s\p_s\xi
   &=
{\color{cyan}
   -\varrho\Bigl(
   \p_s\eta^\prime
}
   +(\p_s(\varrho H_u))\eta+\varrho H_u{\color{brown}\p_s\eta}
   +(\p_sN_u)\xi+N_u\p_s\xi
   +\p_sQ
   \Bigr)
\\
   \eps^2
   \p_s\p_s\p_s\xi
   &=
   \underline{\eps^2}
   \Bigl(
   \p_s\p_s\eta^\prime
   +(\p_s\p_s(\varrho H_u))\eta+2(\p_s(\varrho H_u))\p_s\eta
   +\varrho H_u\underline{\p_s\p_s\eta}
   \\
   &\quad
   +(\p_s\p_sN_u)\xi+2(\p_sN_u)\p_s\xi+N_u\p_s\p_s\xi
   +\p_s\p_sQ
   \Bigr)
\\
   &\stackrel{{\color{gray}3}}{=}
{\color{red}
   \eps^2
   \Bigl(
   \p_s\p_s\eta^\prime
}
   +(\p_s\p_s(\varrho H_u))\eta+2(\p_s(\varrho H_u))\p_s\eta
   \\
   &\quad
   +(\p_s\p_sN_u)\xi+2(\p_sN_u)\p_s\xi+N_u\p_s\p_s\xi
   +\p_s\p_sQ
   \Bigr)
   \\
   &\quad+\varrho H_u
\underline{
   \bigl(
   (\p_s \varrho)\eta+\varrho{\color{brown}\p_s\eta}
   +(\p_s(\varrho K_u))\xi+\varrho K_u\p_s\xi
   -\p_s\xi^\prime
   +\eps^2 \p_sP
   \bigr)
}
\\
{\color{gray}
   \p_\tau\p_s\xi
}
   &
{\color{gray}
   =\eta^{\prime\prime}
   +\varrho H_u^\prime \eta+\varrho H_u\eta^\prime
   +N_u^\prime\xi+N_u\xi^\prime
   +Q^\prime
}
\\
{\color{gray}
   \p_s\xi^\prime
}
   &
{\color{gray}
   =(\p_s \varrho)\eta+\varrho\p_s\eta
   +(\p_s (\varrho K_u))\xi+\varrho K_u\p_s\xi
   -\eps^2\p_s\p_s\eta
   +\eps^2\p_sP^\prime
}
\\
   \p_s\xi^{\prime\prime}
   &\stackrel{{\color{gray}6}}{=}(\p_s \varrho)\eta^\prime
   +
{\color{cyan}
   \varrho\p_s\eta^\prime
}
   +(\p_s (\varrho K_u^\prime))\xi+(\p_s (\varrho K_u))\xi^\prime
   \\
   &\quad
   +\varrho K_u^\prime\p_s\xi+\varrho K_u\p_s\xi^\prime
{\color{red}
   -\eps^2\p_s\p_s\eta^\prime
}
   +\eps^2\p_sP^{\prime\prime}
\\
{\color{gray}
   \p_\tau\p_\tau\p_s\xi
}
   &
{\color{gray}
   =\eta^{\prime\prime\prime}
   +\varrho H_u^{\prime\prime}\eta
   +2\varrho H_u^\prime\eta^\prime
   +\varrho H_u\eta^{\prime\prime}
   +N_u^{\prime\prime}\xi+2N_u^\prime\xi^\prime+N_u\xi^{\prime\prime}
   +Q^{\prime\prime}
   .
}
\end{split}
\end{equation}

Identity~3 uses~(\ref{eq:eps^2-p_s-eta}) for $\underline{\eps^2}
\underline{\p_s\p_s\eta}$.
Identity~4 applies $\p_\tau$ to equation one~(\ref{eq:I-2}).
Identity~5 applies $\p_s$ to the equation before~(\ref{eq:eps^2-p_s-eta}).
Identity~6 applies $\p_\tau$ to the previous one.
To get the final identity~7 apply $\p_\tau$ to identity four.
When taking the sum of the three black equations,
each of the three pairs ({\color{cyan}blue},
{\color{brown}brown}, {\color{red}red}) adds up to zero.
So when calculating $L_\eps\p_s\xi$ in Step 2 below these three pairs
disappear.

\begin{proof}[Proof of Lemma~\ref{le:f-g-est-1}]
There are three parts corresponding to $X^0$, $X$, and $Y$.
Main tools are the inequalities of Cauchy-Schwarz and Young
and~(\ref{eq:I-2}-\ref{eq:777gg}).

\smallskip
\noindent
\textbf{Step 1 -- $X^0$.}
We substitute $\underline{\xi^{\prime\prime}-\varrho\p_s\xi}$
by~(\ref{eq:eps2-eta-2}) and calculate
\begin{equation*} 
\begin{split}
   \abs{X^0}_\R
   &=\Abs{\INNER{L_\eps\xi}{\xi}_\C}_\R
\\
   &=\Abs{\INNER{\eps^2\p_s\p_s\xi
   +\underline{\xi^{\prime\prime}
   -\varrho\p_s\xi}}{\xi}_\C}_\R
\\
   &\le c_u
   \Bigl(
   \eps^2 \Abs{\p_s\p_s\xi}_\C\Abs{\xi}_\C
   +
\underline{
   \eps^2\Abs{\p_s\eta}\Abs{\xi}
   +\Abs{\xi^\prime}\Abs{\xi}
   +\Abs{\xi}^2
   +\eps^2 \Abs{P}\Abs{\xi}
   +\Abs{Q^\prime}_\C\Abs{\xi}_\C
}
\\
   &\quad
\underline{
   +\eps^2 \Abs{\p_s\eta^\prime}_\C\Abs{\xi}_\C
   +\eps^2\Abs{P^{\prime\prime}}_\C\Abs{\xi}_\C
}
   \Bigr)
\\
   &\le c_u\Bigl(
   \eps (f+\eps g)
   +\eps F
   +(\delta^{-1} F+\delta G)
   +2F
\\
   &\quad
   +(f+\eps^4 \Abs{P}_\C^2+\eps^4 \Abs{P^{\prime\prime}}_\C^2)
   +(\delta^{-1} f+\delta \Abs{Q^\prime}_\C^2)
   +\eps(f+\eps g)
   \Bigr)
\end{split}
\end{equation*}
for a constant $c_u$.
For $\eps,\delta>0$ small we have
$$
   \abs{X^0}_\R\le \tilde\mu F+\tfrac{1}{6} G
   +\delta \Abs{Q^\prime}^2
   +\eps^4 \Abs{P}^2
   +\eps^4 \Abs{P^{\prime\prime}}^2
$$
for some constant $\tilde\mu=\tilde\mu(\delta^{-1},c_u)$
and this fits~(\ref{eq:SW-45}).

\smallskip
\noindent
\textbf{Step 2 -- $X$.}
To estimate $\abs{X}_\R$ we calculate
\begin{equation*}
\small
\begin{split}
   L_\eps\p_s\xi
   &=\eps^2\p_s\p_s\p_s\xi
   +\p_s\xi^{\prime\prime}
   -\varrho\p_s\p_s\xi
\\
   &=
   \eps^2\bigl(
   (\p_s\p_s(\varrho H_u))\eta+2(\p_s(\varrho H_u))\p_s\eta
   +(\p_s\p_sN_u)\xi+2(\p_sN_u)\p_s\xi+N_u\p_s\p_s\xi
   +\p_s\p_s Q
   \bigr)
\\
   &\quad
   +\varrho
   H_u
\underline{
   \bigl(
   (\p_s \varrho)\eta
   +(\p_s(\varrho K_u))\xi
   +\varrho K_u\p_s\xi
   -\p_s\xi^\prime
   +\eps^2\p_s P
   \bigr)
}
\\
   &\quad
   +(\p_s \varrho)\eta^\prime
   +(\p_s (\varrho K_u^\prime))\xi+(\p_s(\varrho K_u))\xi^\prime
   +\varrho K_u^\prime\p_s\xi+\varrho K_u\p_s\xi^\prime
   +\p_s P^{\prime\prime}
\\
   &\quad
   -\varrho\bigl(
   (\p_s(\varrho H_u))\eta
   +(\p_sN_u)\xi+N_u\p_s\xi
   +\p_s Q
   \bigr)
   .
\end{split}
\end{equation*}
To estimate $\abs{X}_\R=\abs{\inner {\p_s\xi}{L_\eps\p_s\xi}}_\R$
take the slice-wise $L^2$-inner product
with $\p_s\xi$, pointwise at $s\in\R$,
and estimate the resulting sum of 17+4 summands term by term.
There is $c_u>0$ such that the following holds. Let $\delta>0$.
\\
\textit{Term 1.}
For $\eta$ use the equation~(\ref{eq:eps2-eta}) to get the slice-wise
estimate
$$
   \Abs{\INNER{\p_s\xi_s}{(\p_s\p_s(\varrho_s H_{u_s}))\eps^2
   \left(\tfrac{1}{\varrho_s}\eps^2\p_s\eta_s
   +\tfrac{1}{\varrho_s}\xi_s^\prime-K_{u_s}\xi_s\right)}}_\R
   \le c_u \eps^2 F+\eps^2 G
   .
$$
\textit{Term 2.}
$
   \Abs{\inner{\p_s\xi_s}{2(\p_s(\varrho_s H_{u_s}))\eps^2\p_s\eta_s}}_\R
   \le c_u \eps F
$.
\\
\textit{Term 3+4.}
$
   \Abs{\INNER{\p_s\xi_s}{(\p_s\p_sN_{u_s})\eps^2\xi_s
   +2(\p_sN_{u_s})\eps^2\p_s \xi_s}}_\R
   \le c_u \eps^2 F
$.
\\
\textit{Term 5.}
$
   \Abs{\inner{\p_s\xi_s}{N_{u_s}\eps^2\p_s\p_s\xi_s}}_\R
   \le c_u \eps F +\eps G
$. 
\\
\textit{Term $\tilde{\text{5}}$.}
$
   \Abs{\inner{\p_s\xi_s}{\eps^2\p_s\p_s Q_s}}_\R
   \le \tfrac14 f +\eps^4 \Abs{\p_s\p_s Q}_\C^2
$.
\\
From now on there is no $\eps^2$ any more:
\\
{\color{red}
\textit{Term 6.} 
}
We replace $\eta$ by~(\ref{eq:eps2-eta})
and proceed as in terms 2, 12, and 11 to get
\begin{equation*}
\begin{split}
   &\Abs{\inner{\p_s\xi_s}{\varrho_s H_{u_s}(\p_s \varrho_s )\eta_s}}_\R
\\
   &=\Abs{\inner{\p_s\xi_s}{H_{u_s}(\p_s \varrho_s )
   \varrho_s \left(
   \tfrac{1}{\varrho_s}\eps^2\p_s\eta_s
   +\tfrac{1}{\varrho_s}\xi_s^\prime
   -K_{u_s}\xi_s)
   \right)
   }}_\R
\\
   &\le c_u (\eps+\delta^{-1}+1) F+\delta G
   .
\end{split}
\end{equation*}
\textit{Term 7+8.}
$
   \Abs{\INNER{\p_s\xi_s}{\varrho_s H_{u_s}
   \left((\p_s(\varrho_s K_{u_s}))\xi_s
   +\varrho_s K_{u_s}\p_s\xi_s
   \right)}}_\R
   \le c_u F
$.
\\
{\color{red}
\textit{Term 9.}}
$
   \Abs{\inner{\p_s\xi_s}{\varrho_s H_{u_s}\p_s\xi_s^\prime}}_\R
   \le c_u \delta^{-1} F +\delta G
$.
\\
\textit{Term $\tilde{\text{9}}$.}
$
   \Abs{\inner{\p_s\xi_s}{\varrho_s H_{u_s}\eps^2\p_s P_s}}_\R
   \le c_u F +\eps^4 \Abs{\p_s P}_\C^2
$.
\\
{\color{red}
\textit{Term 10.}
}
Replace $\eta^\prime$ by~(\ref{eq:eps2-eta}) 
and proceed as in terms 13, 2, 12, 11 to get
\begin{equation*}
\small
\begin{split}
   &\Abs{\inner{\p_s\xi_s}{(\p_s \varrho_s )\eta_s^\prime}}_\R
\\
   &=\Abs{\inner{\p_s\xi_s}
   {(\p_s \varrho_s )
   \left(
   \p_s\xi_s
   -H_{u_s}
   \bigl( \eps^2\p_s\eta_s
   +\xi_s^\prime
   -\varrho_s K_{u_s} \xi_s
   -\eps^2P
   \bigr)
   -N_{u_s}\xi_s
   -Q_s^\prime
   \right)
   }}_\R
\\
   &\le c_u(1+\eps+\delta^{-1}) F +\delta G
   +(c_u f+\eps^4 \Abs{P}^2)
   +(c_u f+\delta\Abs{Q^\prime}^2)
   .
\end{split}
\end{equation*}
\textit{Term 11+13.}
$
   \Abs{\inner{\p_s\xi_s}{(\p_s(\varrho_s K_{u_s}^\prime))\xi_s
   +\varrho_s K_{u_s}^\prime\p_s\xi_s}}_\R
   \le c_u F
$.
\\
{\color{red}
\textit{Term 12+14.}}
$
   \Abs{\inner{\p_s\xi_s}{(\p_s(\varrho_s K_{u_s}))\xi_s^\prime
   +\varrho_s K_{u_s}\p_s\xi_s^\prime}}_\R
   \le c_u \delta^{-1} F +\delta G
$.
\\
\textit{Term $\tilde{\text{14}}$.}
$
   \Abs{\inner{\p_s\xi_s}{\eps^2 \p_s P_s^{\prime\prime}}}_\R
   \le \tfrac14 f +\eps^4 \Abs{\p_s P^{\prime\prime}}_\C^2
$.
\\
{\color{red}
\textit{Term 15.}}
Replace $\eta$ by~(\ref{eq:eps2-eta}) to get the slice-wise
estimate
\begin{equation*}
\begin{split}
   &\Abs{\INNER{\p_s\xi_s}{ (\p_s(\varrho_s H_{u_s}))
   \left(
   \eps^2\p_s\eta_s
   +\xi_s^\prime
   -\varrho_s K_{u_s}\xi_s
   -\eps^2 P_s
   \right)}}_\R
\\
   &\le c_u(\eps+\delta^{-1}+1) F +\delta G
   +\eps^4\Abs{P}^2
   .
\end{split}
\end{equation*}
\textit{Term 16+17.}
$
   \Abs{\inner{\p_s\xi_s}{\varrho_s (\p_s N_{u_s})\xi_s
   +\varrho_s N_{u_s}\p_s\xi_s}}_\R
   \le c_u F
$.
\\
\textit{Term $\tilde{\text{17}}$.}
$
   \Abs{\inner{\p_s\xi_s}{\p_s Q_s}}_\R
   \le \tfrac14 \delta^{-1} f +\delta \Abs{\p_s Q}_\C^2
$.
\\
For $\eps,\delta>0$ small it holds
\begin{equation*}
\small
\begin{split}
   \abs{X}_\R\le \tilde\mu F+\tfrac{1}{6} G
   +
   \delta
   \left(
   \Abs{Q^\prime}^2
   +\Abs{\p_s Q}^2
   \right)
   +\eps^4
   \left(
   \Abs{\p_s\p_s Q}^2
   +\Abs{P}^2
   +\Abs{\p_s P}^2
   +\Abs{\p_s P^{\prime\prime}}^2
   \right)
\end{split}
\end{equation*}
for some constant $\tilde\mu=\tilde\mu(\delta^{-1},c_u)$ 
and this fits~(\ref{eq:SW-45}).

\smallskip
\noindent
\textbf{Step 3 -- $\eps^2 Y$.}
We prepare the estimate for $\eps^2\abs{Y}_\R$.
The first identity below is~(\ref{eq:eps^2-p_s-eta}).
Applying $\p_s$ to the first identity gives the second one.
Identity three is taken from~(\ref{eq:777gg})
and application of $\p_s$ gives identity four
\begin{equation*}
\begin{split}
{\color{gray}
   \eps^2\p_s\p_s\eta
}
   &
{\color{gray}\;
   =
   -\p_s\xi^\prime
   +(\p_s \varrho)\eta
   +\varrho\p_s\eta
   +(\p_s(\varrho K_u))\xi
   +\varrho K_u\p_s\xi
   +\eps^2\p_sP^\prime
}
\\
   \eps^2
   \p_s\p_s\p_s\eta
   &=
{\color{red}
   -\p_s\p_s\xi^\prime
}
   +(\p_s\p_s \varrho)\eta
   +2(\p_s \varrho)\p_s\eta
   +
{\color{cyan}
   \varrho\p_s\p_s\eta
}
   \\
   &\quad
   +(\p_s\p_s(\varrho K_u))\xi
   +2(\p_s(\varrho  K_u))\p_s\xi
   +\varrho K_u\p_s\p_s\xi
   +\eps^2\p_s\p_s P^\prime
\\
{\color{gray}
\eta^{\prime\prime}
}
   &
{\color{gray}\;
   =\p_\tau\p_s\xi
   -\varrho H_u^\prime \eta
   -\varrho H_u\eta^\prime
   -N_u^\prime\xi
   -N_u\xi^\prime
   -Q^\prime
}
\\
   \p_s\eta^{\prime\prime}
   &=
{\color{red}
   \p_\tau\p_s\p_s\xi
}
   -(\p_s(\varrho H_u^\prime)) \eta
   -\varrho H_u^\prime \p_s\eta
   -(\p_s(\varrho H_u))\eta^\prime
   -\varrho H_u\p_s\eta^\prime
   \\
   &\quad
   -(\p_s N_u^\prime)\xi
   -N_u^\prime\p_s\xi
   -(\p_s N_u)\xi^\prime
   -N_u\p_s\xi^\prime
   -\p_s Q^\prime
   .
\end{split}
\end{equation*}
Taking the sum of identities two and four the two red terms cancel.
Hence
\begin{equation}\label{eq:bjk6757-2}
\begin{split}
   L_\eps\p_s\eta
   &=\eps^2\p_s\p_s\p_s\eta
   +\p_s\eta^{\prime\prime}
   -
{\color{cyan}
   \varrho\p_s\p_s\eta
}
\\
   &=
   (\p_s\p_s \varrho)\eta
   +2(\p_s \varrho)\p_s\eta
   \\
   &\quad
   +(\p_s\p_s(\varrho K_u))\xi
   +2(\p_s(\varrho K_u))\p_s\xi
   +\varrho K_u\p_s\p_s\xi
   +\eps^2 \p_s\p_s P^\prime
   \\
   &\quad
  -(\p_s(\varrho H_u^\prime)) \eta
   -\varrho H_u^\prime \p_s\eta
   -(\p_s(\varrho H_u))\eta^\prime
   -\varrho H_u\p_s\eta^\prime
   \\
   &\quad
   -(\p_s N_u^\prime)\xi
   -N_u^\prime\p_s\xi
   -(\p_s N_u)\xi^\prime
   -N_u\p_s\xi^\prime
   -\p_s Q^\prime
   .
\end{split}
\end{equation}
To estimate
$\eps^2\abs{Y}_\R=\eps^2\abs{\inner{\p_s\eta}{L_\eps\p_s\eta}}_\R$
take the slice-wise $L^2$-inner product
with $\eps^2 \p_s\eta$, pointwise at $s\in\R$,
and estimate the resulting sum of 13+2 summands term by term.
There is $c_u>0$ such that the following holds. Let $\delta>0$.
\\
\textit{Term 1.}
We replace $\eta$ by~(\ref{eq:eps2-eta}) and estimate
\begin{equation*}
\small
\begin{split}
   \eps^2\Abs{\INNER{\p_s\eta_s}{(\p_s\p_s \varrho_s )\eta_s}}_\R
   &=\eps^2\Abs{\INNER{\p_s\eta_s}{\tfrac{\p_s\p_s \varrho_s}{\varrho_s}
   \left(
   \eps^2\p_s\eta_s
   +\xi_s^\prime
   -\varrho_sK_{u_s}\xi_s
   -\eps^2 P
   \right)
   }}_\R
\\
   &\le \eps^2 c_u (1+1+\eps) F+\eps G+\eps^6\Abs{P}^2
   .
\end{split}
\end{equation*}
\textit{Term 2+7.}
$\eps^2\Abs{\INNER{\p_s\eta_s}
{2(\p_s\varrho_s)\p_s\eta_s-\varrho_s H_{u_s}^\prime\p_s\eta_s}}_\R
\le c_u  F$.
\\
\textit{Term 3+10.} $\eps^2\Abs{\INNER{\p_s\eta_s}
{(\p_s\p_s(\varrho_s K_{u_s}))\xi_s-(\p_s N_{u_s}^\prime)\xi_s}}_\R
\le c_u \eps F$.
\\
\textit{Term 4+11.} $\eps^2\Abs{\INNER{\p_s\eta_s}
{2(\p_s(\varrho_s K_{u_s}))\p_s\xi_s-N_{u_s}^\prime\p_s\xi_s}}_\R
\le c_u \eps F$.
\\
\textit{Term 5.} $\eps^2\Abs{\INNER{\p_s\eta_s}
{\varrho_s K_{u_s} \p_s\p_s\xi_s}}_\R
\le c_u \delta^{-1} F+\delta G$.
\\
\textit{Term $\tilde{\text{5}}$.}
$\eps^2\Abs{\INNER{\p_s\eta_s}{\eps^2\p_s\p_s P_s^\prime}}_\R
\le c_u f+\eps^6 \Abs{\p_s\p_s P^\prime}_\C^2$.
\\
\textit{Term 6.} Same estimate as for term 1.
\\
\textit{Term 8.} Replace $\eta^\prime$ according
to~(\ref{eq:eps2-eta}) to get
\begin{equation*}
\small
\begin{split}
   &\eps^2\Abs{\INNER{\p_s\eta_s}{(\p_s(\varrho_s H_{u_s}))\eta_s^\prime}}_\R
\\
   &\le\eps^2\Abs{\p_s\eta_s} \tilde c_u
   \Abs{
   \p_s\xi_s
   -H_{u_s}\eps^2\p_s\eta_s
   -H_{u_s}\xi^\prime_s
   +\varrho_s H_{u_s} K_{u_s} \xi_s
   +\eps^2 H_{u_s} P_s
   -N_{u_s}\xi_s
   -Q_s^\prime
    }
\\
   &\le c_u F
   +\eps G
   +\eps^4\Abs{P}^2+\eps^2\Abs{Q^\prime}^2
   .
\end{split}
\end{equation*}
\textit{Term 9.} $\eps^2\Abs{\INNER{\p_s\eta_s}{\varrho_s H_{u_s} \p_s\eta_s^\prime}}_\R
\le c_u \delta^{-1} F+\delta G$.
\\ 
\textit{Term 12+13.} $\eps^2\Abs{\INNER{\p_s\eta_s}{(\p_s N_{u_s})\xi_s^\prime-N_{u_s}\p_s\xi_s^\prime}}_\R
\le c_u  F+\eps^2 G$.
\\
\textit{Term $\tilde{\text{13}}$.}
$\eps^2\Abs{\INNER{\p_s\eta_s}{\p_s Q_s^\prime}}_\R
\le \tfrac12 f+\eps^2 \Abs{\p_s Q^\prime}_\C^2$.
\\
For $\eps,\delta>0$ small it holds
$$
   \eps^2\abs{Y}_\R\le \tilde\mu F+\tfrac{1}{6} G
   +\eps^2\Abs{Q^\prime}^2
   +\eps^2\Abs{\p_s Q^\prime}^2
   +\eps^4\Abs{P}^2
   +\eps^6\Abs{\p_s\p_s P^\prime}^2
$$
for some constant $\tilde\mu=\tilde\mu(\delta^{-1},c_u)$.
This fits~(\ref{eq:SW-45}).
This proves Lemma~\ref{le:f-g-est-1}.
\end{proof}

\boldmath
\subsubsection{Proof of Theorem~\ref{thm:F-G}}
\unboldmath

Let $u$ be a basic path
and $(\xi,\eta)\in C_0^\infty(\R\times\SS^1,\C^2)$.
Set ${\color{magenta}(Q,P)} :=D_u^\eps (\xi,\eta)$.
The proof takes three steps.

\smallskip\noindent
\textbf{Step~1.}
For every $\delta>0$ there is a constant $c_1=c_1(u,\delta)$ such that
\begin{equation*}
\small
\begin{split}
   &\norm{\xi^\prime}
   +\norm{\p_s \xi^\prime}
   +\eps\norm{\p_s\p_s \xi}
   +\eps\norm{\p_s \eta^\prime}
   +\eps^2\norm{\p_s\p_s \eta}
\\
   &\le c_1\left(
   \norm{\xi}
   +
\underline{
   \norm{\p_s\xi}
   +\eps\norm{\p_s\eta}
}
   \right)
   +
{\color{magenta}
   4\kappa\delta
   \Bigl(
   \norm{Q^\prime}
   +\norm{\p_s Q}
   +\eps\norm{\p_s Q^\prime}
  +\eps^2\norm{\p_s\p_s Q}
   }
   \\
   &\quad
{\color{magenta}
   +\eps^2\norm{P}
   +\eps^2\norm{\p_s P}
   +\eps^2\norm{P^{\prime\prime}}
   +\eps^2\norm{\p_s P^{\prime\prime}}
   +\eps^3\norm{\p_s\p_s P^\prime}
   \Bigr)}
\end{split}
\end{equation*}
where $\kappa>0$ is a constant independent of $u$ and $\delta$.

\begin{proof}
Proposition~\ref{prop:F-G}.
\end{proof}

\noindent
\textbf{Step~2.}
There is a constant $c_2=c_2(u)$ with
$
   \norm{\eta}
   \le c_2 \norm{\xi}+
   {\color{magenta}\norm{Q}+ c_2\eps^2\norm{P}}
$.

\begin{proof}
By~(\ref{eq:II-2}) and symmetry
$
   \inner{\varrho\eta-\xi^\prime+\varrho K_u\xi+\eps^2P}{\eta}
   =\eps^2\inner{\p_s\eta}{\eta}
   =0
$.
We rewrite this identity, integrate by parts, and use~(\ref{eq:I-2}) to get
\begin{equation*}
\begin{split}
   0
   &=\inner{\varrho\eta}{\eta}
   -\inner{\xi^\prime}{\eta}
   +\inner{\varrho K_u\xi}{\eta}
   +\eps^2\inner{P}{\eta}
\\
   &=\inner{\varrho\eta}{\eta}
   +\inner{\xi}{\eta^\prime}
   +\inner{\varrho K_u\xi}{\eta}
   +\eps^2\inner{P}{\eta}
\\
   &=\inner{\varrho\eta}{\eta}
   +\inner{\xi}{\p_s\xi-\underline{\varrho H_u\eta}-N_u\xi-Q}
   +\inner{\underline{\varrho K_u\xi}}{\eta}
   +\eps^2\inner{P}{\eta}
\\
   &=\inner{\varrho\eta}{\eta}
   -\inner{\xi}{N_u\xi}
   -\inner{\xi}{Q}
   +\eps^2\inner{P}{\eta}
   .
\end{split}
\end{equation*}
Here the final identity holds by vanishing of the product
$\inner{\xi}{\p_s\xi}=0$ and of the \underline{sum},
see~(\ref{eq:I-2}) and~(\ref{eq:II-2}), given by
\begin{equation*}
\begin{split}
   \inner{\varrho K_u\xi}{\eta}
   -\inner{\xi}{\varrho H_u\eta}
   =\int_{-\infty}^\infty
\underbrace{
   -8\varrho_s\inner{\inner{u_s}{\xi_s} u_s^\prime}{\eta_s}
   +8\varrho_s\inner{\xi_s}{\inner{u_s^\prime}{\eta_s} u_s}
}_{=0}
   ds
   .
\end{split}
\end{equation*}
Then, setting $\gamma:=\min_{s\in\R}\Abs{\varrho_s}_\infty
=\min_{s\in\R} (4\Abs{u_s}_\infty)^{-1}>0$, we 
estimate
\begin{equation*}
\begin{split}
   \gamma\norm{\eta}^2
   \le\inner{\varrho\eta}{\eta}
   &=\inner{\xi}{N_u\xi}
   +\inner{\xi}{Q}
   -\eps^2\inner{P}{\eta}
\\
   &\le \tilde c_u\norm{\xi}^2
   +\tfrac12\norm{\xi}^2+\tfrac12\norm{Q}^2
   +\tfrac{\gamma}{2}\norm{\eta}^2
   +\tfrac{1}{2\gamma}\eps^4\norm{P}^2
\end{split}
\end{equation*}
for some constant $\tilde c_u>0$.
\end{proof}

\noindent
\textbf{Step~3.}
There is a constant $c_3=c_3(u)$ such that
\begin{equation}\label{eq:bhguy66876y8}
\begin{split}
   \tfrac{1}{\eps}\bigl\|\tfrac{di|_u\xi-\eta}{4\abs{u}^2}\bigr\|
   +\Norm{\eta^\prime}
   +
\underline{
   \Norm{\p_s\xi}
   +\eps\Norm{\p_s\eta}
}
   \le c_3
   \left(
   \Norm{\xi}
   +{\color{magenta}\norm{Q}+\eps\norm{P}}
   \right)
   .
\end{split}
\end{equation}

\begin{proof}
By the fundamental estimate,
Proposition~\ref{prop:4.1.6-fundamental-est} with constant $\kappa_u$,
we have
\begin{equation*}
\begin{split}
   \tfrac{1}{\eps}\bigl\|\tfrac{di|_u\xi-\eta}{4\abs{u}^2}\bigr\|
   +\Norm{\eta^\prime}
   +
   \Norm{\p_s\xi}
   +\eps\Norm{\p_s\eta}
   \le
   \kappa_u
   \bigl(
   \Norm{Q}
   +{\color{red}\eps}\Norm{P}
   +\Norm{\xi}
   +\Norm{\eta}
   \bigr)
   .
\end{split}
\end{equation*}
Now apply Step~2.
\end{proof}

\smallskip\noindent
Using \underline{Step~3} in the estimate of \underline{Step~1}
concludes the proof of Theorem~\ref{thm:F-G}.

\boldmath
\subsubsection{$\eps$-elliptic estimates along $\ker D_u^\eps$}
\unboldmath

\begin{corollary}\label{cor:F-G}
For any basic path $u$ there is a constant $c_u$ such that
\begin{equation*}
\begin{split}
   &\norm{\xi^\prime}
   +\norm{\p_s \xi}
   +\norm{\p_s \xi^\prime}
   +\eps\norm{\p_s\p_s \xi}
\\
   &
   +\norm{\eta}
   +\norm{\eta^\prime}
   +\eps\norm{\p_s \eta}
   +\eps\norm{\p_s \eta^\prime}
   +\eps^2\norm{\p_s\p_s \eta}
   \le c_u  \norm{\xi}
\end{split}
\end{equation*}
whenever $\eps\in(0,1]$
and $(\xi,\eta)\in \ker D_u^\eps$.
\end{corollary}

\begin{proof}
Theorem~\ref{thm:F-G} since $(Q,P)=(0,0)$.
\end{proof}

\boldmath
\subsection{Surjectivity of $\Tt_u^\eps$}\label{sec:surjectivity}
\unboldmath

To prove that $\Tt_u^\eps\colon \ker D_u^0\to\ker D_u^\eps$
is surjective it suffices to construct an injection
$\ker D_u^\eps\to\ker D_u^0$, as explained in the introduction
to Section~\ref{sec:kernel-iso-Tt}.

\begin{definition}\label{def:tfrak^eps}
Definition~\ref{def:Q_u^eps} shows
a right inverse $Q_u^0$ of $D_u^0\colon\hh^1\to\hh^0$.
Set
\begin{equation}\label{eq:tfrak^eps}
\begin{tikzcd} [row sep=tiny, column sep=large]
\tfrak_u^\eps\colon \HH^1\supset \ker D_u^\eps
\arrow[r]
  &\hh^1
  \arrow[r, "\1-Q_u^0 D_u^0"]
    &\ker D_u^0\subset \hh^1
\\
{\color{white}.}\qquad\qquad
(\xi,\eta)
\arrow[r, mapsto]
  &\xi
  \arrow[r, mapsto]
  &\xi-Q_u^0 D_u^0\xi
\end{tikzcd} 
\end{equation}
where $\HH^1 =W^{1,2}_{H_0}\cap L^2_{H_1}$
and $\hh^1 =W^{1,2}_{\hfrak_0}\cap L^2_{\hfrak_1}$, 
as defined in~(\ref{eq:H_k}).
\end{definition}

The map $\tfrak_u^\eps$ takes values in $\ker D_u^0$, indeed
$
   D_u^0\tfrak_u^\eps(\xi,\eta)
   =D_u^0\xi-D_u^0 Q_u^0 D_u^0\xi
   =D_u^0\xi-D_u^0\xi
   =0
$
since $Q_u^0$ is a right inverse of $D_u^0$.

\begin{theorem}\label{thm:surj-1}
Let $u$ be a basic path.
There exists $\eps_0\in(0,1]$ such that for every $\eps\in(0,\eps_0)$
the map $\tfrak_u^\eps\colon\ker D_u^\eps\to\ker D_u^0$ is injective.
\end{theorem}

\begin{lemma}\label{le:I-II-surj}
Let $\eps\in(0,1]$.
If $(0,\eta)\in \ker D^\eps_u$, then $\eta=0$.
\end{lemma}

\begin{proof}
True since $\norm{\eta}\le c_u\norm{\xi}$ by
Corollary~\ref{cor:F-G} and $\xi=0$.
\end{proof}

The previous abstract proof also works for the more general
Lemma~\ref{le:I-II-surj-hat}.

\begin{remark}[Elementary proof of Lemma~\ref{le:I-II-surj}]
By~(\ref{eq:D_u^eps}) any kernel element $(0,\eta)\in \ker D^\eps_u$
satisfies the equations
$$
   \eta^\prime
   =\frac{\inner{2u^\prime}{\eta}}{\abs{u}^2}\; u
   ,\qquad
   \p_s\eta
   =   
   \frac{1}{4\abs{u}^2\eps^2}\;\eta
   .
$$
Given $s\in\R$, we compute using the second equation
\begin{equation*}
\begin{split}
   \tfrac{d}{ds}\Abs{\eta_s}^2
   =2\INNER{\p_s\eta_s}{\eta_s}
   \tfrac{1}{2\abs{u_s}^2\eps^2}\Abs{\eta_s}^2
   \ge c_u\Abs{\eta_s}^2
\end{split}
\end{equation*}
where $\Abs{\cdot}$ is the $L^2(\SS^1,\C)$ norm
and $c_u>0$ is a constant.
Suppose by contradiction that $\eta_{s_0}\not=0$ for some $s_0\in\R$,
then
$
   \Abs{\eta_s}^2
   \ge e^{c_u(s-s_0)}\Abs{\eta_{s_0}}^2
$.
So by integration
$$
   \norm{\eta}^2_{\hh^1}
   \ge\norm{\eta}^2_{\hh^0=L^2(\R\times\SS^1,\C)}
   =\int_{-\infty}^\infty \Abs{\eta_s}^2\, ds
   \ge \int_{-\infty}^\infty e^{c_u(s-s_0)}\Abs{\eta_{s_0}}^2\, ds
   =\infty
$$
which contradicts the assumption $\eta\in \hh^1$; see~(\ref{eq:H_k}).
This implies that $\eta_s=0$ for every $s\in\R$, hence $\eta=0$.
This proves Lemma~\ref{le:I-II-surj} again.
\end{remark}

\begin{proof}[Proof of Theorem~\ref{thm:surj-1}]
Fix $(\xi_\eps,\eta_\eps)\in\ker \tfrak_u^\eps$.
By Lemma~\ref{le:I-II-surj} it suffices to show that $\xi_\eps=0$
for $\eps>0$ sufficiently small.
To see this pick sequences $\eps_i\to 0$ and
$(\xi_i,\eta_i)\in\ker \tfrak_u^{\eps_i}\subset \ker D_u^{\eps_i}$.
In what follows use~(\ref{eq:almost-ker-D^0}) to replace $D_u^0\xi_i$
to get
\begin{equation*}
\begin{split}
   \Norm{Q_u^0 D_u^0\xi_i}
   &\le
   \Norm{Q_u^0}\norm{D_u^0\xi_i}
\\
   &=\Norm{Q_u^0} \norm{\tfrac{1}{\alpha} \eps_i^2\p_s\eta_i^\prime
   -8\inner{u^\prime}{\eps_i^2\p_s\eta_i} u}
\\
   &\le \eps_i\Norm{Q_u^0} \tilde c_u 
   \bigl(
   \eps_i\norm{\p_s\eta_i^\prime}
   +\eps_i\norm{\p_s\eta_i}
   \bigr)
\\
   &\le \eps_i\Norm{Q_u^0} \tilde c_u c_u \norm{\xi_i}
\\
   &\le \tfrac12 \norm{\xi_i}
   .
\end{split}
\end{equation*}
Inequality one is by the operator norm
and the second by the triangle inequality.
The last but one inequality holds true by Corollary~\ref{cor:F-G}
and the last one holds for large $i$ since $\eps_i\to 0$.
Now $\xi_i$ vanishes for large $i$, indeed by the above estimate
\begin{equation*}
\begin{split}
   0=
   \norm{\tfrak_u^\eps (\xi_i,\eta_i)}
   &=\norm{\xi_i-Q_u^0 D_u^0\xi_i}
   \ge\norm{\xi_i}
   -\norm{Q_u^0 D_u^0\xi_i}
   \ge \tfrac12\norm{\xi_i}
\end{split}
\end{equation*}
and this proves Theorem~\ref{thm:surj-1}.
\end{proof}

\newpage 
\boldmath
\section{Case \boldmath$D_u^0$ not surjective -- Kuranishi method}
\label{sec:Kuranishi}
\unboldmath

In the present linear case the Kuranishi method
amounts to filling up the cokernel.
Consider the Hilbert space pairs
$(\hh^0,\hh^1)$ and $(\HH^0,\HH^1)$ in~(\ref{eq:H_k}).
We denote the inclusion by fraktur font
$$
   \ifrak\colon\HH^1\INTO\HH^0
   .
$$
The idea is to shrink the target
space of the Fredholm operator $D_u^0\colon\hh^1\to\hh^0$,
so it becomes a surjective operator, notation $\widehat D_u^0$.
Then for $\widehat D_u^0$ we follow the steps of
Section~\ref{sec:kernel-iso-Tt}.
Thus we need to establish all the results in
Section~\ref{sec:surjectivity-section}   
for $\widehat D_u^0$ and
its adjoint operator as well as for the $\eps$-hat-operators.
While this appears horrifying at first thought, it actually turns out that
the required results for~$\widehat D_u^0$ can be reduced to those for
$D_u^0$ and $(D_u^0)^*$ with a rather modest amount of work.

\boldmath
\subsection{Setup and main results}
\unboldmath

\textbf{Parabolic operator - surjectivization.}
The operator
$
   D_u^0=
   \p_s+A^0_u
   \colon
   \hh^1
   \to
   \hh^0
$,
see~(\ref{eq:D_u^0}), is Fredholm by Lemma~\ref{thm:BB}.
The $L^2$-orthogonal image complement
$$
   \Vv:=(\im D_u^0)^\perp\simeq (\ker D_u^0)^*\subset\hh^1
   ,\qquad
   \Vv^\perp
   =\im D_u^0
   ,
$$
is finite dimensional and isomorphic
to the kernel of the adjoint, so actually of higher regularity.
Let $\pi_\Vv,\pi_{\Vv^\perp}\in\Ll(\hh^0)$ be the associated
$L^2$-orthogonal projections onto $\Vv,\Vv^\perp$, respectively.
Natural inclusions and their adjoints are
\begin{equation*}
\begin{tikzcd} 
\hh^1\supset\Vv
\arrow[rr, hook, shift left=2, "\jfrak"]
  &&\hh^0
    \arrow[ll, two heads, shift left=2, "\jfrak^*=\pi_\Vv"]
,
  &\Vv^\perp
    \arrow[rr, hook, shift left=2, "\jfrak_\perp"]
  &&\hh^0
    \arrow[ll, two heads, shift left=2, "\jfrak_\perp^*=\pi_{\Vv^\perp}"]
   .
\end{tikzcd} 
\end{equation*}
The operator to quotient Banach space $\frac{\hh^0}{\Vv}$, identified
to $\Vv^\perp$, is the composition
\begin{equation}\label{eq:hat-D^0-image}
   \widehat D_u^0
   :=\pi_{\Vv^\perp} D_u^0
   \colon\hh^1\stackrel{D_u^0}{\longrightarrow}\hh^0
   \stackrel{\pi_{\Vv^\perp}}{\longrightarrow}
   \Vv^\perp
{\color{gray}\,
   \subset\hh^0
}
   ,\quad
   X\mapsto D_u^0 X
\end{equation}
of two Fredholm operators. The Fredholm index is the index sum
\begin{equation}\label{eq:index-0}
   \INDEX \widehat D_u^0
   =\INDEX D_u^0 +\INDEX\pi_{\Vv^\perp}
   =\INDEX D_u^0 +\dim\Vv
   .
\end{equation}
As $\Vv$ is a complement of the image of $D_u^0$,
it follows that $\widehat D_u^0$ is surjective.
With the inclusion $\jfrak_\perp\colon\Vv^\perp\INTO \hh^0$ we can
write $D_u^0=\jfrak_\perp\widehat D_u^0\colon\hh^1\to\hh^0$. Taking
adjoints
\begin{equation}\label{eq:bgjgj67587}
  (D_u^0)^*=(\widehat D_u^0)^* \jfrak_\perp^*\colon \hh^0\to\hh^{-1}
   ,\qquad
   \jfrak_\perp^*=\pi_{\Vv^\perp}\colon\hh^0\to\Vv^\perp
   .
\end{equation}
\begin{figure}[h]
  \centering
  \includegraphics
                             {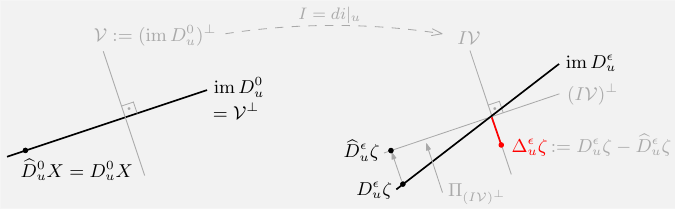}
  \caption{$\widehat D_u^0=D_u^0$ as $\Vv\perp \im D_u^0$, but
                 $\widehat D_u^\eps=\Pi_{(\Ii\Vv)^\perp}D_u^\eps$
                 as $\Ii\Vv\not\perp \im D_u^\eps$}
   \label{fig:fig-proj-D0-hat}
\end{figure}

\smallskip\noindent
\textbf{Elliptic operator - surjectivization.}
For $\eps\in(0,1]$ the linear operator
$
   D_u^\eps:=
   \p_s+A^\eps_u
   \colon
   \HH^1
   \to
   \HH^0
$
in~(\ref{eq:D_u^eps}) is Fredholm.
Lift $\Vv\subset\hh^1$ slice-wise via the
linearized canonical embedding to a finite-dimensional
subspace of $\HH^1$, thus $\HH^0$, notation
$$
   \Ii\Vv
   =\{(\nu,\eta_\nu)\mid \nu\in\Vv\}\subset\HH^1\subset\HH^0
   ,\qquad
   \eta_X
   :=di|_u X
   =4\abs{u}^2 X^\prime+8\inner{X}{u} u^\prime
   .
$$
Let $(\Ii\Vv)^\perp$ be the $(0,2,\eps)$-orthogonal complement
and $\Pi_{\Ii\Vv}, \Pi_{(\Ii\Vv)^\perp} \in\Ll(\HH^0)$ the
$(0,2,\eps)$-orthogonal projections onto
$\Ii\Vv,(\Ii \Vv)^{\perp}$, respectively.
Observe that $\Ii \Vv\not= (\im D_u^\eps)^{\perp}$ is not necessarily
the $(0,2,\eps)$-orthogonal complement of the image.
But $\pi_\eps$ is compatible with the canonical embedding $\Ii $ as follows.
Compatibility is used to prove Lemma~\ref{le:4.1.3-v2-hat-*}
and it is used in~(\ref{eq:bjh5t87vjht67hbv}).

\begin{lemma}\label{le:gh467n}
$\pi_\eps\Pi_{(\Ii \Vv)^\perp}=\pi_{\Vv^\perp}\pi_\eps$ i.e.
$\pi_\eps$ maps $(\Ii \Vv)^\perp$ to $\Vv^\perp$.
\end{lemma}

\begin{proof}
For $\zeta=(\xi,\eta)\in(\Ii \Vv)^\perp
=\{(\nu,\eta_\nu)\mid\nu\in\Vv\}^\perp$ and $\nu\in\Vv$ we have
\begin{equation*}
\begin{split}
   0
   =\inner{\zeta}{(\nu,\eta_\nu)}_{0,2,\eps}
   &=\inner{\xi}{\nu}
   +\eps^2\inner{\eta}{4\abs{u_s}^2\nu^\prime}
   +\eps^2\inner{\eta}{8\inner{u_s}{\nu_s} u_s^\prime}
\\
   &=\inner{\nu}{\xi}
   -\eps^2\inner{\nu}{4\abs{u_s}^2\eta^\prime}
   +\eps^2\inner{\nu}{8\inner{u_s^\prime}{\eta_s} u_s}
\\
   &=\inner{\nu}{\pi_\eps\zeta}
   .
\end{split}
\end{equation*}
Equality two is by definition of the $(0,2,\eps)$-inner product
and of $\eta_\nu$, see~(\ref{eq:eps-norms}) and~(\ref{eq:can-i}).
Equality three uses integration by parts of the $\tau$-variable,
for summand three compare~(\ref{eq:bhj5465bvvb}).
Equality four is definition~(\ref{eq:pi_eps}) of $\pi_\eps$.
\end{proof}

Natural inclusions and their $(0,2,\eps)$-adjoints are
\begin{equation*}
\begin{tikzcd} 
\HH^1\supset \Ii \Vv
\arrow[rr, hook, shift left=2, "\Jfrak"]
  &&\HH^0
    \arrow[ll, two heads, shift left=2, "\Jfrak^*=\Pi_{\Ii \Vv}"]
,
  &\HH^1\supset(\Ii \Vv)^\perp
    \arrow[rr, hook, shift left=2, "\Jfrak_\perp"]
  &&\HH^0
    \arrow[ll, two heads, shift left=2, "\Jfrak_\perp^*=\Pi_{(\Ii \Vv)^\perp}"]
   .
\end{tikzcd} 
\end{equation*}
The operator to the quotient Banach space
$\frac{\HH^0}{\Ii \Vv}\simeq (\Ii \Vv)^\perp$ is the composition
\begin{equation}\label{eq:hat-D^eps-image}
   \widehat D_u^\eps
   :=\Pi_{(\Ii \Vv)^\perp} D_u^\eps
   \colon
   \HH^1\stackrel{D_u^\eps}{\longrightarrow}
   \HH^0\stackrel{\Pi_{(\Ii \Vv)^\perp}}{\longrightarrow}
   (\Ii \Vv)^\perp
{\color{gray}\,
   \subset \HH^0
}
   ,\quad
   \zeta=(\xi,\eta)\mapsto [D_u^\eps\zeta]
\end{equation}
of two Fredholm operators.
The Fredholm index is the index sum
\begin{equation}\label{eq:index-eps}
   \INDEX \widehat D_u^\eps
   =\INDEX D_u^\eps +\INDEX\Pi_{(\Ii \Vv)^\perp}
   =\INDEX D_u^\eps +\dim \Ii \Vv
   .
\end{equation}

\begin{theorem}\label{thm:hat-D^eps-onto}
$\exists\eps_0\in(0,1]$
$\forall\eps\in(0,\eps_0)\colon$
$\widehat{D}_u^\eps\colon\HH^1\to(\Ii \Vv)^\perp$ is
surjective.
\end{theorem}

\begin{proof}
Theorem~\ref{thm:eps-surjectivity-hat}.
\end{proof}

\noindent
So we have four Fredholm operators, two of which for
$\eps\in(0,\eps_0)$ are surjective
\begin{equation*}
\begin{tikzcd} [row sep=small] 
\HH^1
\arrow[rr, "{D_u^\eps}"]
  &&\HH^0=\im D_u^\eps\oplus \Ii \Vv
  &\HH^1
\arrow[rr, two heads, "{\widehat{D}_u^\eps}"]
  &&(\Ii \Vv)^\perp
\\
\hh^1
\arrow[rr, "{D_u^0}"]
  &&\hh^0=\im D_u^0\oplus\Vv
  &\hh^1
\arrow[rr, two heads, "{\widehat{D}_u^0}"]
  &&\Vv^\perp
\end{tikzcd} 
.
\end{equation*}

By the surjectivity Theorem~\ref{thm:hat-D^eps-onto},
there exist right inverses of $\widehat{D}_u^\eps$ and
$\widehat{D}_u^0$, notation $\widehat{Q}_u^\eps$ and
$\widehat{Q}_u^0$, see Definition~\ref{def:Q_u^eps-hat} further below.

\medskip\noindent
\textbf{The two injections.}
Let $\xi\in \ker \widehat D^0_u$.
Since $\ker \widehat D^0_u=\ker D_u^0$,
by~(\ref{eq:small-initial-value}) we get
\begin{equation}\label{eq:small-initial-value-hat}
   \widehat D_u^\eps
   \begin{pmatrix}\xi\\\eta_\xi\end{pmatrix}
   =\Pi_{(\Ii \Vv)^\perp} D_u^\eps
   \begin{pmatrix}\xi\\\eta_\xi\end{pmatrix}
   =\Pi_{(\Ii \Vv)^\perp} 
   \begin{pmatrix}
   0\\\p_s\eta_{\xi}
   \end{pmatrix}
\end{equation}
which we use in the following definition.

\begin{definition}\label{def:Tt_u^eps-hat}
Let $u$ be a basic path and $\eps>0$
small. Define the map
\begin{equation}\label{eq:Tt_u^eps-hat}
\begin{tikzcd} [row sep=tiny, column sep=large]
\widehat\Tt_u^\eps\colon \hh^1\supset \ker \widehat D_u^0
\arrow[r, tail, "\Ii "]
  &\HH^1
  \arrow[r, two heads, "\1-\widehat Q_u^\eps \widehat D_u^\eps"]
    &\ker \widehat D_u^\eps\subset \HH^1
\\
{\color{white}.}\qquad\qquad\xi
\arrow[r, mapsto]
  &\begin{pmatrix}\xi\\\eta_\xi\end{pmatrix}
  \arrow[r, mapsto]
  &\zeta_\xi-\hat\zeta^*
   =\begin{pmatrix}\xi-\hat\xi^*\\\eta_\xi-\hat\eta^*\end{pmatrix}
\end{tikzcd}
\end{equation}
where $\widehat Q_u^\eps$ from~(\ref{eq:Q_u^eps-hat})
is the right inverse of $\widehat D_u^\eps$,
for $(\xi,\eta_\xi)\in\HH^1$ see~(\ref{eq:eta_xi}), and
\begin{equation}\label{eq:zeta**-hat}
   \zeta_\xi
   :=\Ii \xi
   =\begin{pmatrix}\xi\\\eta_\xi\end{pmatrix}
   ,\qquad
   \hat\zeta^*
   =\begin{pmatrix}\hat\xi^*\\\hat\eta^*\end{pmatrix}
   \stackrel{\text{(\ref{eq:small-initial-value-hat})}}{=}
   \widehat Q_u^\eps \Pi_{(\Ii \Vv)^\perp}
   \begin{pmatrix}0\\\p_s \eta_\xi\end{pmatrix}
   .
\end{equation}
The map $\widehat\Tt_u^\eps$ indeed takes values in
$\ker \widehat D_u^\eps$ by~(\ref{eq:small-initial-value-hat})
and since $\widehat D_u^\eps \widehat Q_u^\eps=\Id$.
\end{definition}

\begin{theoremABC}\label{thm:kernel-isomorphism-hat}
There exists $\eps_0\in(0,1]$ such that 
$\forall \eps\in(0,\eps_0)$ both linear maps
\begin{equation*}
\begin{tikzcd} 
{\color{gray}
   \ker D_u^0=\,
}
\ker \widehat D_u^0
\arrow[rrr, tail, shift left=2,"\widehat\Tt_u^\eps"] 
  &&&\ker \widehat D_u^\eps
{\color{gray}\;
       \supset\ker D_u^\eps
}
      \arrow[lll, tail, shift left=2,
         "{\text{\rm$\widehat\tfrak_u^\eps$\;\;Def.\,\ref{def:tfrak^eps-hat}}}"]
\end{tikzcd} 
\end{equation*}
are injections, hence isomorphisms between finite dimensional vector
spaces.
\end{theoremABC}

\begin{proof}
Theorem~\ref{thm:inj-1-hat} and Theorem~\ref{thm:surj-1-hat}.
\end{proof}

\begin{corollary}\label{cor:index-0-eps}
$\exists\eps_0\in(0,1]$ $\forall \eps\in(0,\eps_0)$ both Fredholm
indices coincide
$$
   \INDEX D_u^0=\INDEX D_u^\eps
   .
$$
\end{corollary}

\begin{proof}
By~(\ref{eq:index-0}) we obtain equality one in the following
\begin{equation*}
\begin{split}
   \INDEX D_u^0
   &=\INDEX \widehat D_u^0 -\dim \Vv
\\
   &=\dim\ker \widehat D_u^0-\dim \Vv
\\
   &=\dim\ker \widehat D_u^\eps-\dim \Ii \Vv
\\
   &=\INDEX \widehat D_u^\eps-\dim \Ii \Vv
\\
   &=\INDEX D_u^\eps
   .
\end{split}
\end{equation*}
Equality two is by surjectivity of $\widehat D_u^0$.
Equality three is by
Theorem~\ref{thm:kernel-isomorphism-hat}.
Equality four is by surjectivity of $\widehat D_u^\eps$
due to Theorem~\ref{thm:hat-D^eps-onto}.
Equality five is by~(\ref{eq:index-eps}).
This proves Corollary~\ref{cor:index-0-eps}.
\end{proof}

\boldmath
\subsection{Outbound injection $\widehat \Tt_u^\eps$}
\label{sec:estimates-hat}
\unboldmath

To prove injectivity of $\widehat \Tt_u^\eps$
in Theorem~\ref{thm:kernel-isomorphism-hat}
we will prove hat-versions of the many results
in Section~\ref{sec:surjectivity-section}.
With minor modifications the arguments in
\S\ref{sec:inj-Tt-hat} for $\Tt_u^\eps$ then go through for
$\widehat \Tt_u^\eps$.
Somewhat unexpectedly, the hat-versions reduce to the
original results in Section~\ref{sec:surjectivity-section}
by simple arguments.

\begin{remark}\label{rem:C_0^infty-H1}
Since $C_0^\infty(\R\times\SS^1)$ is dense in $\HH^1$, respectively
$\hh^1$, the estimates in Section~\ref{sec:surjectivity-key}
are valid as well for functions in $\HH^1$, respectively $\hh^1$.
\end{remark}

\begin{lemma}[Almost $\eps$-solutions]
\label{le:bjhvbj7hh}
Assume that $\xi\in\Vv=\ker {D_u^0}^*$.
Then there exists a constant $c_u$, only depending on the basic path $u$,
such that
$$
   \norm{{D_u^\eps}^*(\xi,\eta_\xi)}_{0,2,\eps}
   =\norm{(0,\p_s\eta_\xi)}_{0,2,\eps}
   =\eps\norm{\p_s\eta_\xi}
   \le \eps c_u\norm{\xi}
{\color{gray}\;
   \le\eps c_u \norm{(\xi,\eta_\xi)}_{0,2,\eps}
   .
}
$$
\end{lemma}

\begin{proof}
Equality one is Proposition~\ref{prop:eta-xi}.
The inequality is estimate~(\ref{eq:p_s-eta_xi})
which holds true as well for kernel elements of the adjoint
${D_u^0}^*$, because \S\ref{sec:par-boot} does.
\end{proof}

\subsubsection*{Difference operator}

We denote inclusion by $\Jfrak_\perp\colon(\Ii \Vv)^\perp\INTO\HH^0$.
Composing it with the operator
$\widehat D_u^\eps\colon\HH^1\to(\Ii \Vv)^\perp$
defined by~(\ref{eq:hat-D^eps-image}) we obtain an operator
$\Jfrak_\perp \widehat D_u^\eps\colon\HH^1\to\HH^0$.
Thus it makes sense to take the difference with
$D_u^\eps\colon\HH^1\to\HH^0$ to get an operator
$$
   \Delta_u^\eps\colon \HH^1\to \Ii \Vv
$$
taking values in the finite dimensional subspace $\Ii \Vv$ of $\HH^0$.
It is characterized~by
\begin{equation}\label{eq:Delta-1}
   \Jfrak\Delta_u^\eps:=D_u^\eps-\Jfrak_\perp\widehat D_u^\eps
   \colon\HH^1 \to \HH^0
\end{equation}
and illustrated by Figure~\ref{fig:fig-proj-D0-hat}.
Including the inclusions in the notation is
useful to figure out adjoints of the hat-operators.
The difference operator actually admits an extension
and it approaches zero, as $\eps\to 0$.

\begin{lemma}\label{le:bjhvbj5467hh}
The difference operator $\Delta_u^\eps\colon\HH^1\to \Ii \Vv\subset\HH^1$
extends continuously 
\begin{equation*}
\begin{tikzcd} [row sep=small] 
\HH^0
\arrow[drr, dashed, "\widetilde{\Delta}_u^\eps"]
\\
\HH^1
\arrow[u, hook, "\ifrak\;"]
\arrow[rr, "\Delta_u^\eps"']
  &&\Ii \Vv
\end{tikzcd}
\end{equation*}
and satisfies the estimate
$\norm{\widetilde{\Delta}^\eps_u\zeta}_{0,2,\eps}
\le\eps c_u \norm{\zeta}_{0,2,\eps}$ for some constant $c_u$.
\end{lemma}

\begin{proof}
Pick $\zeta\in\HH^1$.
By~(\ref{eq:hat-D^eps-image})
the difference $D_u^\eps\zeta-\Delta_u^\eps\zeta=\widehat D_u^\eps\zeta$
is $L^2_\eps$-orthogonal to $\Ii \Vv$.
Since $\Delta_u^\eps\zeta\in \Ii \Vv$ the inner product vanishes
$$
   0=\inner{D_u^\eps\zeta-\Delta_u^\eps\zeta}{\Delta_u^\eps\zeta}_{0,2,\eps}
   =\inner{D_u^\eps\zeta}{\Delta_u^\eps\zeta}_{0,2,\eps}
   -\norm{\Delta_u^\eps\zeta}_{0,2,\eps}^2
   .
$$
So we get
\begin{equation*}
\begin{split}
   \norm{\Delta_u^\eps\zeta}_{0,2,\eps}^2
   &=\inner{D_u^\eps\zeta}{\Delta_u^\eps\zeta}_{0,2,\eps}
   =\inner{\zeta}{(D_u^\eps)^*\Delta_u^\eps\zeta}_{0,2,\eps}
\\
   &\le\norm{\zeta}_{0,2,\eps}\norm{(D_u^\eps)^*\Delta_u^\eps\zeta}_{0,2,\eps}
\\
   &\le\norm{\zeta}_{0,2,\eps} \eps c_u \norm{\Delta_u^\eps\zeta}_{0,2,\eps}
\end{split}
\end{equation*}
where we applied the inequality of Cauchy-Schwarz and then
Lemma~\ref{le:bjhvbj7hh} which applies since $\Delta_u^\eps\zeta$
lies in $\Ii \Vv$, hence is of the form $(\xi,\eta_\xi)$ for some $\xi\in\Vv$.
\end{proof}

\subsubsection*{Adjoint \boldmath$(\widehat D_u^\eps)^*$}

By Lemma~\ref{le:bjhvbj5467hh} we can replace~(\ref{eq:Delta-1}) by
the new formula
\begin{equation}\label{eq:g769uyg6875}
   \Jfrak\widetilde{\Delta}_u^\eps\ifrak:=D_u^\eps-\Jfrak_\perp\widehat
   D_u^\eps
   \colon\HH^1 \to \HH^0
   .
\end{equation}
Taking adjoints of this relation,
with $\Jfrak^*=\Pi_{\Ii \Vv}$ and $\Jfrak_\perp^*=\Pi_{(\Ii \Vv)^\perp}$, we get
\begin{equation}\label{eq:guyg6875}
   \ifrak^*(\widetilde{\Delta}_u^\eps)^*\Pi_{\Ii \Vv}
   :=(D_u^\eps)^*
   -(\widehat D_u^\eps)^*\Pi_{(\Ii \Vv)^\perp}
   \colon\HH^0 \to \HH^{-1}
\end{equation}
where $\ifrak^*\colon \HH^0\INTO\HH^{-1}$ is inclusion.

\begin{lemma}\label{le:D-eps-hat-*}
$(\widehat D_u^\eps)^*|_{\HH^1\cap (\Ii \Vv)^\perp}
=(D_u^\eps)^*|_{\HH^1\cap (\Ii \Vv)^\perp}$.
In particular, the restriction of $(\widehat D_u^\eps)^*$ to
$\HH^1\cap (\Ii \Vv)^\perp$ takes values in $\HH^0$, namely
$$
   (\widehat D_u^\eps)^*=(D_u^\eps)^*
   \colon\HH^1\cap (\Ii \Vv)^\perp\to \HH^0
   .
$$
\end{lemma}

\begin{proof}
(\ref{eq:guyg6875}) as along $(\Ii \Vv)^\perp$
the projections are $\Pi_{\\Ii \Vv}=0$ and $\Pi_{(\Ii \Vv)^\perp}=\1$.
\end{proof}

\subsubsection*{Difference estimate}

\begin{lemma}\label{le:4.1.3-v2-hat}
Let $u$ be a basic path and $\alpha=\frac{4}{3}$.
Let $\eps_0\in(0,1]$ be the constant in Lemma~\ref{le:4.1.5}.
Then there are constants $C_u,\tilde C_u$ with
\begin{equation*}
\begin{split}
   \norm{\widehat D_u^0\pi_\eps\zeta-\pi_\eps \widehat D_u^\eps\zeta}
   &\le C_u \eps^{\frac{2}{3}}
   \left(
   \Norm{di|_u\xi-\eta}
   +\Norm{\eta^\prime}
   +\Norm{\xi}
   +\Norm{\eta}
    \right)
\end{split}
\end{equation*}
whenever $\eps\in(0,\eps_0)$ and
$\zeta=(\xi,\eta)\in\HH^1$.
\end{lemma}

\begin{proof}
Let $\zeta=(\xi,\eta)\in\HH^1$. Then by~(\ref{eq:4.1.4})
and Lemma~\ref{le:bjhvbj5467hh} we get
$$
   \norm{\pi_\eps \Delta_u^\eps\zeta}
   \le 10 \norm{\Delta_u^\eps\zeta}_{0,2,\eps}
   \le 10c_u\eps  \norm{\zeta}_{0,2,\eps}
   \le 10c_u\left(\eps\norm{\xi}+\eps^2\norm{\eta}\right)
   .
$$
Since $\widehat D_u^\eps=D_u^\eps-\Delta_u^\eps$
and $\widehat D_u^0=D_u^0$, the triangle
inequality yields
\begin{equation*}
\begin{split}
   \norm{\widehat D_u^0\pi_\eps\zeta-\pi_\eps \widehat D_u^\eps\zeta}
   &\le\norm{D_u^0\pi_\eps\zeta-\pi_\eps D_u^\eps\zeta}
   +\norm{\pi_\eps \Delta_u^\eps\zeta}
   .
\end{split}
\end{equation*}
We used the interpretation~(\ref{eq:hat-D^eps-image}).
Similarly we interpret $\widehat D_u^0$ as an
operator $\hh^0\to\Vv^\perp$, see~(\ref{eq:hat-D^0-image}).
Apply Lemma~\ref{le:4.1.3-v2}
to the difference term. For the second summand
use the previously prepared estimate.
This proves Lemma~\ref{le:4.1.3-v2-hat}.
\end{proof}

\begin{lemma}[Adjoints]\label{le:4.1.3-v2-hat-*}
Let $u$ be a basic path and $\alpha=\frac{4}{3}$.
Let $\eps_0\in(0,1]$ and $C_u,\tilde C_u$
be the constants in Lemma~\ref{le:4.1.5}.
Then there is the estimate
\begin{equation*}
\begin{split}
   \norm{(\widehat D_u^0)^*\pi_\eps\zeta-\pi_\eps(\widehat D_u^\eps)^*\zeta}
   &\le C_u \eps^{\frac{2}{3}}
   \left(
   \Norm{di|_u\xi-\eta}
   +\Norm{\eta^\prime}
   +\Norm{\xi}
   +\Norm{\eta}
    \right)
\end{split}
\end{equation*}
whenever $\eps\in(0,\eps_0)$ and
$\zeta=(\xi,\eta)\in\HH^1\cap (\Ii \Vv)^{\perp}$.
\end{lemma}

\begin{proof}
Once we can remove the hats, Lemma~\ref{le:4.1.3-v2}
provides the estimate in view of Remark~\ref{rem:C_0^infty-H1}.
By Lemma~\ref{le:D-eps-hat-*} we can omit the hat of
$(\widehat D_u^\eps)^*$.
To omit the hat of $(\widehat D_u^0)^*$ we
use that $\pi_\eps\zeta\in \Vv^\perp$ by Lemma~(\ref{le:gh467n}).
So $\pi_\eps\zeta=\pi_{\Vv^\perp}\pi_\eps\zeta=\jfrak_\perp^*\pi_\eps\zeta$.
Now we replace $(\widehat D_u^0)^*\jfrak_\perp^*$ by $(D_u^0)^*$
according to~(\ref{eq:bgjgj67587}).
This proves Lemma~\ref{le:4.1.3-v2-hat-*}.
\end{proof}

\subsubsection*{Fundamental estimate}

\begin{proposition}\label{prop:4.1.6-fundamental-est-hat}
Let $u$ be a basic path.
Then there is a constant $c=c(u)>0$ such that, for
every $\eps\in(0,1]$ and every
$\zeta=(\xi,\eta)\in\HH^1$, it holds
\begin{equation*}
\begin{split}
   \tfrac{1}{\eps}\bigl\|\tfrac{1}{4\abs{u}^2}\left(di|_u\xi-\eta\right)\bigr\|
   &+\Norm{\p_s\xi}
   +\Norm{\eta^\prime}+\eps\Norm{\p_s\eta}
\\
   &\le \kappa_u
   \left(\norm{\widehat D_u^\eps(\xi,\eta)}_{0,2,\eps}
   +\norm{\xi}
   +\norm{\eta}
   \right)
   .
\end{split}
\end{equation*}
\end{proposition}

\begin{proof}
Replace $D_u^\eps$ according to~(\ref{eq:g769uyg6875})
and apply the triangle inequality to get
\begin{equation*}
\begin{split}
   \norm{D_u^\eps\zeta}_{0,2,\eps}
   &\le
   \norm{\Jfrak_\perp\widehat D_u^\eps\zeta}_{0,2,\eps}
   +\norm{\Jfrak\widetilde \Delta_u^\eps \ifrak\zeta}_{0,2,\eps}
   \le
   \norm{\widehat D_u^\eps\zeta}_{0,2,\eps}
   +\eps c_u \left(\norm{\xi}+\eps\norm{\eta}\right)
\end{split}
\end{equation*}
where inequality two is by Lemma~\ref{le:bjhvbj5467hh}.
Enlarging the constant $\kappa_u$ in
Proposition~\ref{prop:4.1.6-fundamental-est} concludes the proof of
Proposition~\ref{prop:4.1.6-fundamental-est-hat}.
\end{proof}

\begin{proposition}[Adjoint]\label{prop:4.1.6-fundamental-est-hat-*}
Let $u$ be a basic path.
Then there is a constant $c=c(u)>0$ such that, for
every $\eps\in(0,1]$ and every
$\zeta=(\xi,\eta)\in\HH^1\cap (\Ii \Vv)^\perp$, it holds
\begin{equation*}
\begin{split}
   \tfrac{1}{\eps}\bigl\|\tfrac{1}{4\abs{u}^2}\left(di|_u\xi-\eta\right)\bigr\|
   &+\Norm{\p_s\xi}
   +\Norm{\eta^\prime}+\eps\Norm{\p_s\eta}
\\
   &\le \kappa_u
   \left(\norm{(\widehat D_u^\eps)^*(\xi,\eta)}_{0,2,\eps}
   +\norm{\xi}
   +\norm{\eta}
   \right)
   .
\end{split}
\end{equation*}
\end{proposition}

\begin{proof}
Since $\zeta\in(\Ii \Vv)^\perp$, Lemma~\ref{le:D-eps-hat-*}
asserts that $(D_u^\eps)^*\zeta=(D_u^\eps)^*\zeta$.
So Proposition~\ref{prop:4.1.6-fundamental-est}
proves Proposition~\ref{prop:4.1.6-fundamental-est-hat-*}.
\end{proof}

\subsubsection*{Parabolic estimates}

\begin{proposition}[parabolic injectivity estimate,~{\cite[Le.\,D.7]{salamon:2006a}}]\label{prop:D.7-hat}
Consider the surjective Fredholm operator
$\widehat D_u^0\colon \hh^1\to\Vv^\perp$.
Then there exists a constant $c>0$ such that
\begin{equation}\label{eq:D.7-hat}
\begin{split}
{\color{gray}
   \norm{\xi^\prime}
   \le\;
}
   \norm{\xi}+\norm{\xi^{\prime\prime}}+\norm{\p_s\xi}
   &\le c\norm{(\widehat D_u^0)^*\xi}
\\
{\color{gray}
   \norm{\xi^\prime}
   \le\;
}
   \norm{\xi}+\norm{\xi^{\prime\prime}}+\norm{\p_s\xi}
   &\le c\left(\norm{\xi-(\widehat D_u^0)^*\phi}
   +\norm{\widehat D_u^0\xi}\right)
\end{split}
\end{equation}
for all vector fields $\xi,\phi\in\hh^1\cap \Vv^\perp$.
\end{proposition}

\begin{proof}
In the proof of Proposition~\ref{prop:D.7}
replace $(D_u^0)^*$ by $(\widehat D_u^0)^*$.
\end{proof}

\subsubsection*{Weak injectivity}

\begin{proposition}[weak $\eps$-injectivity]\label{prop:4.1.2-hat}
Let $u$ be a basic path and $\alpha=\frac{4}{3}$.
Consider the surjective Fredholm operator
$\widehat D_u^0\colon\hh^1\to\Vv^\perp$.
Then there are constants $c_1>0$ and $\eps_0\in(0,1)$
such that
\begin{equation}\label{eq:weak-key-hat}
\begin{split}
   \norm{\zeta}_{0,2,\eps}
   \le\norm{\xi}+\norm{\eta}
   \le
   c_1\left(\eps^{\frac{2}{3}}
   \norm{(\widehat{D}_u^\eps)^*\zeta}_{0,2,\eps}
   +\norm{\pi_\eps(\widehat{D}_u^\eps)^*\zeta}\right)
\end{split}
\end{equation}
for every $\zeta=(\xi,\eta)\in\HH^1\cap (\Ii \Vv)^\perp$.
\end{proposition}

\begin{proof}
By Lemma~\ref{le:D-eps-hat-*} we can omit the hats, apply
Proposition~\ref{prop:4.1.2}.
\end{proof}

\subsubsection*{Surjectivity and right inverse}

\begin{theorem}[linear estimate]\label{thm:lin-est-hat}
Let $u$ be a basic path. Then
$$
   \norm{\zeta}_{1,2,\eps}
   \le c\left(\eps^2 \norm{(\widehat D_u^\eps)^*\zeta}_{0,2,\eps}
   +\norm{\zeta}_{0,2,\eps}\right)
$$
whenever $\eps\in(0,1]$ and $\zeta\in\HH^1\cap (\Ii \Vv)^\perp$.
\end{theorem}

\begin{proof}
By Lemma~\ref{le:D-eps-hat-*} we can omit the hat, apply
Theorem~\ref{thm:lin-est}.
\end{proof}

\begin{theorem}[$\hat\eps$-surjectivity]
\label{thm:eps-surjectivity-hat}
Let $u$ be a basic path.
Recall that $\widehat D_u^0$ is surjective by construction.
Then $\exists\eps_0\in(0,1)$ $\forall\eps\in(0,\eps_0)$ it holds
$$
   \norm{\zeta}_{1,2,\eps}
   \le c \norm{(\widehat D_u^\eps)^*\zeta}_{0,2,\eps}
$$
for every $\zeta\in\HH^1\cap (\Ii \Vv)^\perp$, equivalently
$\widehat D_u^\eps\colon\HH^1\to(\Ii \Vv)^\perp$ is surjective.
\end{theorem}

\begin{proof}
In Theorem~\ref{thm:lin-est-hat} use Proposition~\ref{prop:4.1.2-hat}
on $\norm{\zeta}_{0,2,\eps}$, then Lemma~\ref{le:4.1.4}.

By Lemma~\ref{le:D-eps-hat-*} we can omit the hat, apply
Theorem~\ref{thm:lin-est-hat}.
\end{proof}

Since $\coker (\widehat D_u^\eps)^*=\ker \widehat D_u^\eps$,
the composition of bounded linear operators
\begin{equation*}\label{eq:T^eps-hat}
\begin{tikzcd} [row sep=tiny, column sep=large]
\HH^2\cap (\Ii \Vv)^\perp
\arrow[r, tail, "(\widehat D_u^\eps)^*"]
  &\HH^1
  \arrow[r, two heads, "\widehat D_u^\eps"]
    &(\Ii \Vv)^\perp
\end{tikzcd} 
\end{equation*}
is bounded bijective with bounded inverse
$(\widehat D_u^\eps (\widehat D_u^\eps)^*)^{-1}
\colon (\Ii \Vv)^\perp\to \HH^2\cap (\Ii \Vv)^\perp$.

\begin{definition}[right inverse]\label{def:Q_u^eps-hat}
The compositions of bounded linear operators
\begin{equation}\label{eq:Q_u^eps-hat}
\begin{split}
   \widehat Q_u^0
   :&=(\widehat D_u^0)^*\bigl(\widehat D_u^0
   (\widehat D_u^0)^*\bigr)^{-1}\colon\Vv\to\hh^1
\\
   \widehat Q_u^\eps
   :&=(\widehat D_u^\eps)^*\bigl(\widehat D_u^\eps
   (\widehat D_u^\eps)^*\bigr)^{-1}
   \colon(\Ii \Vv)^\perp\to\HH^1
\end{split}
\end{equation}
define a \textbf{right inverse} of
$\widehat D_u^\eps\colon\HH^1\to(\Ii \Vv)^\perp$,
respectively of $\widehat D_u^0\colon\hh^1\to\Vv^\perp$.
\end{definition}

\subsubsection*{Key estimate}

\begin{theorem}[key estimate]\label{thm:key-hat}
Let $u$ be a basic path.
Set $\zeta^*=(\xi^*,\eta^*):=(\widehat D_u^\eps)^*(\xi,\eta)$.
Then there exist constants $c>0$ and
$\eps_0>0$ such that
\begin{equation}\label{eq:key-hat}
\begin{split}
   \norm{(\widehat D_u^\eps)^*\zeta}_{1,2,\eps}
   &\le c\left(\norm{\widehat D_u^\eps (\widehat D_u^\eps)^*\zeta}_{0,2,\eps}
   +{\color{red}\eps^{\frac{1}{3}}\norm{(\xi^*)^\prime}}\right)
\\
   \norm{\xi^*}
   \le\norm{\zeta^*}_{0,2,\eps}
   &\le c\left(\eps^{\frac{2}{3}}\norm{\widehat D_u^\eps\zeta^*}_{0,2,\eps}
   +\norm{\pi_\eps \widehat D_u^\eps\zeta^*}
   +{\color{red}\eps^{\frac{1}{3}}\norm{(\xi^*)^\prime}}
   \right)
\\
   \norm{\eta^*}
   &\le c\left(\eps^{\frac{2}{3}}\norm{\widehat D_u^\eps\zeta^*}_{0,2,\eps}
   +\norm{\pi_\eps \widehat D_u^\eps\zeta^*}
   +{\color{red}\norm{(\xi^*)^\prime}}
   \right)
\end{split}
\end{equation}
for all $\eps\in(0,\eps_0)$ and
$\zeta=(\xi,\eta)\in\HH^1\cap(\Ii \Vv)^\perp$
where $\zeta^*=(\xi^*,\eta^*):=(\widehat D_u^\eps)^*(\xi,\eta)$.
\end{theorem}

\begin{proof}
This is the hat-version of Theorem~\ref{thm:key}.
The proof of Theorem~\ref{thm:key}
relies on the previous estimates in
Section~\ref{sec:surjectivity-section}.
\\
Since the previous results in the present
Subsection~\ref{sec:estimates-hat}
allow us to replace all the operators $D$ which occur
in Section~\ref{sec:surjectivity-section} before Theorem~\ref{thm:key}
by their hat-version, the proof of  Theorem~\ref{thm:key-hat}
follows exactly in the same way as the proof of Theorem~\ref{thm:key}
by replacing all operators $D$ by $\widehat D$.
This proves Theorem~\ref{thm:key-hat}.
\end{proof}

\boldmath
\subsubsection*{The injection $\widehat\Tt_u^\eps$}
\unboldmath

\begin{theorem}[injective]\label{thm:inj-1-hat}
Let $u$ be a basic path. Then there is a constant $\eps_0\in(0,1)$
such that $\forall\eps\in(0,\eps_0)$ the linear map
$\widehat\Tt_u^\eps\colon \ker \widehat D_u^0\to\ker \widehat D_u^\eps$
is injective.
\end{theorem}

\begin{proof}
To show injectivity of $\widehat\Tt_u^\eps$,
let $\xi\in\ker \widehat\Tt_u^\eps
\subset\ker \widehat D_u^0$.
Since  $\ker \widehat D_u^0=\ker D_u^0$
the estimates in \S\ref{sec:par-boot} are available
and so the proof of Theorem~\ref{thm:inj-1}
essentially goes through.
The minor difference is the appearance of the orthogonal projection
$\Pi_{(\Ii \Vv)^\perp}$ which we get rid off by estimating its norm by $1$.
Set
$$
   (\hat\xi^*,\hat\eta^*)
   :=\widehat Q_u^\eps \Pi_{(\Ii \Vv)^\perp}  (0,\p_s\eta_\xi)
   ,
$$
see~(\ref{eq:zeta**-hat}), so
$
   \widehat D_u^\eps(\hat\xi^*,\hat\eta^*)
   =\Pi_{(\Ii \Vv)^\perp}  (0,\p_s\eta_\xi)
$.
Now
\begin{equation*}
\small
\begin{split}
   0=
   \sqrt{2}\norm{\widehat\Tt_u^\eps \xi}_{0,2,\eps}
   &\ge
   \norm{\xi-\hat\xi^*}+\eps\norm{\eta_\xi-\hat\eta^*}
   \ge
   \left(\norm{\xi}-\norm{\hat\xi^*}\right)
   +\eps\left(\norm{\eta_\xi}-\norm{\hat\eta^*}\right)
\\
   &\ge
   \bigl(1-\hat c_u\eps^{\frac{4}{3}}-\hat c_u\eps^{\frac{5}{3}}\bigr)\norm{\xi}
   \ge
   \tfrac12\norm{\xi}
   .
\end{split}
\end{equation*}
Inequality three uses the estimates for terms~1 and~2
\emph{provided below}.
Inequality four is true for $\eps_0>0$ sufficiently small.
So $\xi=0$ and this proves Theorem~\ref{thm:inj-1}.

\smallskip\noindent
\textbf{Term~1.}
Since $\xi\in\ker \widehat \Tt_u^\eps$,
by~(\ref{eq:Tt_u^eps-hat}) it holds that
$$
   \hat \xi^*=\xi
   .
$$
The key estimate~(\ref{eq:key-hat})
and $D_u^\eps(\hat\xi^*, \hat\eta^*)
=\Pi_{(\Ii \Vv)^\perp}  (0,\p_s\eta_\xi)$~yield
\begin{equation}\label{eq:bjh5t87vjht67hbv}
\begin{split}
   \norm{\hat\xi^*}
   &\le c\left(\eps^{\frac{2}{3}}
   \norm{\widehat D_u^\eps(\hat\xi^*, \hat\eta^*)}_{0,2,\eps}
   +\norm{\pi_\eps \widehat D_u^\eps(\hat\xi^*, \hat\eta^*)}
   +{\color{red}\eps^{\frac{1}{3}}\norm{(\hat\xi^*)^\prime}}
   \right)
\\
   &=c\left(\eps^{\frac{2}{3}}\norm{\Pi_{(\Ii \Vv)^\perp}  (0,\p_s\eta_\xi)}_{0,2,\eps}
   +\norm{{\color{cyan}\pi_\eps \Pi_{(\Ii \Vv)^\perp}}
     (0,\p_s\eta_\xi)}
   +{\color{red}\eps^{\frac{1}{3}}\norm{\xi^\prime}}
   \right)
\\
   &\stackrel{{\color{gray}3}}{\le}
   c\left(\eps^{\frac{2}{3}}\norm{\Pi_{(\Ii \Vv)^\perp}  (0,\p_s\eta_\xi)}_{0,2,\eps}
   +\norm{{\color{cyan}\pi_{\Vv^\perp}\pi_\eps} (0,\p_s\eta_\xi)}
   +{\color{red}\eps^{\frac{1}{3}} c_2\norm{\xi}}
   \right)
\\
   &\stackrel{{\color{gray}4}}{\le}
   c\left(\eps^{\frac{2}{3}}\norm{(0,\p_s\eta_\xi)}_{0,2,\eps}
   +\norm{\pi_\eps (0,\p_s\eta_\xi)}
   +{\color{red}\eps^{\frac{1}{3}} c_2\norm{\xi}}
   \right)
\\
   &=c \eps^{1+\frac{2}{3}}\norm{\p_s\eta_\xi}
   +c\eps^2\norm{4\abs{u}^2T^{-1}\p_\tau\p_s\eta_\xi
   -8T^{-1}\inner{u^\prime}{\eta_\xi}u}
   +{\color{red}\eps^{\frac{1}{3}} c_2\norm{\xi}}
\\
   &\le
   cc_u\eps^{1+\frac{2}{3}} \norm{\xi}
   +c\tilde c_u\eps^{2-\frac{2}{3}}\norm{\xi}
   +c\tilde{\tilde c}_u\eps^2 \norm{\xi}
   +{\color{red}\eps^{\frac{1}{3}} c_2\norm{\xi}}
\\
   &\le \hat c_u \eps^{\frac{4}{3}} \norm{\xi}
   .
\end{split}
\end{equation}
In step~2 we used that $\hat\xi^*=\xi$.
In step~3 the commutation Lemma~\ref{le:gh467n} is crucial,
so this summand gets an $\eps$-factor later on.
We also used parabolic regularity~(\ref{eq:par-ker-est})
with constant $c_2$.
Step~4 estimates the norms of both orthogonal projections by~$1$.
Step five uses definition~(\ref{eq:pi_eps}) of $\pi_\eps$.
Step six was shown in~(\ref{eq:Term-1})
and step~7 holds for $\eps_0>0$ sufficiently small.

\smallskip\noindent
\textbf{Term~2.}
The key estimate~(\ref{eq:key-hat}) yields, as in
Term~1, inequality one
\begin{equation*}
\begin{split}
   \eps\norm{\hat\eta^*}
   &\le 
   c \eps^{\frac{1}{3}}\left(\eps^{\frac{2}{3}}\norm{D_u^\eps\hat\zeta^*}_{0,2,\eps}
   +\norm{\pi_\eps D_u^\eps\hat\zeta^*}
   +{\color{red}\eps^{\frac{1}{3}}\norm{(\hat\xi^*)^\prime}}
   \right)
   \le \hat c_u \eps^{\frac{5}{3}} \norm{\xi}
\end{split}
\end{equation*}
where inequality two uses the estimate derived for Term~1.

\smallskip\noindent
This concludes the proof of Theorem~\ref{thm:inj-1-hat}.
\end{proof}

\boldmath
\subsection{Return injection $\widehat \tfrak_u^\eps$}
\label{sec:injection-2-hat}
\unboldmath

Recall that $\ker\widehat D_u^0=\ker D_u^0$.
To prove that
$\widehat \Tt_u^\eps\colon \ker D_u^0\to\ker\widehat D_u^\eps$
is surjective it suffices to construct an injection
$\ker\widehat D_u^\eps\to\ker D_u^0$, as explained in the introduction
to Section~\ref{sec:kernel-iso-Tt}.

\begin{definition}\label{def:tfrak^eps-hat}
Consider the right inverse $\widehat Q_u^0$ of
$\widehat D_u^0\colon\hh^1\to\Vv^\perp\subset \hh^0$
provided by Definition~\ref{def:Q_u^eps-hat}.
Set
\begin{equation}\label{eq:tfrak^eps-hat}
\begin{tikzcd} [row sep=tiny, column sep=large]
\widehat \tfrak_u^\eps\colon \HH^1\cap (\Ii\Vv)^\perp
\supset \ker \widehat  D_u^\eps
\arrow[r]
  &\hh^1
  \arrow[r, "\1-\widehat  Q_u^0 \widehat  D_u^0"]
    &\ker \widehat D_u^0\subset \hh^1
\\
{\color{white}.}\qquad\qquad
(\xi,\eta)
\arrow[r, mapsto]
  &\xi
  \arrow[r, mapsto]
  &\xi-\widehat  Q_u^0 \widehat  D_u^0\xi
\end{tikzcd} 
\end{equation}
where $\HH^1$ and $\hh^1$ are defined in~(\ref{eq:H_k}).
\end{definition}

The map $\widehat \tfrak_u^\eps$ takes values in $\ker \widehat
D_u^0$, indeed
$$
   \widehat  D_u^0 \widehat \tfrak_u^\eps(\xi,\eta)
   =\widehat  D_u^0\xi-\widehat  D_u^0 \widehat  Q_u^0 \widehat  D_u^0\xi
   =\widehat  D_u^0\xi-\widehat  D_u^0\xi
   =0
$$
since $\widehat  Q_u^0$ is a right inverse of $\widehat  D_u^0$.

\begin{theorem}\label{thm:surj-1-hat}
Let $u$ be a basic path.
There exists $\eps_0\in(0,1]$ such that for every $\eps\in(0,\eps_0)$
the map $\widehat \tfrak_u^\eps\colon\ker \widehat  D_u^\eps
\to\ker D_u^0$ is injective.
\end{theorem}

\boldmath
\subsubsection*{Bootstrapping}
\unboldmath

The difference operator
$
   \Delta_u^\eps\colon \HH^1\to \Ii \Vv
$,
characterized by~(\ref{eq:Delta-1}),
takes values in the \emph{finite dimensional}
subspace $\Ii \Vv$ of $\HH^1$
and is illustrated by Figure~\ref{fig:fig-proj-D0-hat}.

\begin{lemma}\label{le:nkjnkj7567}
Let $(Q,P)\in \Ii\Vv$. Then $\forall k\in\N$
$\exists \kappa=\kappa(k)$ such that
$$
   \norm{(Q,P)}_{W^{k,2}}
   \le
   \kappa \norm{Q}
   .
$$
\end{lemma}

\begin{proof}
Since $\dim \Vv$ is finite
there is a constant $\kappa_k$ such that
$
   \norm{Q}_{W^{k+1,2}}
   \le
   \kappa_k \norm{Q}
$
for every $Q\in\Vv$.
The formulae for $P=\eta_Q$, $P^\prime$ and, $\p_s P$
in~(\ref{eq:eta_xi}) show that
the estimate for $Q$ just shown implies
$\norm{P}_{W^{k,2}}\le\kappa\norm{Q}$ for a constant
$\kappa=\kappa(\kappa_k)$.
\end{proof}

\boldmath
\subsubsection{$\eps$-elliptic estimates along $\ker \widehat D_u^\eps$}
\unboldmath

Suppose $\zeta=(\xi,\eta)\in \ker\widehat D_u^\eps
\subset \HH^1\cap (\Ii\Vv)^\perp$.
This means that $D_u^\eps\zeta=\Delta_u^\eps\zeta$, i.e.
$$
   \begin{pmatrix}
      \p_s\xi-\p_\tau\eta-\rho_{\abs{u}} H_u\eta-N_u\xi
   \\
      \p_s\eta-\eps^{-2}\left(\p_\tau\xi-\rho_{\abs{u}} \eta
      -\rho_{\abs{u}}  K_u\xi\right)
   \end{pmatrix}
   =D_u^\eps\zeta
   =\Delta_u^\eps\zeta
   =:
   \begin{pmatrix}
      Q_\zeta
   \\
      \eta_{Q_\zeta}
   \end{pmatrix}
$$
in the notation of~(\ref{eq:I-2}) and~(\ref{eq:II-2})
where we used that $\Delta_u^\eps$ takes values in $\Ii\Vv$
and therefore it is of the form $(Q,\eta_Q)$.
By Lemma~\ref{le:bjhvbj5467hh} the difference operator
$\Delta_u^\eps\colon\HH^1\to \Ii \Vv\subset\HH^1$
satisfies the estimate
$$
   \norm{Q_\zeta}
   \le\norm{(Q_\zeta,\eta_{Q_\zeta})}_{0,2,\eps}
   =\norm{\Delta^\eps_u\zeta}_{0,2,\eps}
   \le\eps \tilde c_u \norm{\zeta}_{0,2,\eps}
   \le \eps \tilde c_u \left(\norm{\xi}+\eps\norm{\eta}\right)
$$
for some constant $\tilde c_u$.
Now we apply consecutively Theorem~\ref{thm:F-G},
Lemma~\ref{le:nkjnkj7567} for $(Q,P)=(Q_\zeta,\eta_{Q_\zeta})$,
and the previous displayed estimate to get
\begin{equation*}
\small
\begin{split}
   &\norm{\xi^\prime}
   +\norm{\p_s \xi}
   +\norm{\p_s \xi^\prime}
   +\eps\norm{\p_s\p_s \xi}
   +\norm{\eta}
   +\norm{\eta^\prime}
   +\eps\norm{\p_s \eta}
   +\eps\norm{\p_s \eta^\prime}
   +\eps^2\norm{\p_s\p_s \eta}
\\
   &\le c_u
   \Bigl(
   \norm{\xi}
   +
   \norm{Q_\zeta}
   +\norm{Q_\zeta^\prime}
   +\norm{\p_s Q_\zeta}
   +\eps\norm{\p_s Q_\zeta^\prime}
  +\eps^2\norm{\p_s\p_s Q_\zeta}
\\
   &\quad
   +\eps\norm{\eta_{Q_\zeta}}
   +\eps^2\norm{\p_s \eta_{Q_\zeta}}
   +\eps^2\norm{\eta_{Q_\zeta}^{\prime\prime}}
   +\eps^2\norm{\p_s \eta_{Q_\zeta}^{\prime\prime}}
   +\eps^3\norm{\p_s\p_s \eta_{Q_\zeta}^\prime}
   \Bigr)
\\
   &\le \tilde \kappa
   \left(\norm{\xi}+\norm{Q_\zeta}\right)
\\
   &\le \tilde C_u
   \left(\norm{\xi}+\eps^2 \norm{\eta}\right)
   .
\end{split}
\end{equation*}
Choosing $\eps_0$ sufficiently small in order to incorporate the
$\eta$ summand into the left hand side proves the following theorem.

\begin{theorem}\label{thm:F-G-hat}
For any basic path $u$ there are constants $\eps_0,c_u>0$ with
\begin{equation*}
\small
\begin{split}
   &\norm{\xi^\prime}
   +\norm{\p_s \xi}
   +\norm{\p_s \xi^\prime}
   +\eps\norm{\p_s\p_s \xi}
\\
   &
   +\norm{\eta}
   +\norm{\eta^\prime}
   +\eps\norm{\p_s \eta}
   +\eps\norm{\p_s \eta^\prime}
   +\eps^2\norm{\p_s\p_s \eta}
   \le C_u \norm{\xi}
\end{split}
\end{equation*}
whenever $\eps\in(0,\eps_0)$ and $(\xi,\eta)\in \ker\widehat D_u^\eps$.
\end{theorem}

\boldmath
\subsubsection{Proof of injectivity Theorem~\ref{thm:surj-1-hat}}
\unboldmath

\begin{lemma}\label{le:I-II-surj-hat}
$\exists\eps_0>0$ $\forall \eps\in(0,\eps_0\colon$
If $(0,\eta)\in \ker \widehat D^\eps_u$, then $\eta=0$.
\end{lemma}

\begin{proof}
Theorem~\ref{thm:F-G-hat}.
\end{proof}

\begin{proof}[Proof of Theorem~\ref{thm:surj-1-hat}]
Fix $(\xi_\eps,\eta_\eps)\in\ker \widehat\tfrak_u^\eps
\subset \ker \widehat D_u^\eps$.
By Lemma~\ref{le:I-II-surj-hat} it suffices to show that $\xi_\eps=0$
for $\eps>0$ sufficiently small.
To see this pick sequences $\eps_i\to 0$ and
$(\xi_i,\eta_i)\in\ker \widehat D_u^{\eps_i}$.
By definition~(\ref{eq:hat-D^0-image})
the operator $\widehat D_u^0$ acts as $D_u^0$ which is represented 
by~(\ref{eq:almost-ker-D^0}) since $(\xi_\eps,\eta_\eps)
\in\ker \widehat D_u^\eps$. We estimate
\begin{equation*}
\begin{split}
   \norm{\widehat Q_u^0 \widehat D_u^0\xi_i}
   &\le
   \norm{\widehat Q_u^0}\; \norm{\widehat D_u^0\xi_i}
   =\norm{\widehat Q_u^0}\; \norm{D_u^0\xi_i}
\\
   &
   =\norm{\widehat Q_u^0}\; \norm{\tfrac{1}{\alpha} \eps_i^2\p_s\eta_i^\prime
   -8\inner{u^\prime}{\eps_i^2\p_s\eta_i} u}
\\
   &\le \eps_i\norm{\widehat Q_u^0}\; \tilde c_u 
   \bigl(
   \eps_i\norm{\p_s\eta_i^\prime}
   +\eps_i\norm{\p_s\eta_i}
   \bigr)
\\
   &
   \le \eps_i\norm{\widehat Q_u^0}\; \tilde c_u c_u \norm{\xi_i}
\\
   &
   \le \tfrac12 \norm{\xi_i}
   .
\end{split}
\end{equation*}
Inequality one is by the operator norm
and the second by the triangle inequality.
The last but one inequality holds true by Theorem~\ref{thm:F-G-hat}
and the last one holds for large $i$ since $\eps_i\to 0$.
Therefore $\xi_i$ vanishes for large $i$, indeed
\begin{equation*}
\begin{split}
   0=
   \norm{\widehat\tfrak_u^\eps (\xi_i,\eta_i)}
   &=\norm{\xi_i-\widehat Q_u^0 \widehat D_u^0\xi_i}
   \ge\norm{\xi_i}
   -\norm{\widehat Q_u^0 \widehat D_u^0\xi_i}
   \ge \tfrac12\norm{\xi_i}
\end{split}
\end{equation*}
and this proves Theorem~\ref{thm:surj-1-hat}.
\end{proof}

\appendix

\boldmath
\section{Non-local mean value inequalities}
\unboldmath

For constants $0<a<b$
consider the compact interval $I=[a,b]$
and let
$$
   \alpha\colon\R\to I=[a,b]\subset (0,\infty)
$$
be a continuous function.
For $\eps\ge0$ consider the differential operators
$$
   L_\eps^\alpha:=\eps^2\p_s^2+\p_\tau^2-\alpha\p_s
   ,
$$
and
$$
   \ell_\eps^\alpha
   :=\tfrac{1}{\alpha} L_\eps^\alpha
   :=\tfrac{\eps^2}{\alpha} \p_s^2+\tfrac{1}{\alpha} \p_\tau^2-\p_s
   ,\qquad
   \ell^\alpha
   :=\ell_0^\alpha
   =\tfrac{1}{\alpha} \p_\tau^2-\p_s
   .
$$
Given positive real number $r$ and $\eps$,
there are \textbf{parabolic cylinders} defined by
\begin{equation*}
\begin{split}
   P_r^\eps:&=(-r^2-\eps r,\eps r)\times (-r,r) ,
\\
   P_r:&=(-r^2,0)\times (-r,r) ,
\\
   P_r^{-\eps}:&=(-r^2+\eps r,-\eps r)\times (-r,r)
   .
\end{split}
\end{equation*}
For $r\le2\eps$ we set $P_r^{-\eps}:=\emptyset$.
The elements of $P_r$ are denoted by $(s,\tau)$.

\begin{lemma}[Ilmanen-lemma]\label{le:Ilmanen}
There exists a constant $c>0$ such that the following is true.
Let $\eps\ge 0$ and $r\in(0,1]$. If
$w\colon\R\times\R\supset P_r^\eps\to \R$ is $C^2$ and satisfies
$$
   \ell_\eps^\alpha w
   =\left(\tfrac{\eps^2}{\alpha} \p_s^2+\tfrac{1}{\alpha} \p_\tau^2
   -\p_s\right) w
   \ge -a w
   ,\qquad
   w\ge 0
   ,
$$
then
$$
   w(0)
   \le \frac{c e^{ar^2}}{r^3}\int_{P_r} w
   .
$$
\end{lemma}

\begin{proof}
The proof uses a trick due to Tom Ilmanen which is explained
in~\cite[Le.\,B.2]{salamon:2006a}.
The trick allows to deduce the lemma from a parabolic estimate,
due to Gruber, whose precise statement is explained
in~\cite[Le.\,B.1]{salamon:2006a}.

To deal with the $\alpha$-factor, which was just $1$
in~\cite[Le.\,B.1]{salamon:2006a}, the only difference is to choose
the constant $\lambda$ (which would be chosen in the proof
of~\cite[Le.\,B.1]{salamon:2006a} to be $\lambda=1$) in
the case at hand to depend on the interval $I$
to which the map $\alpha$ maps to.
\end{proof}

\begin{lemma}\label{le:B.3}
Let $c>0$ be the constant in Lemma~\ref{le:Ilmanen}.
Fix three constants $r\in(0,1]$, $\eps\ge 0$, and $\mu\ge0$.
If $F\colon[-r^2-\eps r,\eps r]\to\R$ is a $C^2$ function satisfying
$$
   \tfrac{\eps^2}{\alpha} F^{\prime\prime}
   -F^\prime
   +\tfrac{\mu}{\alpha} F
   \ge 0
   ,\quad
   F\ge 0
   ,
$$
then
$$
   F(0)
   \le \frac{2 c e^{a r^2}}{r^2}\int_{-r^2-\eps r}^{\eps r} F(\sigma)\,
   d\sigma
   ,\quad
   a:=\frac{\mu}{\min \alpha}
   .
$$
\end{lemma}

\begin{proof}
Lemma~\ref{le:Ilmanen}
with $w(s,\tau):=F(s)$.
\end{proof}

\begin{lemma}\label{le:B.6}
Fix three constants $r,R,\eps>0$
and three functions
$F,G,H\colon$
$[-(R+r)^2-\eps(R+r),\eps(R+r)]\to\R$
where $F$ is $C^2$ and $G,H$ are continuous.~If
$$
   \eps^2 F^{\prime\prime}
   -\alpha F^\prime
   \ge G-H
   ,\quad
   F,G,H\ge 0
   ,
$$
then
\begin{equation*}
\begin{split}
   \int_{-R^2/4+R\eps/2}^{-R\eps/2} G(\sigma)\, d\sigma
   &\le 4\left(1+\frac{r}{R}\right)^2
   \int_{-(R+r)^2-\eps(R+r)}^{\eps(R+r)} H(\sigma)\, d\sigma
\\
   &\quad
   + 4\left(1+\frac{r}{R}\right)^2
   \left(\frac{4}{r^2}+\frac{A}{Rr}\right)
   \int_{-(R+r)^2-\eps(R+r)}^{\eps(R+r)} F(\sigma)\, d\sigma
\end{split}
\end{equation*}
for some constant $A=A(\alpha)>0$.
\end{lemma}

\begin{proof}
Lemmas B.4-B.6 in~\cite{salamon:2006a}
by keeping track of the constant $A$ which comes from the
additional factor $\alpha(s)$ in front of $\p_s$.
\end{proof}

\boldmath
\section{\boldmath$D_u^0$ -- Fredholm property and index}
\label{sec:D_u^0-Fredholm}
\unboldmath

We prove Lemma~\ref{thm:BB}
for the parabolic operator $D_u^0\colon\hh^1\to\hh^0$.

\begin{lemma}\label{le:fin-M-index}
At any critical point $u$ of the Lagrangian functional $\Bb$
the Hessian $A_u^0$ has only finitely many negative eigenvalues,
counted with multiplicity.
\end{lemma}

\begin{proof}
There exists a constant $C=C(u)>0$ such that
$$
   \inner{A_u^0\xi}{\xi}\ge C \norm{\xi^\prime}^2
   -\tfrac{1}{C}\norm{\xi}^2
   .
$$
To see this we proceed as follows.
By~(\ref{eq:A_u^0}), last equality, the Hessian is of the form
$D_u^0\xi=-4\abs{u}^2\xi^{\prime\prime}+S_u\xi+M_u\xi$
where $S_u$ is of zero order in $\p_\tau$
and the magnetic part $M_u$ is of first order in $\p_\tau$ and
detailed in~\cite[App.\,B.1.2, T4-T7]{Frauenfelder:2026d}.
These formulae for $S_u$ and $M_u$ show that
there exists a constant $c=c(u)$ such that the first inequality in the
following holds true, namely
\begin{equation*}
\begin{split}
   \inner{A_u^0\xi}{\xi}
   &=\inner{-4\abs{u}^2\xi^{\prime\prime}+S_u\xi+M_u\xi}{\xi}
\\
   &=
   4\abs{u}^2\norm{\xi^\prime}^2
   +\inner{S_u\xi}{\xi}
   +\inner{M_u\xi}{\xi}
\\
  &\ge
   4\abs{u}^2\norm{\xi^\prime}^2
   -c\left(\norm{\xi}^2+\norm{\xi}\cdot\norm{\xi^\prime}\right)
\\
  &\ge
   4\abs{u}^2\norm{\xi^\prime}^2
   -c\left(\norm{\xi}^2+\tfrac{2\abs{u}^2}{c}\norm{\xi^\prime}^2
   +\tfrac{c}{4\abs{u}^2}\norm{\xi}^2\right)
\\
   &\ge
   2\abs{u}^2\norm{\xi^\prime}^2
   -c\left(1+\tfrac{c}{4\abs{u}^2}\right)\norm{\xi}^2
\end{split}
\end{equation*}
Equality two is integration by parts.
Inequality two uses Young's inequality.

The proof then proceeds exactly as the one
of~\cite[Thm.\,2.2]{weber:2002a}
and is based on compactness of the resolvent due to compactness
of the Sobolev embedding $W^{2,2}(\SS^1)\INTO L^2(\SS^1)$.
This proves Lemma~\ref{le:fin-M-index}.
\end{proof}

\begin{corollary}
The critical points of $\Bb$ are of finite Morse index.
\end{corollary}

Since basic paths are smooth the Theorem of
Robbin-Salamon~\cite[Thm.\,A]{robbin:1995a}
applies and yields that the operator
$D_u^0\colon\hh^1 \to\hh^0$ is Fredholm
and its index is given by the spectral flow.
The latter, in the case of finite Morse indices,
is given by the difference of the Morse indices.

\medskip
This concludes the proof of Lemma~\ref{thm:BB}.

\boldmath
\section{Non-local metric and covariant derivative}
\label{sec:non-loc-metric-connection}
\unboldmath

\begin{definition}[non-local metric]\label{def:non-loc-metric}
We define a metric, and its dual metric,
on the punctured loop space
$W^{2,2}_\times:=W^{2,2}(\SS^1,\C)\setminus\{0\}$ by
\begin{equation}\label{eq:non-stand-metric}
\begin{split}
   \inner{\cdot}{\cdot}_u:=4\abs{u}^2\inner{\cdot}{\cdot}
   ,\qquad
   \inner{\cdot}{\cdot}^u:=\tfrac{1}{4\abs{u}^2}\inner{\cdot}{\cdot}
   ,
\end{split}
\end{equation}
where $\inner{\cdot}{\cdot}$ is the standard $L^2(\SS^1)$ metric.
\end{definition}

The motivation behind the following definition is explained in
Section~\ref{sec:cov-deriv}.

\begin{definition}[non-local covariant derivative]
\label{def:NL-cov-deriv}
For $u\in W^{2,2}_\times$ and a vector field $\xi$ along $u$,
in symbols $\xi\in W^{2,2}:=W^{2,2}(\SS^1,\C)$, we define
the covariant derivative with respect to the non-local metric
$\inner{\cdot}{\cdot}_u$ by the formula
\begin{equation}\label{eq:NL-cov-deriv}
\begin{split}
   \Nabla{\tau}\xi:
   &=\xi^\prime
   -\tfrac{\inner{u^\prime}{\xi}}{\abs{u}^2}\,  u
   +\tfrac{\inner{u}{\xi}}{\abs{u}^2}\,  u^\prime
\\
   \Nabla{\tau}u^\prime
   &=u^{\prime\prime}
   -\tfrac{\abs{u^\prime}^2}{\abs{u}^2}\,  u
   .
\end{split}
\end{equation}
Multiply equation one by $4\abs{u}^2$ and two by $u$ to get
\begin{equation*}
\begin{split}
   4\abs{u}^2\Nabla{\tau}\xi
   &=4\abs{u}^2\xi^\prime
   +4\inner{u}{\xi}\,  u^\prime
   -4\inner{u^\prime}{\xi}\,  u
\\
   \abs{u^\prime}^2
   &=-\tfrac12\inner{u}{\Nabla{\tau}u^\prime}
   .
\end{split}
\end{equation*}
\end{definition}

\begin{lemma}\label{le:non-loc-cov-dev}
The non-local covariant derivative satisfies
for all $\xi,\eta\in W^{2,2}$
\begin{equation*}
\begin{split}
   \inner{\Nabla{\tau}\xi}{\eta}
   &=-\inner{\xi}{\Nabla{\tau}\eta}
\\
   \Nabla{\tau}\Nabla{\tau}\xi
   &=\xi^{\prime\prime}
   +\tfrac{\inner{u}{\xi}}{\abs{u}^2}\, u^{\prime\prime}
   -\tfrac{3\inner{u^\prime}{\xi}}{\abs{u}^2}\, u^\prime
   +\tfrac{\inner{u^{\prime\prime}}{\xi}}{\abs{u}^2}\, u
   -\tfrac{\abs{u^\prime}^2\inner{u}{\xi}}{\abs{u}^4}\, u
   \\
   &=\xi^{\prime\prime}
   +\tfrac{\inner{u}{\xi}}{\abs{u}^2}\, \Nabla{\tau}u^\prime
   -\tfrac{3\inner{u^\prime}{\xi}}{\abs{u}^2}\, u^\prime
   +\tfrac{\inner{\Nabla{\tau}u^\prime}{\xi}}{\abs{u}^2}\, u
   -\tfrac12\tfrac{\inner{u}{\xi}\inner{u}{\Nabla{\tau}u^\prime}}{\abs{u}^4}\, u
   .
\end{split}
\end{equation*}
\end{lemma}

\begin{proof}
Definition of $\Nabla{\tau}$, inner product bi-linearity, and
integration by parts yield
\begin{equation*}
\begin{split}
   \inner{\Nabla{\tau}\xi}{\eta}
   &=\inner{\xi^\prime}{\eta}
   +\INNER{\tfrac{\inner{u}{\xi}}{\abs{u}^2}\,  u^\prime}{\eta}
   -\INNER{\tfrac{\inner{u^\prime}{\xi}}{\abs{u}^2}\,  u}{\eta}
\\
   &=-\inner{\xi}{\eta^\prime}
   +\tfrac{\inner{u}{\xi}}{\abs{u}^2}\inner{u^\prime}{\eta}
   -\tfrac{\inner{u^\prime}{\xi}}{\abs{u}^2}\inner{u}{\eta}
\\
   &=-\inner{\xi}{\eta^\prime}
   -\tfrac{\inner{u}{\eta}}{\abs{u}^2}\inner{\xi}{u^\prime}
   +\tfrac{\inner{u}{\eta^\prime}}{\abs{u}^2}\inner{\xi}{u}
\\
   &=-\inner{\xi}{\eta^\prime}
   -\INNER {\xi}{\tfrac{\inner{u}{\eta}}{\abs{u}^2}\,  u^\prime}
   +\INNER {\xi}{\tfrac{\inner{u}{\eta^\prime}}{\abs{u}^2}\,  u}
\\
   &=-\inner{\xi}{\Nabla{\tau}\eta} 
\end{split}
\end{equation*}
for all $\xi,\eta\in W^{2,2}$.
Similarly, using twice the definition of $\Nabla{\tau}$,
we  calculate
\begin{equation*}
\begin{split}
   \Nabla{\tau}\Nabla{\tau}\xi
   &=\Nabla{\tau}
   \left(
   \xi^\prime
   +\tfrac{\inner{u}{\xi}}{\abs{u}^2}\,  u^\prime
   -\tfrac{\inner{u^\prime}{\xi}}{\abs{u}^2}\,  u
   \right)
\\
   &=\p_\tau
   \left(
   \xi^\prime
   +\tfrac{\inner{u}{\xi}}{\abs{u}^2}\,  u^\prime
  -\tfrac{\inner{u^\prime}{\xi}}{\abs{u}^2}\,  u
   \right)
\\
   &\quad
   +\tfrac{
   \INNER{u}
   {
   \xi^\prime +\tfrac{\inner{u}{\xi}}{\abs{u}^2}\, u^\prime
  -\tfrac{\inner{u^\prime}{\xi}}{\abs{u}^2}\,  u
   }
   }
   {\abs{u}^2}\;  u^\prime
   -\tfrac{
   \INNER{u^\prime}
   {
   \xi^\prime +\tfrac{\inner{u}{\xi}}{\abs{u}^2}\, u^\prime
  -\tfrac{\inner{u^\prime}{\xi}}{\abs{u}^2}\,  u
   }
   }
   {\abs{u}^2}\;  u
\\
   &=\xi^{\prime\prime}
   +\tfrac{\inner{u}{\xi}}{\abs{u}^2}\, u^{\prime\prime}
   -\tfrac{\inner{u^\prime}{\xi}}{\abs{u}^2}\,  u^\prime
   +
   \Bigl(
   \tfrac{\inner{u}{\xi^\prime}}{\abs{u}^2}
{\color{gray}\;
   +\tfrac{\inner{u}{\xi}}{\abs{u}^4}
   \inner{u}{u^\prime}
}
   -\tfrac{\abs{u}^2}{\abs{u}^4}\inner{u^\prime}{\xi}
   \Bigr) u^\prime
\\
   &\quad
   -
   \Bigl(
   \tfrac{\inner{u^\prime}{\xi^\prime}}{\abs{u}^2}
   +\tfrac{\abs{u^\prime}^2}{\abs{u}^4}\inner{u}{\xi}
   -
{\color{gray}\;
   \tfrac{\inner{u^\prime}{\xi}}{\abs{u}^4}
   \inner{u}{u^\prime}
}
   \Bigr) u
\end{split}
\end{equation*}
where $\inner{u}{u^\prime}=0$.
Now replace $u^{\prime\prime}$.
This concludes the proof of Lemma~\ref{le:non-loc-cov-dev}.
\end{proof}

\begin{corollary}\label{cor:NablaNabla-invertible}
The inverse of
$\1-\eps^\alpha \Nabla{\tau}\Nabla{\tau}\colon W^{2,2}\to L^2$
exists $\forall \eps>0, \alpha\in\R$.
\end{corollary}

\begin{proof}
True since $\1>0$ and
$\inner{-\eps^\alpha\Nabla{\tau}\Nabla{\tau}\xi}{\xi}
=\eps^\alpha\abs{\Nabla{\tau}\xi}^2
 \ge 0$ $\forall\xi\in W^{2,2}$.
\end{proof}

\begin{lemma}[Kinetic energy - non-local gradient]
\label{le:dKk}
At $u\in W^{2,2}_\times$ the differential of the kinetic energy
$\Kk(u)=\frac12\INNER{u^\prime}{u^\prime}_u
=2\abs{u}^2\INNER{u^\prime}{u^\prime}$
in direction $\xi\in W^{2,2}$ is
\begin{equation*}
\begin{split}
   d\Kk|_u\xi
   &=\inner{-4\abs{u}^2u^{\prime\prime}+4\abs{u^\prime}^2 u}{\xi}
   =\INNER{-u^{\prime\prime}+\tfrac{\abs{u^\prime}^2}{\abs{u}^2} u}{\xi}_u
   .
\end{split}
\end{equation*}
Therefore the $L^2_u$-gradient of the kinetic energy $\Kk$ is at $u$
of the familiar form
$$
   {\Grad}_u\Kk|_u
   =-\Nabla{\tau} \p_\tau u
   =-\Nabla{\tau} u^\prime
   .
$$
\end{lemma}

\begin{proof}
By straightforward calculation we obtain
\begin{equation*}
\begin{split}
   d\Kk|_u\xi
   &=\left.\tfrac{d}{d\eps}\right|_{\eps=0}
   \Kk(u+\eps\xi)
\\
   &=\left.\tfrac{d}{d\eps}\right|_{\eps=0}
   2\inner{u+\eps\xi}{u+\eps\xi}
   \inner{(u+\eps\xi)^\prime}{(u+\eps\xi)^\prime}
\\
   &=4\inner{\xi}{u}\abs{u^\prime}^2
   +4 \abs{u}^2\inner{\xi^\prime}{u^\prime}
\\
   &=4\inner{\xi}{u}\abs{u^\prime}^2
   -4 \abs{u}^2\inner{\xi}{u^{\prime\prime}}
   .
\end{split}
\end{equation*}
By definition~(\ref{eq:NL-cov-deriv}) of $\Nabla{\tau}u^\prime$ and
the fact that $\inner{u}{u^\prime}=0$ we obtain
\begin{equation*}
\begin{split}
   \inner{\xi}{\Nabla{\tau} u^\prime}_u
   &=4\abs{u}^2
   \INNER{\xi}
   {
   u^{\prime\prime}
   +\tfrac{\inner{u}{u^\prime}}{\abs{u}^2}u^\prime
   -\tfrac{\inner{u^\prime}{u^\prime}}{\abs{u}^2} u
   }
\\
   &=4\abs{u}^2\inner{\xi}{u^{\prime\prime}}
   -4 \abs{u^\prime}^2\inner{\xi}{u}
   .
\end{split}
\end{equation*}
This proves Lemma~\ref{le:dKk}.
\end{proof}

\boldmath
\subsection{Motivation for non-local covariant derivative}
\label{sec:cov-deriv}
\unboldmath

On loop space consider the metric $\inner{\cdot}{\cdot}_u$
and the dual metric $\inner{\cdot}{\cdot}^u$
from Definition~\ref{def:non-loc-metric}.
We write $u\colon\SS^1\to\C$ 
and $\xi,\eta\colon\SS^1\to\C$ in the form
$$
   u(\tau)
   =\sum_{j=-\infty}^\infty u_j e^{2\pi i j\tau}
   ,\quad
   \xi(\tau)
   =\sum_{j=-\infty}^\infty \xi_j e^{2\pi i j\tau}
   ,\quad
   \eta(\tau)
   =\sum_{j=-\infty}^\infty \eta_j e^{2\pi i j\tau}
   ,
$$
with coefficients $u_j,\xi_j,\eta_j\in\C$.
We calculate the non-local inner product
\begin{equation*}
\begin{split}
   \inner{\xi}{\eta}_u
   &=4\abs{u}^2\inner{\xi}{\eta}
\\
   &=4\sum_{j=-\infty}^\infty \abs{u_j}^2 
   \sum_{j=-\infty}^\infty \INNER{\xi_j}{\eta_j}_{\C}
\\
   &=4\sum_{j=-\infty}^\infty \left((\Re\, u_j)^2+(\Im\, u_j)^2\right)
   \sum_{j=-\infty}^\infty \left(\Re\,\xi_j \Re\,\eta_j +\Im\,\xi_j \Im\,\eta_j\right)
\\
   &=4\sum_{J\in\Z\sqcup\Z} x_J^2\sum_{J\in\Z\sqcup\Z} X_JY_J
\end{split}
\end{equation*}
where in the final equality we use a different index set
so that real and imaginary parts are denoted by the same variable letter.
We use the countable index set
$$
   \Jj=\Z\sqcup\Z
$$
so that the metric coefficients are of the diagonal form
$$
   g_{IJ}|_x
   =4\Bigl(\sum_{\ell\in \Jj } x_\ell^2\Bigr) \delta_{IJ}
   =4 \abs{x}^2 \delta_{IJ}
   ,\qquad
   \abs{x}^2:=\sum_{L\in \Jj } x_L^2
   ,
$$
for $I,J\in\Jj$.
The derivative with respect to the coordinate $x_M$ is
$$
   g_{IJ,M}=8 x_M \delta_{IJ}
   .
$$
Hence the Christoffel symbols are given by
\begin{equation*}
\begin{split}
   \Gamma_{IJ}^K
   &=\frac12\sum_{M\in \Jj } g^{KM}
   \left(
   g_{JM,I}+g_{IM,J}-g_{IJ,M}
   \right)
\\
   &=\frac12\sum_{M\in \Jj } \frac{\delta_{KM}}{4\abs{x}^2}
   \left(
   8x_I \delta_{JM}+8x_J \delta_{IM}-8x_M \delta_{IJ}
   \right)
\\
   &=\sum_{M\in \Jj } \frac{\delta_{KM}}{\abs{x}^2}
   \left(
   x_I \delta_{JM}+x_J \delta_{IM}-x_M \delta_{IJ}
   \right)
\\
   &=\frac{x_I\delta_{JK}+x_J\delta_{IK}-x_K\delta_{IJ}}{\abs{x}^2}
   .
\end{split}
\end{equation*}
Using this formula we calculate
\begin{equation*}
\small
\begin{split}
   &\abs{x}^2\sum_{I,J,K\in \Jj }\Gamma^K_{IJ} X^I Y^J Z_K
\\
   &=\sum_{I,J,K\in \Jj } 
   \left(
   x_IX^I\delta_{JK}Y^JZ_K
   +x_JY^J \delta_{IK}X^IZ_K
   -x_KZ_K\delta_{IJ}X^IY^J
   \right)
\\
    &=\sum_{I\in \Jj } x_IX^I\sum_{J\in \Jj } Y^JZ_J
   +\sum_{J\in \Jj } x_JY^J\sum_{I\in \Jj } X^IZ_I
   -\sum_{K\in \Jj } x_KZ_K\sum_{I\in \Jj } X^IY^I
\\
   &=\inner{x}{X}\inner{Y}{Z}
   +\inner{x}{Y}\inner{X}{Z}-\inner{x}{Z}\inner{X}{Y}
\\
   &={\color{gray}\inner{u}{u^\prime}\inner{\xi}{Z}}
   +\inner{u}{\xi}\inner{u^\prime}{Z}-\inner{u}{Z}\inner{u^\prime}{\xi}
\end{split}
\end{equation*}
where $\inner{u}{u^\prime}=0$.
As for the $L^2$-inner product the way of indexing the components
is irrelevant, the final identity goes back from the index
set $\Jj$ to the original index set $\Z$.
So the covariant derivative for these Christoffel symbols is
\begin{equation*}
\begin{split}
   \inner{\Nabla{\tau}\xi}{Z}
   &=\inner{\xi^\prime}{Z}
   +\sum_{I,J,K\in\Jj}\Gamma_{IJ}^K (x^I)^\prime\xi^J Z_k
\\
   &=\inner{\xi^\prime}{Z}
   +\tfrac{1}{\abs{u}^2}
   \left(
   \inner{u}{\xi}\inner{u^\prime}{Z}
   -\inner{u^\prime}{\xi}\inner{u}{Z}
   \right)
\end{split}
\end{equation*}
equivalently
$$
   \Nabla{\tau}\xi
   =\xi^\prime
   +\tfrac{\inner{u}{\xi}}{\abs{u}^2}\, u^\prime
   -\tfrac{\inner{u^\prime}{\xi}}{\abs{u}^2}\, u
   .
$$
This motivates definition~(\ref{eq:NL-cov-deriv}).

\boldmath
\section[Invariance of the Morse index under scale diffeomorphism]
{Scale diffeomorphisms preserve Morse index}
\label{sec:Morse-sc}
\unboldmath

It is well known that at critical points the Morse index of a smooth
function is invariant under diffeomorphism.
In this appendix we show that the invariance
proof in the smooth case basically translates 
to an invariance proof of the Morse index in the
$\SC$-smooth (scale smooth) case.

\begin{definition}[Morse index]
Let $E=(E_k)_{k\in\N_0}$ be a Banach scale in the sense of
Hofer-Wysocki-Zehnder~\cite{Hofer:2021a},
see also the introduction~\cite{Weber:2019a}.
Suppose that $f\colon E\supset U\to\R$ is an $\SC$-smooth function
on an open subset.
Let $x\in U_2:=U\cap E_2$ be a \textbf{critical point} of $f$,
i.e. $Df|_x=0$.
Since $x\in E_2$, the second derivative
of $f$ at $x$ gives rise to a bounded bilinear map
$$
   D^2f|_x\colon E_1\times E_1\to\R
$$
see e.g.~\cite[Le.\,1.4.16\,(b)]{Weber:2019a}.
By definition the \textbf{Morse index} $\IND_f(x) $ of an $\SC$-smooth
function $f$ at a critical point is the maximal dimension
of a linear subspace $W\subset E_1$
along which $D^2f|_x$ is negative definite.
\end{definition}

\begin{lemma}
Scale diffeomorphisms preserve the Morse index.
\end{lemma}

\begin{proof}
Let $V\subset E$ be another open subset and $\phi\colon V\to U$
an $\SC$-diffeomorphism.
Let $x$ be a critical point of $f$.
Then, by the $\SC$-chain rule,
the pull-back function $f^\phi:=\phi\circ f\colon V\to\R$
has a critical point at $x^\phi:=\phi^{-1}(x)$. Indeed
$$
   D(f\circ\phi)|_{\phi^{-1}(x)}
   =Df|_{\phi(\phi^{-1}(x))} D\phi|_{\phi^{-1}(x)}
   =Df|_x D\phi|_{\phi^{-1}(x)}
   .
$$
We claim that
\begin{equation}\label{eq:M-index-inv}
   \IND_{f^\phi}(x^\phi)=\IND_f(x)
   .
\end{equation}
To see this note that as $x$ is a critical point of $f$
the transformation formula~holds
$$
   D^2f^\phi|_{x^\phi}\left(\cdot,\cdot\right)
   =D^2f|_x\left(D\phi|_{x^\phi}\cdot, D\phi|_{x^\phi}\cdot\right)
{\color{gray}
   \,+\,Df|_x D^2\phi|_{x^\phi}(\cdot,\cdot)
   .
}
$$
Suppose that $V\subset E_1$ is a subspace on which
$D^2f|_x<0$ is negative definite.
Then by the above transformation formula it follows that
$D^2f^\phi|_{x^\phi}<0$ is negative definite on the pull-back subspace
$E_1^\phi:=\phi^{-1}E_1$.
This shows that
$$
   \IND_{f^\phi}(x^\phi)
   \ge
   \IND_f(x)
   .
$$
Interchanging the roles of $f$ and $f^\phi$ gives the reverse inequality
$$
   \IND_{f^\phi}(x^\phi)
   \le
   \IND_f(x)
   .
$$
Combining these two inequalities proves~(\ref{eq:M-index-inv}).
\end{proof}

%





\bibliographystyle{alpha}
\addcontentsline{toc}{section}{References}
\small
\bibliography{$HOME/Dropbox/0-Libraries+app-data/Bibdesk-BibFiles/library_math,$HOME/Dropbox/0-Libraries+app-data/Bibdesk-BibFiles/library_math_2020,$HOME/Dropbox/0-Libraries+app-data/Bibdesk-BibFiles/library_physics}{}

%


\end{document}